\documentclass[11pt,a4paper,twoside,reqno]{amsart}
\usepackage{iftex}
\ifPDFTeX
  \usepackage[T1]{fontenc}
  \usepackage{lmodern}
\fi
\usepackage[left=27mm,right=27mm,top=26mm,bottom=26mm,
            headheight=15pt,headsep=8mm,footskip=12mm]{geometry}
\usepackage{mathtools,amssymb,needspace,booktabs,mathrsfs}
\usepackage{xcolor}
\definecolor{mailblue}{HTML}{1C3E59}
\newcommand{\mailcontact}[1]{\href{mailto:#1}{\textcolor{mailblue}{#1}}}
\newcommand{\tail}{L^{m-1}_{sm}(\HH)}
\usepackage[unicode,bookmarksnumbered,bookmarksopen=true,bookmarksopenlevel=0,hidelinks]{hyperref}
\hypersetup{
  pdftitle={Rigidity and existence of weak solutions for the fractional m-sub-Laplacian with product gradient terms on the Heisenberg group},
  pdfauthor={Shujun Shi and Shenghui Sun},
  pdfsubject={Weak solutions of fractional m-sub-Laplacian equations},
  pdfkeywords={Heisenberg group, horizontal gradient, critical order, existence, gradient loss, Liouville theorem}}
\AddToHook{env/theorem/before}{\Needspace{6\baselineskip}}
\AddToHook{env/corollary/before}{\Needspace{5\baselineskip}}
\AddToHook{env/lemma/before}{\Needspace{5\baselineskip}}
\AddToHook{env/proposition/before}{\Needspace{5\baselineskip}}
\newcommand{\dc}{d_{\mathrm{cc}}}
\newcommand{\cG}{\mathcal G}
\newcommand{\Sol}{\mathscr E}
\newcommand{\SupSol}{\mathscr S}
\newcommand{\esssup}{\operatorname*{ess\,sup}}
\newcommand{\cl}[2]{\overline{#1}^{\,#2}}
\newcommand{\diff}{\mathfrak d}
\newtheorem{theorem}{Theorem}[section]
\newtheorem{lemma}[theorem]{Lemma}
\newtheorem{proposition}[theorem]{Proposition}
\newtheorem{corollary}[theorem]{Corollary}
\theoremstyle{definition}
\newtheorem{definition}[theorem]{Definition}
\theoremstyle{remark}
\newtheorem*{remark}{Remark}
\numberwithin{equation}{section}
\newcommand{\HH}{\mathbb H^n}
\newcommand{\R}{\mathbb R}
\newcommand{\D}{\nabla_{\!H}}
\newcommand{\dd}{\,\mathrm d}
\newcommand{\Lip}{\operatorname{Lip}_d}
\newcommand{\loc}{\mathrm{loc}}
\newcommand{\VMO}{\operatorname{VMO}}
\newcommand{\supp}{\operatorname{supp}}
\newcommand{\pv}{\operatorname{P.V.}}
\newcommand{\av}[2]{\langle #1\rangle_{#2}}
\newcommand{\PP}{\mathcal L_{s,m}}
\newcommand{\A}{\mathcal A}
\newcommand{\B}{\mathcal B}
\newcommand{\LL}{\mathcal D}
\newcommand{\E}{\mathcal E}
\newcommand{\I}{\mathcal I}
\newcommand{\osc}{\operatorname{osc}}

\newcommand{\sgn}{\operatorname{sgn}}
\newcommand{\doilink}[2]{\href{https://doi.org/#1}{#2}}
\newcommand{\arxiv}[1]{\href{https://arxiv.org/abs/#1}{arXiv:#1}}
\makeatletter
\renewcommand{\subsection}{\Needspace{5\baselineskip}\@startsection{subsection}{2}%
  \z@{.75\linespacing\@plus.25\linespacing}{.35\linespacing}%
  {\normalfont\bfseries}}
\makeatother
\AtBeginDocument{%
 \lefthyphenmin=2 \righthyphenmin=3
 \setlength{\abovedisplayskip}{7pt plus 2pt minus 2pt}
 \setlength{\belowdisplayskip}{7pt plus 2pt minus 2pt}
 \setlength{\abovedisplayshortskip}{3pt plus 1pt}
 \setlength{\belowdisplayshortskip}{5pt plus 1pt}}
\allowdisplaybreaks[1]

\title[Rigidity and existence of weak solutions]{%
 Rigidity and existence of weak solutions\\
 for the fractional $m$-sub-Laplacian\\
 with product gradient terms on the Heisenberg group}
\author{Shujun Shi}
\author{Shenghui Sun}
\address[Shujun Shi]{School of Mathematical Sciences,
  Harbin Normal University, Harbin 150025, Heilongjiang Province, China}
\email{\mailcontact{shjshi@hrbnu.edu.cn}}
\address[Shenghui Sun]{School of Mathematical Sciences, Harbin Normal University,
  Harbin 150025, Heilongjiang Province, China}
\email{\mailcontact{2025400051@stu.hrbnu.edu.cn}}

\begin{document}
\begin{abstract}
We study positive locally Lipschitz weak solutions of
$\PP u=Mu^p|\D u|^q$ on the Heisenberg group $\HH$, where $\PP$
is the fractional $m$-sub-Laplacian.
If $sm\ge m-1$, both viscosity inequalities hold at noncharacteristic
contacts and every entire solution in this class is constant.
The threshold for the contact inequalities is sharp.
For $sm<m-1$, the entire weak supersolutions form the locally uniform
closure of the entire weak solutions in this class with $M$ and the
infimum $c$ fixed.
We construct approximations from below and compute their exact
gradient defect.
For each $c\ge0$, we determine
exactly when a nonconstant entire weak solution with infimum $c$ exists.
For $c>0$, the criterion is $sm<\min\{m-1,q,2n+2\}$.
Nonconstant solutions can be chosen cylindrically
symmetric, whereas every Kor\'anyi radial entire solution in this
class is constant.
\end{abstract}
\maketitle

\section{Introduction}\label{sec:intro}
We study positive entire weak solutions of
\begin{equation}\label{eq}
                  \PP u=Mu^p|\D u|^q\qquad\text{in }\HH.
\end{equation}
Here $\HH=\mathbb C^n\times\R$ $(n\ge1)$ is the Heisenberg group,
$\D$ is the horizontal gradient, and $\PP$ is the fractional
$m$-sub-Laplacian. We use the integral definition
\begin{equation}\label{op}
\begin{gathered}
 \PP u(x)=\kappa\,\pv\!\int_{\HH}
        \frac{J_m(u(x)-u(y))}{d(x,y)^{Q+\sigma}}\dd y,\\
 J_m(t)=|t|^{m-2}t\quad(t\ne0),\qquad J_m(0)=0,
\end{gathered}
\end{equation}
where $Q=2n+2$ is the homogeneous dimension, $\sigma=sm$, and
$d(x,y)=\rho(x^{-1}y)$ is the Kor\'anyi distance with
$\rho(z,t)=(|z|^4+t^2)^{1/4}$. We write $o=(0,0)$ for the identity and set
$d_0=m-1$. Unless otherwise stated, Lipschitz bounds refer to $d$.

We assume $1<m<\infty$, $0<s<1$, $M>0$, $p\in\R$ and $q>0$.
We fix $\kappa>0$ independently of $M$. For $m=2$, $\kappa=\kappa_{n,s}$
gives the conformal fractional sub-Laplacian \cite[Proposition~A.1]{Comp}.

In \cite[Theorem~1.1]{Comp}, we proved that every positive entire
viscosity solution of \eqref{eq} is constant. For positive entire weak
solutions with continuous horizontal gradient, we derived both viscosity
inequalities and obtained the same Liouville conclusion
\cite[Corollary~1.6]{Comp}.

Does this conclusion still hold if $u$ is only locally Lipschitz?
We prove that it does when $sm\ge m-1$. Below this threshold,
nonconstant solutions can occur. Since every positive constant solves
\eqref{eq}, we determine, for each $c\ge0$, exactly when a
\emph{nonconstant} positive entire weak solution in this class exists
with infimum $c$.

Take $m=2$, $p=0$, $q=1$ and fix $c>0$. For $s\ge1/2$, the only
locally Lipschitz weak solution of \eqref{eq} with infimum $c$ is
$u\equiv c$. For $0<s<1/2$, we construct a bounded, globally Lipschitz
weak solution that exceeds $c$ everywhere and tends to $c$ at infinity.

\subsection{Background}
If $c=\inf_{\HH}u$, replacing $u$ by $u-c$ preserves its increments
and horizontal gradient but shifts the argument of the power. We thus consider
\begin{equation}\label{eq:weakM}
 \PP u=M(\tau+u)^p|\D u|^q\qquad\text{in }\Omega\subseteq\HH,\quad \tau\ge0 .
\end{equation}
We assume that $u$ is measurable, nonnegative almost everywhere on $\HH$
and belongs to the tail space
\begin{equation}\label{tail}
 \tail=\left\{w\in L^{d_0}_{\loc}(\HH):
 \mathcal T_{s,m}(w):=\int_{\HH}\frac{|w(y)|^{d_0}}{1+\rho(y)^{Q+\sigma}}\dd y<\infty\right\}.
\end{equation}
For a weak solution regarded as an equivalence class, positivity means
$u>0$ almost everywhere in $\Omega$. We impose no regularity outside
$\Omega$.

For the homogeneous local $m$-Laplace equation, Juutinen, Lindqvist
and Manfredi \cite{JLM} in Euclidean space and Bieske \cite{Bie} on
$\HH$ proved that weak and viscosity solutions coincide. Medina and
Ochoa \cite{MO} treated gradient-dependent lower-order terms. For
nonlocal equations, Korvenp\"a\"a, Kuusi and Lindgren \cite{KKL}
studied the homogeneous case, and Barrios and Medina \cite{BM}
considered sources depending on fractional increments. On $\HH$,
Mukherjee and Tewary \cite{MT} considered prescribed continuous data.
We apply pointwise tests to the continuous representative, as the
example after Lemma~\ref{pvlemma} illustrates.

For \eqref{eq:weakM}, even a locally Lipschitz solution may have a
discontinuous source. Suppose $\phi$ touches $u$ from above at $x$
and $\D\phi(x)\ne0$. The upper test evaluates \eqref{op} on $\phi$
in a small ball and on $u$ outside it. It bounds the result by
$M(\tau+u(x))^p|\D\phi(x)|^q$. Weak comparison gives a weighted
average of the source over a shrinking contact set.

For $q\ge1$, Jensen's inequality yields the noncharacteristic lower
tests for continuous weak supersolutions \cite[Theorem~1.5(i)]{Comp}.
These give rigidity in part of the parameter range
\cite[Corollary~1.7(1)]{Comp}. At an upper contact we need an upper
bound on the average of $|\D u|^q$, whereas Jensen's inequality gives
a lower bound. Even uniform convergence to an affine tangent need not
control oscillations of the rescaled gradients.

The order enters through the first-order rescaling. Suppose $\PP v=g$
weakly in $\Omega$. Fix $x_*\in\Omega$ and choose a representative of $v$
finite at $x_*$. For $r>0$, with $\delta_r$ denoting the group dilation,
\begin{equation}\label{rescale}
 U_r(x)=\frac{v(x_*\delta_r x)-v(x_*)}{r},\qquad
 \PP U_r(x)=r^{\sigma-d_0}g(x_*\delta_r x).
\end{equation}
The second identity holds weakly in $\delta_{1/r}(x_*^{-1}\Omega)$.
If $\sigma>d_0$ and $g$ is locally bounded, the rescaled source tends to
zero in $L^\infty$ on each compact set as $r\downarrow0$.
At $\sigma=d_0$ it retains its full size. For $\sigma<d_0$
the integral in \eqref{op} converges absolutely for locally Lipschitz
functions satisfying \eqref{tail}. The equation then prescribes the
magnitude of the horizontal gradient almost everywhere, leaving
enough freedom for nonconstant entire weak solutions in part of
the parameter range.

In Euclidean space, Brasco and Lindgren \cite{BL} proved higher Sobolev
regularity for the fractional $m$-Laplacian in the superquadratic range.
For prescribed data in $L^{m/(m-1)}_{\loc}$, Diening, Kim, Lee and Nowak
\cite[Theorem~1.2]{DKLN} obtained fractional differentiability of the
gradient when $\sigma>d_0$. On $\HH$ we must also control differences in
the central direction. At $\sigma=d_0$ the difficulty persists even
after linearization, since the linearized operator and the drift have
the same order.

For nonlocal Harnack inequalities see Di Castro, Kuusi and Palatucci
\cite{DKP} in Euclidean space and Palatucci and Piccinini \cite{PP} on
$\HH$. Manfredini et al.~\cite{MPPP} proved local boundedness and
H\"older estimates on $\HH$. For Euclidean Liouville results with
gradient terms see Biswas, Quaas and Topp \cite{BQT}, Bhakta, Biswas
and Sen \cite{BBS}, and Liu and Shi \cite{LS} for the product equation.
Here the two viscosity inequalities give a Harnack constant independent
of the Lipschitz bound on $u$.

Below the critical order we ask whether every locally Lipschitz
entire weak supersolution can be approximated by weak solutions at
fixed coefficient and infimum. The first-order iteration of Dacorogna
and Marcellini \cite{DM} prescribes a set of admissible gradients.
Here changing the function in one cell changes the prescribed
gradient magnitude throughout the group.

\subsection{Main results}\label{sec:main-results}
We call a contact \emph{noncharacteristic} if the test function has
nonzero horizontal gradient there. Definition~\ref{def:visc} requires
only such contacts. On balls of constancy the weak equation also
gives an exterior integral identity.

For a Kor\'anyi ball $B=B_r(x)$, write $F_B=\av{F}{B}=|B|^{-1}\int_B F\dd y$.
A locally integrable scalar or vector field $F$ on $\Omega$ has
\emph{locally vanishing mean oscillation}, written $F\in\VMO_{\loc}(\Omega)$,
if for every open set $U\Subset\Omega$,
\[
 \omega_{F,U}(t):=\sup_{\substack{B=B_r(x)\subset U\\0<r\le t}}
                 \av{|F-F_B|}{B}\longrightarrow 0
                 \qquad\text{as }t\downarrow0.
\]

\begin{theorem}[Sharp order threshold for the viscosity inequalities]\label{weak}
Let $u$ be a positive weak solution of \eqref{eq:weakM} in an open set
$\Omega$. Suppose that one of the following conditions holds.
\begin{enumerate}
\item[\textup{(i)}] $u$ is locally $d$-Lipschitz and $\sigma\ge d_0$.
\item[\textup{(ii)}] $\D u\in\VMO_{\loc}(\Omega)$, at any order $s$.
\end{enumerate}
Then $u$ admits a strictly positive continuous representative that is a
viscosity solution in $\Omega$ and satisfies $\I_b^{\mathrm{ext}}[u](x)=0$
on every ball of constancy $B_b(x)\Subset\Omega$, where
$\I_b^{\mathrm{ext}}$ is the exterior integral in \eqref{eq:patch}.

In \textup{(i)} the representative is locally $d$-Lipschitz.
In \textup{(ii)} it suffices that $u\in W^{2,Q}_{H,\loc}(\Omega)$.

If $\sigma<d_0$, then for every $p\in\R$, $q>0$, $\tau\ge0$ and
$M,\kappa>0$ there are $r>0$ and a bounded, strictly positive, globally
$d$-Lipschitz function on $\HH$ that solves \eqref{eq:weakM} weakly in
$B_r(o)$ but fails a noncharacteristic upper test at $o$.
\end{theorem}

At $\sigma=d_0$, continuity alone is insufficient. For $m=2$, $s=1/2$,
$p=0$, $q=1$ and $M=1$, Proposition~\ref{cusp} gives a bounded continuous counterexample for every $\kappa>0$. The Harnack ratio of this family
grows linearly with $\kappa$ as $\kappa\to\infty$.

\begin{corollary}[Harnack inequality and rigidity]\label{har}
Let $u$ be a positive weak solution of \eqref{eq:weakM} in $B_{2T}(z)$
satisfying \textup{(i)} or \textup{(ii)} of Theorem~\ref{weak}.
For its continuous representative,
\begin{equation}\label{harnack}
 \sup_{B_T(z)}u\le C\av{u^{d_0}}{B_{2T}(z)}^{1/d_0}
          \le C^2\inf_{B_T(z)}u,
\end{equation}
where $C=C(n,m,s,p,q)\ge1$ is independent of $M,\kappa,\tau,z,T$,
the size of the tail and the bounds in \textup{(i)} or \textup{(ii)}.

Every positive entire weak solution satisfying either hypothesis
locally throughout $\HH$ is constant. The same holds for nonnegative
solutions when $\tau>0$ or $p\ge0$, with $0^0=1$.
\end{corollary}

Corollary~\ref{har} relaxes the continuity assumption on the horizontal
gradient in \cite[Corollary~1.6]{Comp} in two ways. Local vanishing mean
oscillation suffices at every order. For $\sigma\ge d_0$, local Lipschitz
continuity of $u$ suffices without an oscillation hypothesis on $\D u$.
Theorem~\ref{weak} supplies both tests needed for the viscosity Harnack
inequality of \cite[Theorem~1.1]{Comp}. Lemma~\ref{low} allows us to
use the full ball $B_{2T}(z)$ in \eqref{harnack}. Under the energy
assumptions alone, entire weak solutions can be essentially unbounded
for some exponents with $d_0\le\sigma<2n$ (Proposition~\ref{power}).

For fixed parameters in \eqref{eq:weakM}, let $X$ consist of locally
$d$-Lipschitz functions $u\colon\HH\to(0,\infty)$ satisfying \eqref{tail}.
For $c\ge0$ put $X_c=\{u\in X:\inf_{\HH}u=c\}$. In particular, members
of $X_0$ are strictly positive at every point. Write $\Sol$ and $\SupSol$
for the entire weak solutions and supersolutions in $X$, respectively.
We take closures in the indicated spaces for the topology of locally
uniform convergence. The ambient space matters because the infimum
can change under locally uniform convergence (see Section~\ref{sec:passage-low}).

\begin{theorem}[Approximation and gradient loss]\label{th:closure}
Let $\sigma<d_0$. Then
\begin{equation}\label{eq:closure}
 \cl{\Sol}{X}=\SupSol,\qquad
 \cl{\Sol\cap X_c}{X_c}=\SupSol\cap X_c .
\end{equation}
For each $u\in\SupSol\cap X_c$ there are $u_i\in\Sol\cap X_c$ such
that $u_i\le u$ and $u_i\to u$ locally uniformly, uniformly on $\HH$
if $u$ is bounded. If $u(z,t)=U(|z|,|t|)$, all $u_i$ may be chosen with
this symmetry. As $i\to\infty$,
\[
 \D u_i\rightharpoonup\D u\ \text{in }L^2_{\loc},\qquad
 |\D u_i|^2\longrightarrow
 \left(\frac{\PP u}{M(\tau+u)^p}\right)^{2/q}\ \text{in }L^\infty_{\loc}.
\]
In particular, for every nonnegative $\zeta\in C_c^\infty(\HH)$,
\begin{equation}\label{eq:loss}
 \lim_{i\to\infty}\int_{\HH}\zeta|\D u_i-\D u|^2\dd x
 =\int_{\HH}\zeta\left[\left(\frac{\PP u}{M(\tau+u)^p}\right)^{2/q}
                      -|\D u|^2\right]\dd x .
\end{equation}
For this sequence, $\D u_i\to\D u$ strongly in $L^2_{\loc}$ if and
only if $u\in\Sol$.
\end{theorem}

Both closures in \eqref{eq:closure} are taken at fixed $M$.
Formula~\eqref{eq:loss} describes the sequence constructed in the proof.
If $u(x)\ne u(y)$, then $u_i(x)\ne u_i(y)$ for all large $i$. Thus, for
$\sigma<d_0$, nonconstant weak solutions and nonconstant weak
supersolutions in $X_c$ exist for exactly the same parameters.

Let $Y$ consist of continuous functions $u\colon\HH\to(0,\infty)$ satisfying
\eqref{tail} and
\[
 u\in W^{s,m}_{\loc}(\HH)\cap W^{1,1}_{H,\loc}(\HH),\qquad
 (\tau+u)^p|\D u|^q\in L^1_{\loc}(\HH).
\]
Define $Y_c$ by prescribing $\inf_{\HH}u=c$ as above. We have
$X_c\subset Y_c$. The infimum of $\tau+u$ is $a=\tau+c$. For $\sigma<Q$ set
\[
 \gamma=\frac{Q-\sigma}{d_0},\qquad
 S_Q(p,q)=(Q-\sigma)p+(Q-\sigma+d_0)q,\qquad
 p_*(q)=d_0-q+\frac{\sigma-q}{\gamma}.
\]
For $\sigma<\min\{d_0,Q\}$, write $\Sigma=\{x\in\HH:\rho(x)=1\}$.
For each bounded lower semicontinuous $\psi$ on $[0,1]$ with $\min\psi=0$,
put $W_\psi(x)=-\log\rho(x)+\psi(|z|/\rho(x))$ for $x=(z,t)\ne o$.
For $0<b<\gamma$, let $\I_r^b$ denote the operator in \eqref{eq:patch}
with $J_m(\xi)$ replaced by $J_m((1-e^{-b\xi})/b)$ in both integrals.
Following \cite[(1.8) and (1.10)]{Comp}, set
\[
 \mathfrak c(b)=\sup_\psi\ \inf_{\omega,r,\phi}
       \frac{\I_r^b[\phi,W_\psi](\omega)}{|\D\phi(\omega)|^\sigma},
 \qquad
 M_H=M_H(\kappa)=\max_{0<b<\gamma} b^{d_0-\sigma}\mathfrak c(b).
\]
The infimum is over $\omega\in\Sigma$, $0<r<1/2$ and functions $\phi$
of class $C^2$ near $\overline{B_r(\omega)}$ that touch $W_\psi$ from
below at $\omega$ on $B_r(\omega)$ with $\D\phi(\omega)\ne0$.
At $(p,q)=(d_0-\sigma,\sigma)$, $M_H$ is the largest coefficient for
which \eqref{eq} admits a nonconstant positive viscosity supersolution
of infimum zero \cite[Theorems~1.3 and~1.4, (1.10)]{Comp}.
The construction in \cite[Theorem~1.5(ii)]{Comp} gives a weak
supersolution in $X_0$ at $M_H$. We obtain a nonconstant weak
\emph{solution} at the same coefficient. This solution attains the
minimum in Corollary~\ref{cor:norm-low}. Preserving $M$ is essential
here because the rescaling $u(x)\mapsto\ell u(\delta_R x)$ leaves it
unchanged for all $\ell,R>0$.

\begin{theorem}[Existence with a prescribed infimum]\label{th:weakexist}
If $\sigma\ge\min\{d_0,Q\}$, every member of $\Sol$ is constant.
If $\sigma<\min\{d_0,Q\}$, the necessary and sufficient conditions
for a nonconstant solution in $\Sol\cap X_c$ are as follows.
\[
\renewcommand{\arraystretch}{1.27}
\begin{array}{lcc}
\toprule
 &a=0&a>0\\
\midrule
0<q<\sigma & p>p_*(q)&\text{never}\\
q=\sigma &p>d_0-\sigma\ \text{or}\ (p=d_0-\sigma,\ M\le M_H)&\text{never}\\
q>\sigma &\text{all }p,M&\text{all }p,M\\
\bottomrule
\end{array}
\]
Whenever existence holds, there is a bounded nonconstant weak solution
$u(z,t)=U(|z|,|t|)$ tending to $c$ at infinity. For $a>0$ it may be
chosen globally $d$-Lipschitz.

For $\sigma<d_0$ the same criterion holds for nonconstant weak
supersolutions in $X_c$. In this range, if $q\ge1$, it also holds for
nonconstant weak solutions and supersolutions in $Y_c$. These assertions
include constancy when $\sigma\ge Q$.
\end{theorem}

The criterion for $Y_c$ concerns existence alone. Theorem~\ref{th:closure}
gives approximation in $X_c$ and implies no gain in regularity for an
arbitrary solution in $Y_c$.

\begin{corollary}[Positive prescribed infimum]\label{cor:positive}
Fix $c>0$, $p\in\R$, $q>0$ and $M,\kappa>0$. Equation~\eqref{eq}
admits a nonconstant weak solution in $X_c$ if and only if
\begin{equation}\label{eq:allorders}
                     sm<\min\{m-1,q,Q\}.
\end{equation}
In this range one can choose a bounded, globally $d$-Lipschitz solution
of the form $U(|z|,|t|)$ tending to $c$ at infinity.
\end{corollary}

The local threshold and the existence criterion are distinct.
For $m=2$, $s=1/3$ and $q=1/2$, Theorem~\ref{weak} gives a local
counterexample for every $p$, yet \eqref{eq:allorders} rules out
nonconstant entire weak solutions with positive infimum in $X$.

Cylindrical symmetry means dependence on $(|z|,t)$ alone. The solutions
constructed in Theorem~\ref{th:weakexist} are also even in $t$. Kor\'anyi radiality about $x_0$
requires that $u(x_0 x)$ depend on $x=(z,t)$ only through $\rho(z,t)$.
This stronger symmetry forces constancy even in the range of existence.

\begin{theorem}[Radial rigidity]\label{th:radweak}
Let $\sigma<d_0$ and let $f$ be positive and continuous on $(0,\infty)$.
If $u\in X$ solves $\PP u=f(u)|\D u|^q$ weakly throughout $\HH$ and
$u(x)=V(d(x_0,x))$ for some $x_0\in\HH$, then $u$ is constant.
No monotonicity of $V$ is assumed. For every $0<s<1$ and $1<m<\infty$,
any entire weak solution of \eqref{eq:weakM} in $X$ that is Kor\'anyi
radial about some point is constant.
\end{theorem}

In the opening example ($m=2$, $p=0$, $q=1$, $0<s<1/2$), for each
$c>0$ there is a bounded nonconstant Kor\'anyi radial weak supersolution
in $X_c$ \cite[Theorems~1.4 and~1.5(ii)]{Comp}. Theorem~\ref{th:closure}
approximates it uniformly by cylindrically symmetric weak solutions
with the same $M$ and $c$. All sufficiently close approximants are
nonconstant. By Theorem~\ref{th:radweak}, none of these is Kor\'anyi
radial about any center.

Every nonconstant $u\in\Sol$ satisfies $\D u\notin\VMO_{\loc}$ by
Corollary~\ref{har}. Proposition~\ref{pr:slope} quantifies the failure
of upper tests. The slopes of upper supports can be arbitrarily small
relative to the gradient magnitude prescribed at the contact.

\subsection{Outline of the proofs}
At a contact, weak comparison gives a weighted average of the source.
To recover the value prescribed by the test function, we estimate
the weighted oscillation of the horizontal gradient. For gradients in
$\VMO_{\loc}$ we adapt a covering to the weight. For $\sigma>d_0$ we
first obtain compactness of the rescaled gradients. An annular estimate
at moving contacts then relates the weight to the volume of the sets
on which we have strong convergence.

At $\sigma=d_0$ the gain in the difference estimates disappears.
We linearize at a nonzero horizontal slope. Integrating the angular
weight with either endpoint fixed controls the nonlinear remainder.
A Fourier transform in the central variable gives coercivity in the
presence of a constant drift. To apply these estimates, we argue by
contradiction. A failed test gives an envelope of the error in the
affine approximation. Weak comparison on the coincidence set and
reflection of the central component of jumps off that set force the
normalized gradient to be bounded away from zero on most of a fixed
ball. The local estimate in Theorem~\ref{tools} forces the same
gradient to converge to zero in $L^2$ on that ball.

For $\sigma<d_0$ we truncate a nonconstant weak supersolution from
above to make the inequality strict on compact sets. On each cell we
prescribe the gradient magnitude while keeping the boundary values.
At fixed truncation height, control of the nonlocal operator and of the
scalar products of successive gradients gives strong $L^2_{\loc}$
convergence. The defect in \eqref{eq:loss} arises only when we let the
truncation height tend to the supremum.

For $\sigma<\min\{d_0,Q\}$, Proposition~\ref{pr:lower-low} gives all
lower tests for weak supersolutions in $X_c$, even for $0<q<1$. We can thus
apply the supersolution classification of \cite[Theorem~1.3]{Comp}
to $\tau+u$. Conversely, a single fixed-height construction from
Section~\ref{sec:low-order} gives equality at the prescribed $M$ and $c$.

For a radial solution at low orders, continuity of $\PP u$ extends
the equation to the central axis in the form $\PP u(0,t)=0$ after
translation of the center to the identity. Every gauge sphere meets
this axis. We can therefore balance the two signs of the integral at
a maximum of a weighted profile, without assuming radial monotonicity.

The paper is organized as follows. Section~\ref{sec:tests} gives the
definitions and the full tail estimate. Section~\ref{sec:weak} treats
the VMO case and the range $\sigma>d_0$. Sections~\ref{sec:lin}
and~\ref{sec:critical} prove the critical estimates and apply them
at contacts. Section~\ref{sec:examples} gives the Harnack inequality
and the counterexamples. Sections~\ref{sec:low-order} and~\ref{sec:weakexist}
prove the approximation and existence theorems. Section~\ref{sec:rigidity}
proves radial rigidity and returns to the opening example.
Appendix~\ref{app} treats $\sigma\ge Q$ by capacity.

\section{Weak solutions and noncharacteristic tests}\label{sec:tests}
\subsection{Geometry and notation}
Our conventions follow \cite[Section~2.1]{Comp}. For background on
homogeneous groups see \cite{FS}. Write $x=(z,t)\in\mathbb C^n\times\R$,
$z=x'+iy'$, $\pi x=z$ and $\mathcal J z=(y',-x')$ in real coordinates.
The group law and the dilations are
\[
 x(w,v)=(z+w,t+v+2\langle\mathcal Jz,w\rangle),\qquad
 \delta_r(z,t)=(rz,r^2t),\quad \rho(z,t)=(|z|^4+t^2)^{1/4}.
\]
Here $x^{-1}=(-z,-t)$, $d(x,y)=\rho(x^{-1}y)$, $B_r=B_r(o)$ and $B_r(x)=xB_r$. The triangle inequality follows by expanding $\rho(xy)^2$ as a two-dimensional Euclidean norm and using
$\langle z,w\rangle^2+\langle\mathcal J z,w\rangle^2\le |z|^2|w|^2$.
Lebesgue measure is invariant under both translations and $|B_r|=|B_1|r^Q$.
The radial measure is $Q|B_1|r^{Q-1}\dd r$. With $\mathsf T=2\partial_t$,
the horizontal fields satisfy
\[
 X_j=\partial_{x'_j}+2y'_j\partial_t,\quad
 Y_j=\partial_{y'_j}-2x'_j\partial_t,\quad
 [X_j,Y_k]=-2\delta_{jk}\mathsf T \quad(1\le j,k\le n).
\]
Write $(\mathsf X_1,\ldots,\mathsf X_{2n})=(X_1,\ldots,X_n,Y_1,\ldots,Y_n)$.
Thus $\Delta_b=\frac12\sum_{i=1}^{2n}\mathsf X_i^2$ and
\[
 \D=\nabla_z+2\mathcal J z\,\partial_t,\qquad
 \D^2 v=(\mathsf X_i\mathsf X_jv)_{i,j=1}^{2n},\qquad
 \diff_gv(x)=v(x)-v(xg).
\]
All ordered horizontal derivatives are used in $W^{2,Q}_{H,\loc}$.
For a unit vector $e\in\R^{2n}$ write $X_ev=e\cdot\D v$.
Each $\mathsf X_j$ has zero divergence. The horizontal line through $x$ in a unit direction $e$ is parametrized by $x(\upsilon e,0)$. A horizontal polygon of length at most $3\rho(g)$ joins $o$ to $g=(z,t)$. First follow the horizontal component $z$, then trace a square of side $\sqrt{|t|}/2$ in a conjugate pair of directions, with the orientation chosen to produce $t$. Differentiation along horizontal lines gives $\|\D v\|_\infty\le\Lip v$ for Lipschitz $v$. Conversely, a locally bounded horizontal gradient yields a locally Lipschitz representative by smoothing and integration along these paths.

For a ball $B=B_r(x)$ write $v_B=\av{v}{B}$ and $CB=B_{Cr}(x)$. We use a Poincar\'e inequality with a fixed enlargement of the ball (see Jerison \cite{Jer} for the general theory of H\"ormander vector fields). In our notation it reads
\begin{equation}\label{poincare}
 \av{|v-v_B|}{B}\le C_n r\av{|\D v|}{7B}.
\end{equation}
To prove it, average $|v(y)-v(yg)|$ over $y\in B$ and $yg\in B$. For each $g\in B_{2r}$ the translated polygon starting at $y$ stays in $7B$. Integrate first in $y$, using right invariance of measure at each point of the path, and then in $g$. This gives \eqref{poincare}. Approximation by left convolution extends the inequality from smooth functions to $W^{1,1}_{H,\loc}$, the space of locally integrable functions whose distributional horizontal derivatives are locally integrable. We also use the differentiation theorem for balls and the maximal inequality for exponents greater than one, both consequences of doubling and the fivefold covering lemma. We use $C$ and $c$ for positive constants that may vary, reserving $c$ for the prescribed infimum whenever one is fixed.

\subsection{The weak formulation}
For an open set $D$ and $0<\beta<1$, $1<l<\infty$, write
\[
 [w]_{W^{\beta,l}(D)}^l=\iint_{D\times D}
             \frac{|w(x)-w(y)|^l}{d(x,y)^{Q+\beta l}}\dd x\dd y .
\]
A weak solution of \eqref{eq:weakM} belongs to
$\tail\cap W^{s,m}_{\loc}(\Omega)\cap W^{1,1}_{H,\loc}(\Omega)$.
We require $f=(\tau+u)^p|\D u|^q$ to be defined almost everywhere and
locally integrable. With $\diff u=u(x)-u(y)$ and $K(x,y)=d(x,y)^{-Q-\sigma}$,
the weak identity is
\begin{equation}\label{weakform}
 \E(u,\xi):=\frac{\kappa}{2}\iint_{\HH\times\HH}
       J_m(\diff u)\diff\xi\, K(x,y)\dd x\dd y
       =M\int_\Omega f\xi\dd x,\qquad \xi\in C_c^\infty(\Omega).
\end{equation}
For supersolutions and subsolutions we take $\xi\ge0$ and replace equality
by $\ge$ and $\le$, respectively. We also allow a signed $v$ with
prescribed datum $g\in L^1_{\loc}(\Omega)$ in place of $Mf$.

The pairing estimate in \cite[Lemma~5.1]{Comp} extends to locally
unbounded functions.
Let $K_0\Subset D\Subset\Omega$, with $D$ open and bounded. For
$\xi\in W^{s,m}(\HH)$ supported in $K_0$, H\"older's inequality bounds
the part on $D\times D$ by
$\frac\kappa2 [u]_{W^{s,m}(D)}^{d_0}[\xi]_{W^{s,m}(D)}$.
For $x\in K_0$, separation and \eqref{tail} give
\[
 \int_{D^c}|J_m(u(x)-u(y))|K(x,y)\dd y
 \le C_{K_0,D}\big(|u(x)|^{d_0}+\mathcal T_{s,m}(u)\big).
\]
This bound lies in $L^{m/d_0}(K_0)$ even for locally unbounded $u$.
The pairing is therefore continuous under convergence in energy and in
$L^m$ on a fixed compact support. Left convolution with smooth nonnegative
approximate identities gives this convergence since simultaneous left
translations preserve the kernel and act strongly continuously on the
$L^m$ difference quotients. The supports stay in a common compact subset
of $\Omega$. For continuous tests the convergence is uniform. For bounded
tests, take a subsequence converging almost everywhere and use the uniform
bound to pass to the limit against the datum. Thus all bounded energy
tests with compact support are admissible, with nonnegativity preserved
when needed.

\subsection{Noncharacteristic tests and balls of constancy}
As in \cite{BI,KKL}, we evaluate the local part on a test function and
the exterior part on the solution. For $B_b(x)\Subset\Omega$ and
$\phi\in C^2$ in a neighborhood of $\overline B_b(x)$, set
\begin{equation}\label{eq:patch}
\begin{aligned}
 \I_b[\phi,u](x)&=\kappa\pv\!\int_{B_b}
 \frac{J_m(\diff_h\phi(x))}{\rho(h)^{Q+\sigma}}\dd h+\I_b^{\mathrm{ext}}[u](x),\\
 \I_b^{\mathrm{ext}}[u](x)&=\kappa\int_{B_b^c}\frac{J_m(\diff_hu(x))}{\rho(h)^{Q+\sigma}}\dd h .
\end{aligned}
\end{equation}
Here $C^2$ refers to ordinary real coordinates. We use
$\I_b[\phi,u](x)$ whenever the local principal value over concentric
gauge balls exists. Lemma~\ref{pvlemma} ensures this at nonzero
horizontal slope. For $\sigma<d_0$, the local integral converges
absolutely at every $C^2$ contact, including those of zero slope.

\begin{definition}\label{def:visc}
Let $G(x,t,P)$ be continuous on the range under consideration.
A finite measurable $u\in\tail$, lower semicontinuous in $\Omega$, is
a viscosity supersolution of $\PP u=G(x,u,\D u)$ if, whenever
$\phi(x)=u(x)$, $\phi\le u$ on $B_b(x)$ and $\D\phi(x)\ne0$,
\[
        \I_b[\phi,u](x)\ge G(x,u(x),\D\phi(x)).
\]
For a viscosity subsolution we require upper semicontinuity and reverse
both inequalities. A viscosity solution satisfies both conditions.
\end{definition}

We follow \cite[Definition~2.5]{Comp}, allowing $G$ to depend also on $x$. For
\eqref{eq:weakM} we take $G(x,t,P)=M(\tau+t)^p|P|^q$, with $\tau+t>0$
if $p<0$, and allow $\tau+t=0$ if $p\ge0$. Signed functions occur when
passing to $-u$. By monotonicity of $J_m$ it suffices to check the tests
on arbitrarily small supporting balls. A $C^2$ pointwise solution with
finite principal values satisfies both tests by comparison of truncated
integrals. When $G(x,t,0)=0$, it also satisfies the exterior identity
on balls of constancy.

We verify the identity on balls of constancy directly. If a continuous
representative of a weak solution equals $c$ on $D=B_b(x)$, its
horizontal gradient and the source vanish almost everywhere in $D$.
For every $\xi\in C_c^\infty(D)$, symmetry in \eqref{weakform} gives
\[
 0=\int_D \xi(z)\left(\kappa\int_{D^c}
           J_m(c-u(y))K(z,y)\dd y\right)\dd z .
\]
The expression in parentheses is continuous in $D$ by \eqref{tail}
and separation on compact subsets. It vanishes everywhere in $D$,
in particular at $z=x$, where it equals $\I_b^{\mathrm{ext}}[u](x)$. Weak inequalities
give the corresponding signs.

\begin{lemma}[Principal values at nonzero slope]\label{pvlemma}
Suppose that for $\rho(h)<b$ one has
\[
 \diff_h\phi(x)=-P\cdot\pi h+e(h),\qquad
 0<P_{\min}\le |P|\le P_{\max},\qquad |e(h)|\le H\rho(h)^2 .
\]
If $Hb\le C_0$, then
\[
 \int_{B_b}\frac{|J_m(\diff_h\phi(x))-J_m(-P\cdot\pi h)|}
                     {\rho(h)^{Q+\sigma}}\dd h
       \le C H b^{m-\sigma}.
\]
Here $C$ depends only on $n,m,s,P_{\min},P_{\max},C_0$. In particular the principal
value exists, uniformly on compact sets where $\phi$ is $C^2$ and
$|\D\phi|$ is bounded away from zero.
\end{lemma}
\begin{proof}
Write $h=\delta_t(w,v)$ on $t/2<\rho(h)<t$ and factor $t^{d_0}$
out of the numerator. The normalized perturbation has size at most $Ht$.
For $d_0\ge1$ use local Lipschitz continuity of $J_m$ on the resulting
bounded interval. For $0<d_0<1$ we have
\begin{equation}\label{scalar}
 |J_m(l+z)-J_m(l)|\le C|z|\,|l|^{d_0-1}\qquad(l\ne0).
\end{equation}
This follows by the mean value theorem for $|z|<|l|/2$ and the
$d_0$-H\"older bound otherwise. The integral of
$|P\cdot w|^{d_0-1}$ on the normalized annulus is uniformly bounded
by slicing in the direction of $P$, since $\int_0^1 r^{d_0-1}\dd r<\infty$.
Each annulus contributes at most $CHt^{d_0+1-\sigma}$.
Sum over $t=2^{-j}b$, $j\ge0$, and use $m-\sigma>0$.
The subtracted term integrates to zero on concentric annuli by inversion.
For a smooth test, Taylor expansion along the group product gives the
claimed remainder with $P=\D\phi(x)$, including the central increment of
order $\rho(h)^2$.
\end{proof}

\begin{remark}
The choice of representative matters even with a prescribed zero source.
The function $v=\mathbf1_{\{o\}}$ represents the zero weak solution, and is
upper semicontinuous. On $B_b$ with $0<b<1$, the affine function
$\phi(x)=1+(\pi x)_1$ touches this representative from above at $o$.
Its local integral is zero by oddness, but
$\I_b[\phi,v](o)=\kappa Q|B_1|b^{-\sigma}/\sigma>0$.
Thus upper semicontinuity alone does not suffice for the upper test.
The continuous representative here is zero and satisfies both tests.
In the counterexample of Theorem~\ref{weak}, the continuous representative
itself fails an upper test.
\end{remark}

\subsection{A bound for the full tail}
The next estimate gives strict positivity before we evaluate
$(\tau+u)^p$ at a contact. It also controls the mean over the
full ball in \eqref{harnack}.

\begin{lemma}\label{low}
Suppose that $u\ge0$ almost everywhere on $\HH$, that \eqref{tail} holds,
and that $u\in W^{s,m}_{\loc}(B_{2R}(z))$ satisfies
$\E(u,\xi)\ge0$ for every nonnegative $\xi\in C_c^\infty(B_{2R}(z))$.
Then
\begin{equation}\label{fulltail}
 R^\sigma\int_{\HH}
 \frac{u(y)^{d_0}}{\max\{R,d(z,y)\}^{Q+\sigma}}\dd y
 \le C\big(\mathop{\rm ess\,inf}_{B_R(z)}u\big)^{d_0} ,
\end{equation}
where $C$ depends only on $n,m,s$.
\end{lemma}
\begin{proof}
Left translation and dilation reduce the proof to $z=o$, $R=1$. Write the left side as
$F$, which is finite by \eqref{tail}. Assume $F>0$. For a level $l>0$ put
$w=(l-u)_+$ and test with $\xi=\eta^m w$, where $0\le\eta\le1$ is a
Lipschitz cutoff compactly supported in $B_2$. Such tests are admissible
by the approximation above. We order each pair so that $u(x)<u(y)$,
since ties contribute zero. Set
\[
 G(x,y)=J_m(u(x)-u(y))(\xi(x)-\xi(y)).
\]
\emph{An estimate for ordered pairs.} On a pair with $G>0$ we have $w(x)>w(y)>0$ and $\eta(y)>\eta(x)$.
In particular $u(y)<l$ and $y\in\supp\eta$. We claim that
\begin{equation}\label{positivepair}
 G_+(x,y)\le C l^m|\eta(x)-\eta(y)|^m
                 \mathbf1_{\{u<l\}\cap\supp\eta}(y).
\end{equation}
Indeed, if $\eta(x)\le\eta(y)/2$, use $u(y)-u(x)\le l$ and
$\xi(y)\le l\eta(y)^m$. Otherwise positivity gives
\[
 (w(x)-w(y))\eta(x)^m
 <w(y)(\eta(y)^m-\eta(x)^m)
 \le m l\eta(y)^{m-1}(\eta(y)-\eta(x)).
\]
It follows that $u(y)-u(x)\le C l|\eta(y)-\eta(x)|/\eta(y)$.
Multiplying its $d_0$-th power by $ml\eta(y)^{m-1}|\eta(y)-\eta(x)|$,
which bounds $\xi(y)-\xi(x)$ from above, gives \eqref{positivepair}. Consequently, for
$\Lip\eta\le L$ and $L\ge1$,
\begin{equation}\label{pairloss}
 \iint_{u(x)<u(y)}G_- K\dd x\dd y
 \le \iint_{u(x)<u(y)}G_+ K\dd x\dd y
 \le C L^m l^m|\{u<l\}\cap\supp\eta| .
\end{equation}
The first bound follows from the weak supersolution inequality. For
the second, use $|\eta(x)-\eta(y)|\le L\min\{d(x,y),1\}$ in
\eqref{positivepair} and integrate in $x$ first. The radial integral
is finite since $0<\sigma<m$.

\emph{The initial sublevel set.} Choose $k=\varepsilon F^{1/d_0}$ with $\varepsilon>0$ to be fixed.
First take $l=2k$ and $\eta=1$ on $B_{3/2}$, with $\Lip\eta\le4$.
If $x\in B_{3/2}$, $u(x)<k$ and $u(y)>4k$, then
$\xi(x)\ge k$, $\xi(y)=0$ and $u(y)-u(x)\ge3u(y)/4$. Thus
$G_-(x,y)\ge c k u(y)^{d_0}$ and
$d(x,y)\le 3\max(1,\rho(y))$. The part of $F$ over $u\le4k$ is at most
$C k^{d_0}=C\varepsilon^{d_0} F$, since the weight in \eqref{fulltail}
is integrable. Take $\varepsilon$ small enough that at least half of $F$
comes from $u>4k$. By \eqref{pairloss},
\[
 kF\,|\{u<k\}\cap B_{3/2}|\le C k^m,\qquad
 |\{u<k\}\cap B_{3/2}|\le C\varepsilon^{d_0} .
\]

\emph{Iteration.} Put $r_j=1+2^{-j-1}$, $l_j=k(1/2+2^{-j-1})$,
$E_j=B_{r_j}\cap\{u<l_j\}$ and $V_j=|E_j|$ for $j\ge0$.
In \eqref{pairloss} use $l=l_j$ and a cutoff supported in $B_{r_j}$,
equal to one on $B_{r_{j+1}}$ and satisfying $\Lip\eta\le C2^j$.
For $x\in E_{j+1}$ and $y\in B_{r_j}\setminus E_j$ we have
$G_-\ge(l_j-l_{j+1})^m$. If $V_j>0$ and
$t_j=(2V_j/|B_1|)^{1/Q}\le r_j-r_{j+1}$, then $B_{t_j}(x)$ lies in
$B_{r_j}$ and at least $V_j$ of its volume is outside $E_j$.
The integral of $K(x,\cdot)$ on that portion is at least
$cV_j^{-\sigma/Q}$. Hence
\[
 (k2^{-j-2})^m V_{j+1} V_j^{-\sigma/Q}
     \le C2^{jm}k^m V_j,\qquad
 V_{j+1}\le C_1 2^{2jm}V_j^{1+\sigma/Q}.
\]
If some $V_j=0$ we are done. Otherwise choose
$\lambda>\max(Q,2mQ/\sigma)$ and $d_*>0$ so small that
$(2d_*/|B_1|)^{1/Q}\le1/4$ and $C_1 d_*^{\sigma/Q}\le2^{-\lambda}$.
Decreasing $\varepsilon$ gives $V_0\le d_*$. Induction yields
$V_j\le d_*2^{-\lambda j}$ and verifies the radius condition at each step.
Since $B_1\cap\{u<k/2\}\subset E_j$ and $V_j\to0$ as $j\to\infty$,
we obtain $u\ge k/2$ almost everywhere in $B_1$, proving~\eqref{fulltail}.
\end{proof}

In particular, a continuous nonnegative weak supersolution of $\PP u\ge0$
which vanishes at any interior point is zero almost everywhere on the
whole group. This applies to a continuous representative of a weak
solution of \eqref{eq:weakM} because its source is nonnegative almost everywhere.
The argument requires no value of a negative power at zero.

For a constant interior ball one can also check \eqref{fulltail}
directly. If $u=c$ in $B_R(z)$, then $\I_R^{\mathrm{ext}}[u](z)\ge0$
by the weak inequality. For $t\ge0$,
$J_m(c-t)\le 2c^{d_0}-2^{-d_0}t^{d_0}$, as follows by splitting at
$t=2c$. Integration outside $B_R(z)$ bounds the exterior part of
\eqref{fulltail} by $C c^{d_0}$. The interior part equals $|B_1|c^{d_0}$.

\section{Weighted contact estimates and gradient compactness}\label{sec:weak}
We prove the two viscosity inequalities under hypothesis \textup{(ii)}
of Theorem~\ref{weak} and under \textup{(i)} when $\sigma>d_0$.
In Sections~\ref{sec:weak}--\ref{sec:examples} we divide \eqref{eq:weakM}
by $M$, write $\kappa$ for $\kappa/M$ and thus take $M=1$.
In particular the parameter in Proposition~\ref{cusp} is the original
ratio $\kappa/M$. We restore both coefficients in Section~\ref{sec:low-order}.

\subsection{Comparison with a patch}
We give a local upper-contact version of \cite[Lemma~5.2, (5.1)]{Comp}.
The function may change sign, and we require a nonzero horizontal
gradient of the support only at the contact point.
\begin{lemma}\label{weakcomp}
Let $D=B_b(x_0)$ and let $v\in\tail$ be continuous near $\overline D$.
Suppose $\PP v\le g$ weakly near $x_0$, with $g\in L^1_{\loc}$ there.
Let $\Phi$ be a $C^2$ strict upper support for $v$ at $x_0$ on
$\overline D$, with $\D\Phi(x_0)\ne0$. Set
\[
 w=v-\Phi,\qquad E_\delta=\{x\in D:w(x)>-\delta\},\qquad
 \chi_\delta=(\delta+w)_+\mathbf1_D .
\]
Then
\begin{equation}\label{comparison}
 \I_b[\Phi,v](x_0)\le
      \liminf_{\delta\downarrow0}\frac{\int\chi_\delta g}{\int\chi_\delta}.
\end{equation}
In particular, any essential upper bound for $g$ near $x_0$ bounds
every upper patched value at a contact of nonzero slope.

If instead $\PP v\ge g$ weakly near $x_0$ and $\Phi$ is a strict
$C^2$ lower support with $\D\Phi(x_0)\ne0$, then \eqref{comparison}
holds with the inequality reversed, $\limsup$ in place of $\liminf$
and $\chi_\delta=(\delta+\Phi-v)_+\mathbf1_D$.
\end{lemma}
\begin{proof}
Define $P_\delta=\Phi-\delta$ in $D$ and $P_\delta=v$ outside $D$. Strict contact ensures that the supports of $\chi_\delta=(v-P_\delta)_+$ shrink to $x_0$ and hence stay away from $\partial D$ for all small $\delta$. The positive part preserves local energy. Separation of the support from $\partial D$ gives finite energy for the zero extension. By monotonicity, for every pair of endpoints,
$[J_m(\diff v)-J_m(\diff P_\delta)]\diff\chi_\delta\ge0$.
This includes pairs across $\partial D$. Thus
\[
 \int\chi_\delta\PP P_\delta=\E(P_\delta,\chi_\delta)
        \le\E(v,\chi_\delta)\le\int\chi_\delta g .
\]
To justify the equality, first truncate symmetrically. In a fixed neighborhood of the shrinking supports, $|\D\Phi|$ is bounded away from zero. Lemma~\ref{pvlemma} therefore gives a uniform $O(t^{m-\sigma})$ bound for the contribution from a ball of radius $t$. Away from this neighborhood use the fixed physical integration variable and \eqref{tail}. These estimates justify removal of the truncation and show that
$\PP P_\delta(x)\to\I_b[\Phi,v](x_0)$ as $(x,\delta)\to(x_0,0)$. No energy bound across $\partial D$ is needed for $P_\delta$. Dividing by $\int\chi_\delta>0$ and taking the lower limit gives \eqref{comparison}. For a nonstrict contact add $\eta\rho(x_0^{-1}\cdot)^4$ to the support, apply the comparison and then let $\eta\downarrow0$. If necessary, first reduce the test radius and then use monotonicity of the patched value. For the lower estimate, apply the upper estimate to $-v$ with datum $-g$ and upper support $-\Phi$.
\end{proof}

For continuous $g$ the average in \eqref{comparison} tends to $g(x_0)$.
In \eqref{eq:weakM} we must also control the gradient. Whenever a
continuous representative exists, it is strictly positive by
Lemma~\ref{low}. We use it throughout the pointwise arguments.

For $\varsigma=\pm1$, set $v=\varsigma u$, $\Phi=\varsigma\phi$, and use the notation of Lemma~\ref{weakcomp}. To prove the desired contact inequality at a strict upper contact for $v$, it suffices to find a sequence $\delta\downarrow0$ along which
\begin{equation}\label{weighted}
 I_\delta:=\frac{\int\chi_\delta|\D w|^q}{\int\chi_\delta}\longrightarrow0 .
\end{equation}
Indeed, with respect to the probability measures $\chi_\delta\dd x/\int\chi_\delta$, the $q$-th absolute moment of $\D v$ tends to $|\D\Phi(x_0)|^q$ along this sequence. Use subadditivity for $q\le1$ and the triangle inequality in $L^q$ for $q>1$. The coefficient $(\tau+u)^p$ converges uniformly to its value at $x_0$ on the shrinking supports. For $g=\varsigma f$, the lower limit in \eqref{comparison} is therefore at most the subsequential limit $\varsigma(\tau+u(x_0))^p|\D\Phi(x_0)|^q$. Finally remove the perturbation used to make the contact strict.

For $q\ge1$ the one-sided argument of \cite[Theorem~1.5(i)]{Comp} avoids \eqref{weighted}. Every positive continuous weak supersolution of \eqref{eq:weakM} satisfies the lower test at nonzero horizontal slope. To see this, take $\varsigma=-1$. Integrating $\D(\chi_\delta^2/2)$ gives $\int\chi_\delta\D w=0$. Thus the weighted means of $\D v$ and $\D\Phi$ agree. Jensen's inequality bounds the weighted mean of $|\D v|^q$ below by the $q$-th power of the norm of this common mean. Taking the minimum of $(\tau+u)^p$ on the support and applying \eqref{comparison} to $-u$ proves the assertion.

\subsection{Local oscillation and affine approximation}
Fix an open set $U\Subset\Omega$ containing the compact set of centers.
For the field $F$ in the next lemma, we write $\omega(t)=\omega_{F,U}(t)$
in the notation of Section~\ref{sec:main-results}.

\begin{lemma}\label{approx}
Let $w\in W^{1,1}_{H,\loc}$ and $F=\D w\in\VMO_{\loc}$. Then $w$ has a continuous representative. For $P_{y,r}=F_{B_{14r}(y)}$ and $r$ sufficiently small,
\begin{align}
 \sup_{g\in B_r(y)}|w(g)-w(y)-P_{y,r}\cdot\pi(y^{-1}g)|
       &\le Cr\omega(14r),\label{affine}\\
 \av{|F-P_{y,r}|^j}{B_r(y)}^{1/j}
       &\le C_j\omega(28r),\qquad 0<j<\infty .\label{higher}
\end{align}
\end{lemma}
\begin{proof}
Estimate \eqref{higher} is a local John--Nirenberg inequality for doubling measures \cite{AAB}. We include the proof to specify the enlargement of the ball. For a ball $B$ let $\omega_0$ bound the mean oscillations over all balls in $2B$, including $2B$. If $\omega_0=0$ there is nothing to prove. For any ball $P$ with $2P\subseteq2B$,
$\int_{2P}|F-F_P|\le C_0\omega_0|P|$, $C_0=2^Q(1+2^Q)$.
At each Lebesgue point in $P$ with $|F-F_P|>L\omega_0$ choose the largest radius of the form $2^{-i}r_P$, $i\ge0$, whose ball has average of $|F-F_P|$ greater than $L\omega_0$. For $L>\max(16^QC_0,2\cdot5^QC_0)$ these radii are smaller than $r_P/16$. Select disjoint balls $D_i$ whose fivefold dilates $P_i$ cover the bad points. Then
\[
 2P_i\subset2P,\quad \sum_i|P_i|\le |P|/2,\quad
 |F_{P_i}-F_P|\le(8/5)^Q L\omega_0 .
\]
The last bound follows by maximality of the dyadic radius, applied on $8D_i$. Iterate the construction starting with $B$. Along a chain of successive balls the means telescope. Except on the union of the balls in generation $k$, the deviation from $F_B$ is at most $CkL\omega_0$ almost everywhere on $B$. The sum of the volumes in generation $k$ is at most $2^{-k}|B|$, even though a child ball may extend outside its parent. Summing the resulting level estimates bounds every finite positive moment of $|F-F_B|$, raised to the reciprocal power, by $C_j\omega_0$. Apply this on $B_{14r}(y)$ and restrict to $B_r(y)$ to obtain \eqref{higher}.

To prove \eqref{affine}, use \eqref{poincare} with enlargement factor $7$. Subtract the affine function $g\mapsto F_{B_{7r}(y)}\cdot\pi(y^{-1}g)$, whose mean vanishes on every ball centered at $y$. Applying \eqref{poincare} to the difference gives
$|w_{B_r(y)}-w_{B_{r/2}(y)}|\le Cr\omega(7r)$.
Summing over dyadic radii gives $|w(y)-w_{B_r(y)}|\le Cr\omega(7r)$ at Lebesgue points. As $r\downarrow0$, the continuous averages $w_{B_r(y)}$ therefore converge locally uniformly in $y$ to a continuous representative of $w$. Apply the same Poincar\'e estimate on $B_{2r}(y)$ after subtracting an affine function with slope $P_{y,r}$. Average the error over $B_r(g)\subset B_{2r}(y)$ and over $B_r(y)$. The affine means differ by $P_{y,r}\cdot\pi(y^{-1}g)$. Combining the two estimates with the point-to-mean bounds at $g$ and $y$ proves \eqref{affine}.
\end{proof}

\subsection{A covering adapted to the truncation}
\begin{proof}[Proof of Theorem~\ref{weak} under \textup{(ii)}]
Lemma~\ref{approx} supplies a continuous representative, which is positive by Lemma~\ref{low}. For $v,\Phi,w$ as in Lemma~\ref{weakcomp}, we have $\D w\in\VMO_{\loc}$. We prove \eqref{weighted} for the full limit as $\delta\downarrow0$. Fix $k\ge1$ and for $y\in E_\delta$ set
\[
 r_y=\max\big\{t>0:\ \sup_{\overline B_t(y)}\chi_\delta\ge t/k\big\}.
\]
The zero extension is continuous, the supremum depends continuously on $t$ by dilation of the unit ball, and $0<r_y\le k\delta$. Put $r=r_y$. Some $g_*\in\overline B_r(y)$ satisfies $\chi_\delta(g_*)\ge r/k$, while $\sup_{B_{10r}(y)}\chi_\delta\le10r/k$.

For this fixed $k$ take $\delta$ small enough that all the enlarged balls lie in $D$, \eqref{affine} on $B_{10r}(y)$ has error at most $r/(16k)$, and the corresponding bound in \eqref{higher} for $j=q$ is at most $1/k$. Set $P=P_{y,10r}$. If $P\ne0$, moving $5r$ in the direction $P/|P|$ gives $5r|P|\le10r/k+r/(16k)$ since $w(y)+\delta>0$. Thus $|P|\le3/k$, including $P=0$. On $B_{r/16}(g_*)\subset B_{2r}(y)$, comparison with the same affine function gives
$\delta+w\ge r/k-3r/(16k)-2r/(16k)\ge r/(2k)$. Hence
\[
 \int_{B_{2r}(y)}\chi_\delta\ge c r^{Q+1}/k,\qquad
 \int_{B_{10r}(y)}\chi_\delta|\D w|^q\le C r^{Q+1}/k^{q+1}.
\]
Choose disjoint balls $B_{2r_y}(y)$ whose fivefold dilates cover $E_\delta$. Bound the denominator of $I_\delta$ from below on the disjoint balls and the numerator from above on their dilates. This gives $I_\delta\le Ck^{-q}$ for every sufficiently small $\delta$, with the threshold allowed to depend on $k$. First let $\delta\downarrow0$ at fixed $k$, then let $k\to\infty$. This proves \eqref{weighted}. The comparison argument applies to both signs.
\end{proof}

In particular, $u\in W^{2,Q}_{H,\loc}$ suffices within the weak solution class.
By \eqref{poincare} and H\"older's inequality, the mean oscillation of
$\D u$ on $B=B_r(y)$ is at most $C(\int_{7B}|\D^2u|^Q)^{1/Q}$.
By absolute continuity of the integral this bound tends to zero as
$r\downarrow0$, uniformly for $y$ in compact subsets.

\subsection{Difference estimates above the critical order}\label{sec:strict}
For the rest of Section~\ref{sec:weak} let $\sigma_1=\sigma-d_0\in(0,1)$
and $v=\pm u$ under hypothesis \textup{(i)} of Theorem~\ref{weak}.
Positivity and local Lipschitz continuity make the source $g$ locally bounded. To prove \eqref{weighted} we need compactness of
the rescaled horizontal gradients. We use localized differences as in
the Euclidean arguments of \cite{BL,DKLN}. The equation is invariant
under left translation, but horizontal differentiation uses right
translation. The discrepancy is a central translation. We estimate
it first and then recover compactness in horizontal directions.

For $y$ in a fixed compact subset and $r$ small the rescaling
\[
 U(x)=\frac{v(y\delta_r x)-v(y)}{r}
\]
satisfies $\PP U(x)=r^{\sigma_1} g(y\delta_r x)$ weakly by \eqref{weakform}. Multiply $U$ by a smooth cutoff supported in $B_{24}$ and equal to one on $B_{20}$. Retaining the notation $U$, we obtain
\begin{equation}\label{unif}
 \|U\|_\infty+\Lip U\le C,\qquad
 \PP U=G\ \text{in }B_{12},\qquad\|G\|_{L^\infty(B_{12})}\le C .
\end{equation}
Indeed, before the cutoff, $|U(x)|\le C\rho(x)$ for $\rho(x)\le r_0/r$, where $r_0$ is a fixed interior radius. The change in the tail on $B_{12}$ is bounded by
\[
 C+C\int_{20}^{r_0/r}t^{-1-\sigma_1}\dd t+
 Cr^{\sigma_1}\int_{d(y,\xi)>r_0}
       \frac{1+|v(\xi)|^{d_0}}{d(y,\xi)^{Q+\sigma}}\dd\xi .
\]
The bound is uniform in $y$ and $r$, though it may depend on the original solution.

Put $l=\max(2,m)$, $j=\min(2,m)$, and define $0<\beta<1$ by $l\beta=\sigma+l-m=l-1+\sigma_1$. Let $\rho(a')\le1$, $D(x)=U(a'x)-U(x)$, $z\in\overline B_4$, $0<R\le1$, $P=B_{4R}(z)$. In Lemma~\ref{diffenergy}, $Z=J_m(U(a'x)-U(a'y))-J_m(U(x)-U(y))$.

\begin{lemma}\label{diffenergy}
Under \eqref{unif},
\begin{equation}\label{cacc}
\begin{aligned}
 [D]_{W^{\beta,l}(B_R(z))}^l
 &\le C\left(\int_P |D|+R^{m-j-\sigma}\int_P|D|^j+\mathcal T\right),\\
 \mathcal T&=\int_{B_{2R}(z)}|D(x)|\int_{P^c}|Z|K(x,y)\dd y\dd x .
\end{aligned}
\end{equation}
\end{lemma}
\begin{proof}
Left translation preserves both $d$ and Haar measure. Subtract the weak identities for $U(a'\cdot)$ and $U$ and test the difference with $\eta^lD$, where $0\le\eta\le1$, $\eta=1$ on $B_R(z)$, $\supp\eta\subset B_{2R}(z)$ and $\Lip\eta\le C/R$. The test and its translate are supported in the region where the equation holds. Write $A=U(a'x)-U(a'y)$, $B=U(x)-U(y)$, $\mathcal P=Z(A-B)$ and $d=d(x,y)$. Normalizing to $|A|+|B|=1$ shows that the difference quotient of $J_m$ is comparable to $(|A|+|B|)^{m-2}$ for $A\ne B$. Since $|A|+|B|\le Cd$,
\[
 \mathcal P\ge c|\diff D|^l d^{m-l},\qquad
 |Z|\le
 \begin{cases}
 C \mathcal P^{1/2}d^{(m-2)/2},&m\ge2,\\
 C \mathcal P^{(m-1)/m},&1<m<2 .
 \end{cases}
\]
The second case uses $|Z|\le C|A-B|^{m-1}$. All expressions involving $\mathcal P,Z$ vanish for $A=B$.

Using endpoint averages, expand $\diff(\eta^l D)=\overline{\eta^l}\diff D+\bar D\diff\eta^l$. On $P^2$, Young's inequality with exponents $j/(j-1),j$ gives
\[
 Z\diff(\eta^l D)\ge\tfrac12\overline{\eta^l}\mathcal P
    -C(|D(x)|^j+|D(y)|^j)|\diff\eta|^j d^{m-j}.
\]
The remaining power of $\max(\eta(x),\eta(y))$ is $l-j\ge0$. Integrating the error kernel gives at most $CR^{-j}\int_0^{8R}t^{m-\sigma-1}\dd t= C'R^{m-j-\sigma}$. By symmetry the interactions across $\partial P$ contribute at most a constant times $\mathcal T$. The difference of the two sources costs at most $C\int_P|D|$ by \eqref{unif}. Since $l\beta=\sigma+l-m$, the main term controls the seminorm in \eqref{cacc}.
\end{proof}

\subsection{Strong compactness of horizontal gradients}
\begin{proposition}\label{compact}
For any family satisfying \eqref{unif} with a common constant, the horizontal gradients $\D U$ form a relatively compact set in $L^a(B_1)$ for every $1\le a<\infty$. In particular, if the functions converge uniformly on $B_2$ to a horizontal affine function, their gradients converge strongly on $B_1$ to its slope.
\end{proposition}
\begin{proof}
We use the elementary estimate, for $\rho(b)\le h$,
\begin{equation}\label{translate}
 \|D(\cdot b)-D\|_{L^l(B)}\le Ch^\beta[D]_{W^{\beta,l}(B^+)}
\end{equation}
whenever $B^+$ contains the $3h$-neighborhood of $B$. To see this, insert $D(y)$ between $D(xb)$ and $D(x)$ and average over $y\in B_h(x)$. Both distances to $y$ are at most $2h$, and $x\mapsto xb$ preserves measure. This proves \eqref{translate} without requiring right invariance of the distance.

\emph{Central translations.} Write $\tau_t^{\mathrm{cen}}U(x)=U(x(0,t))$. The difference $D=(\tau_t^{\mathrm{cen}}-I)U$ satisfies $\|D\|_\infty\le C|t|^{1/2}$. Left and right central translations coincide. Taking $R=1$ in Lemma~\ref{diffenergy} bounds the right-hand side of \eqref{cacc} by $C|t|^{1/2}$, using separation of the exterior from the support of the cutoff. Cover $\overline B_4$ by finitely many balls of radius $1/2$ and apply \eqref{translate} with $h=\sqrt{|t|}$ for small $|t|$. We obtain
\[
 \|(\tau_t^{\mathrm{cen}}-I)^2U\|_{L^l(B_4)}\le C|t|^\nu,\qquad
 \nu=\beta/2+1/(2l)=1/2+\sigma_1/(2l).
\]
Iterate $2(\tau_t^{\mathrm{cen}}-I)=(\tau_{2t}^{\mathrm{cen}}-I)-(\tau_t^{\mathrm{cen}}-I)^2$ until $2^N|t|$ reaches a fixed small scale. The terminal term is $O(2^{-N})$, and the sum of the other terms is bounded by $C|t|^\nu\sum_{k=0}^{N-1}2^{-k(1-\nu)}$. Since $\nu<1$, this yields
\begin{equation}\label{central}
 \|(\tau_t^{\mathrm{cen}}-I)U\|_{L^l(B_4)}\le C|t|^\nu,\qquad 1/2<\nu<1 .
\end{equation}

\emph{From left translations to horizontal flows.} Fix a horizontal unit vector $e$, set $b=(he,0)$, $S_hU(x)=U(xb)$, $0<h\ll1$. Take
\[
 \varepsilon=\frac{\sigma_1}{l+\sigma_1},\qquad R=h^{1-\varepsilon}.
\]
Then $(2-\varepsilon)\nu>1$ and $h=o(R)$ as $h\downarrow0$. Cover $B_2$ by $B_{R/2}(z_i)$ with $z_i\in B_2$, using a maximal separated set so that $B_{6R}(z_i)$ have bounded overlap. Put $P_i=B_{4R}(z_i)$, $a_i=z_i b z_i^{-1}$, $D_i(x)=U(a_ix)-U(x)$. Then $\rho(a_i)\le C\sqrt h$ and
\[
 a_ix=xb(0,t_i(x)),\qquad
 t_i(x)=4\langle\mathcal J(\pi z_i-\pi x),he\rangle,\qquad
 |t_i(x)|\le H:=16hR\quad (x\in P_i).
\]
To apply \eqref{central} to a shift that depends on $x$, insert $U(xb(0,t))$ between $U(a_ix)$ and $U(xb)$ and average over $|t|\le H$. In the first difference, fix $x$, change variables to $\upsilon=t-t_i(x)$ and enlarge the interval to $|\upsilon|\le2H$. Now change the base point to $a_i x$. In the second difference use $xb$ as the base point. Since $\sqrt H=o(R)$ as $h\downarrow0$, both base points lie in $B_{6R}(z_i)\subset B_4$. Bounded overlap and \eqref{central} give
\begin{equation}\label{shear}
 \sum_i\int_{P_i}|U(a_ix)-U(xb)|^l\dd x
 \le\frac C H\int_{-2H}^{2H}\|(\tau_\upsilon^{\mathrm{cen}}-I)U\|_{L^l(B_4)}^l\dd\upsilon
 \le C H^{l\nu}.
\end{equation}
In particular, $\sum_i\int_{P_i}|D_i|^a\le Ch^a$ for $1\le a\le l$ by the horizontal Lipschitz bound, H\"older's inequality and $H^\nu=O(h^{(2-\varepsilon)\nu})=o(h)$ as $h\downarrow0$.

\emph{The exterior term in \eqref{cacc}.} Let $Z_i$ and $\mathcal T_i$
denote $Z$ and $\mathcal T$ in Lemma~\ref{diffenergy} with
$a'=a_i$, $z=z_i$, $P=P_i$ and $D=D_i$.
If $x\in B_{2R}(z_i)$, $y\notin P_i$ and $t=d(x,y)\ge2R$, then
$d(y,z_i)\le2t$. The same conjugation formula and \eqref{unif} give
$|D_i(x)|+|D_i(y)|\le C(h+\sqrt{ht})\le C'\sqrt{ht}$.
For $\lambda=\min(1,d_0)$, the derivative bound when $m\ge2$ and H\"older continuity when $m<2$ give $|Z_i|\le Ch^{\lambda/2}t^{d_0-\lambda/2}$. Integrating in $t$ and using the preceding estimate with $a=1$, we obtain
\[
                 \sum_i\mathcal T_i\le Ch^{1+\lambda/2}R^{-\sigma_1-\lambda/2}.
\]
Apply \eqref{translate} to $D_i$ on $B_{R/2}(z_i)$, with larger ball $B_R(z_i)$, and sum \eqref{cacc}. Dividing by $h^l$ contributes $h^{l\beta-l}=h^{\sigma_1-1}$. The sum of the three terms before this factor is bounded by
$C(h+h^j R^{1-j-\sigma_1}+h^{1+\lambda/2}R^{-\sigma_1-\lambda/2})$.
To replace $D_i$ by $(S_h-I)U$, apply \eqref{shear} at both $x$ and $xb$. Both belong to $P_i$ when $x\in B_{R/2}(z_i)$, and the change of variables $x\mapsto xb$ preserves measure. We conclude that
\begin{equation}\label{fourerrors}
 \frac{\|(S_h-I)^2U\|_{L^l(B_2)}^l}{h^l}
 \le C\left[h^{\sigma_1}+(h/R)^{j-1+\sigma_1}
       +(h/R)^{\lambda/2+\sigma_1}+h^{l((2-\varepsilon)\nu-1)}\right].
\end{equation}
In \eqref{fourerrors} the last exponent is $\sigma_1/2$. Consequently $\|(S_h-I)^2 U\|_{L^l(B_2)}\le Ch^{1+\upsilon}$ with
\[
 \upsilon=l^{-1}\min\{\sigma_1/2,\varepsilon(j-1+\sigma_1),\varepsilon(\lambda/2+\sigma_1)\}>0.
\]
At $\sigma_1=0$ both the central gain and this positive exponent would be lost.

\emph{Compactness.} Set $Q_h=(S_h-I)/h$. The identity $Q_{2h}-Q_h=(S_h-I)^2/(2h)$ allows us to sum the estimates along decreasing dyadic scales. Since $Q_hU\to X_eU$ in distributions as $h\downarrow0$, we obtain $\|Q_hU-X_eU\|_{L^l(B_1)}\le Ch^\upsilon$ uniformly in the family. By \eqref{unif}, every sequence has a subsequence converging uniformly on $\overline B_2$. For fixed small $h$ the difference quotients of this subsequence converge uniformly on $B_1$. The uniform $Ch^\upsilon$ bound therefore makes the derivatives Cauchy in $L^l(B_1)$. Applying the argument to each horizontal coordinate gives strong compactness in $L^l(B_1)$. The uniform gradient bound extends the conclusion to every finite exponent $a\ge1$.
\end{proof}

\subsection{Mass near a moving contact}
Keep the notation of Lemma~\ref{weakcomp} for a strict upper contact of $v$ at $x_0$. For $y\in E_\delta$, set $r=k\delta$ with $k$ large and $r$ small. In $\overline B_r(y)$ maximize
\[
 w(g)-P(g),\qquad P(g)=8^4\delta\,\rho(y^{-1}g)^4/r^4.
\]
Comparison with the value at $y$ gives a maximizer $z\in B_{r/8}(y)$ with $w(z)>-\delta$. For $0<\lambda\le1/4$, the function $\Phi+P+w(z)-P(z)$ is an upper support for $v$ on $B_{\lambda r}(z)$. Its slope at $z$ is nonzero for large $k$ since $|\D P(z)|\le C/k$. Fix $b_0>0$ so small that $B_{b_0}(z)$ lies in the original contact region and $|\D\Phi|$ is bounded away from zero there. Write $A(g)=\Phi(z)-\Phi(g)$ and $D(g)=w(z)-w(g)$.

\begin{lemma}\label{oneside}
For fixed $\lambda$, $k$ sufficiently large and $r$ sufficiently small,
\begin{equation}\label{onesided}
 \int_{\lambda r<d(z,g)<b_0}[J_m(A+D)-J_m(A)]_+K(z,g)\dd g
           \le C_\lambda r^{-\sigma_1}(1/k+r^{\sigma_1}).
\end{equation}
There exist $A_0>1$, $c>0$ independent of $k$ such that for each sufficiently large fixed $k$ and all sufficiently small $\delta$,
\begin{equation}\label{mass}
                 |E_{A_0\delta}\cap B_r(y)|\ge c r^Q .
\end{equation}
\end{lemma}
\begin{proof}
Apply Lemma~\ref{weakcomp} with a constant upper bound for the source. At $g=z\delta_r h$, the supporting increment divided by $r$ is the sum of a horizontal linear term and an error $O((r+1/k)\rho(h)^2)$. The slope is bounded above and away from zero. These bounds follow by expanding $\Phi$ and the polynomial $\rho^4$ at the rescaled point. The argument of Lemma~\ref{pvlemma} bounds the absolute value of the local principal value by $C_\lambda r^{-\sigma_1}(r+1/k)$. The signed integral of $J_m(A)$ over the intervening annulus is uniformly bounded by the same lemma, and \eqref{tail} controls the exterior integral beyond $b_0$. This gives an upper bound for the signed difference in \eqref{onesided}.

Where $D<0$, $|D|\le\delta$ since $w\le0$. At radius $t\ge\lambda r$ and $k\ge1/\lambda$, the negative part is at most $C\delta t^{m-2}$ if $m\ge2$. For $m<2$ use $C\delta|A|^{m-2}$ and
$\int_{d(z,g)\sim t}|A|^{m-2}\dd g\le Ct^{Q+m-2}$. Indeed, a horizontal coordinate derivative of $A(z\delta_t h)/t$ is bounded away from zero on a fixed box for small $b_0$, by the nonzero limiting slope. Integrate in that coordinate first. Summing with the kernel bounds the negative part by $C_\lambda\delta r^{m-2-\sigma}=C_\lambda r^{-\sigma_1}/k$. This proves \eqref{onesided} since $r\le r^{\sigma_1}$.

In $r/2<d(z,g)<3r/4$ take the subset $S$ where $|A|\ge c_0r$. The nonzero linear term gives $|S|\ge c_1r^Q$ for suitable fixed $c_0,c_1>0$. We have $S\subset B_r(y)$ and $|A|+|D|\le Cr$. For $D\ge0$ on $S$, the scalar difference quotient gives $J_m(A+D)-J_m(A)\ge cr^{m-2}D$. By \eqref{onesided} with $\lambda=1/4$,
\[
 r^{-Q}\int_S D_+\dd g\le Cr(1/k+r^{\sigma_1}).
\]
Fix $k$ and take $\delta$ so small that $r^{\sigma_1}\le1/k$. The last bound then gives $\int_S D_+\le C\delta r^Q$. Since $w(z)>-\delta$, the set $S\setminus E_{A_0\delta}$ is contained in $\{D\ge(A_0-1)\delta\}$. Chebyshev's inequality proves \eqref{mass} with a sufficiently large $A_0$ independent of $k$.
\end{proof}

\begin{proof}[Proof of Theorem~\ref{weak}\textup{(i)} for $\sigma>d_0$]
Consider arbitrary sequences $k_i\to\infty$, $\delta_i\downarrow0$ and $y_i\in E_{\delta_i}$ with $r_i=k_i\delta_i\to0$. Set
$W_i(h)=w(y_i\delta_{r_i}h)/r_i$ and $Z_i=\delta_{1/r_i}(y_i^{-1}z_i)$, where $z_i$ is selected as in Lemma~\ref{oneside}. The functions $W_i\le0$ are equi-Lipschitz on $\overline B_2$, $W_i(o)\to0$, $W_i(Z_i)\to0$ and $\rho(Z_i)<1/8$. Pass to a subsequence along which $W_i\to W$ uniformly and $Z_i\to Z$. If $W$ is negative somewhere, it is bounded above by a negative constant on a smaller open set at positive distance from $Z$. Fix $\lambda$ so small that this set stays outside $B_\lambda(Z_i)$ for all large $i$. On this set $D/r_i$ has a fixed positive lower bound and $A/r_i$ is bounded. By strict monotonicity and scaling, the left-hand side of \eqref{onesided} multiplied by $r_i^{\sigma_1}$ is bounded below by a positive constant. The right-hand side after multiplication tends to zero, a contradiction. Thus $W=0$. This step uses only \eqref{onesided} and requires no additional relation between $k_i$ and $r_i$.

It follows that the rescalings of $v$, after subtraction of the center value, converge uniformly on $B_2$ to $\D\Phi(x_0)\cdot\pi h$. Proposition~\ref{compact} gives strong convergence of their gradients on $B_1$. The uniform gradient bound also gives convergence of the $q$-th moments when $q<1$. Consequently,
\[
 \lim_{k\to\infty}\limsup_{\delta\downarrow0}a(k,\delta)=0,\qquad
 a(k,\delta)=\sup_{y\in E_\delta}\av{|\D w|^q}{B_{k\delta}(y)} .
\]
Indeed, failure of this limit would allow a diagonal choice with $k_i\delta_i\to0$ contradicting the preceding argument.

To recover \eqref{weighted}, fix a large $k$ and take a maximal disjoint family $B_{r/2}(y_j)$ centered in $E_\delta$. The balls of radius $r$ cover $E_\delta$. Apply \eqref{mass} with $k/2$ on each disjoint ball to see that $\sum_j |B_r(y_j)|\le C|E_{A_0\delta}|$. With $V(t)=|E_t|$, $\chi_\delta\ge\delta/2$ on $E_{\delta/2}$, so
\[
 I_\delta\le C a(k,\delta)V(A_0\delta)/V(\delta/2).
\]
Since $w$ is Lipschitz and $w(x_0)=0$, we have $V(t)\ge ct^Q$ for small $t$. Put $L=2A_0$. There is a sequence $t_i\downarrow0$ with $V(Lt_i)\le L^{Q+1}V(t_i)$. Otherwise iteration along a geometric sequence of ratio $1/L$ would contradict the lower bound. Set $\delta_i=2t_i$. This sequence is independent of $k$. For each fixed sufficiently large $k$, take the upper limit as $i\to\infty$ in the estimate for $I_{\delta_i}$, and only then let $k\to\infty$. We obtain \eqref{weighted} along the chosen sequence. The comparison argument in Section~\ref{sec:weak} gives both tests.
\end{proof}

\section{Linearization and coercivity at the critical order}\label{sec:lin}

In Sections~\ref{sec:lin} and~\ref{sec:critical} we work at the critical order
\[
 \sigma=d_0=m-1,\qquad \mu=\min(1,d_0).
\]
The prefactor in \eqref{rescale} is now one. We estimate the error
in linearizing at a nonzero horizontal slope and control the gradient
in the presence of a constant drift. Both estimates enter the local
bound for the envelope in Section~\ref{sec:critical}.

Fix $0<P_{\min}\le P_{\max}<\infty$. For $P\in\R^{2n}$ with $P_{\min}\le |P|\le P_{\max}$, set $p_P(g)=-P\cdot\pi g$. With $\diff_gW(x)=W(x)-W(xg)$, define
\begin{equation}\label{operators}
\begin{aligned}
 \B_{\delta,P}W(x)
 &=\kappa\int_{\HH}\frac{J_m(p_P(g)+\delta\diff_g W(x))-J_m(p_P(g))}{\delta}
                       \frac{\dd g}{\rho(g)^{Q+d_0}},\\
 \A_P W(x)&=\int_{\HH}\diff_gW(x)k_P(g)\dd g,\qquad
 k_P(g)=\kappa d_0 |p_P(g)|^{d_0-1}\rho(g)^{-Q-d_0}.
\end{aligned}
\end{equation}
We use the convention $|t|^0=1$, including at $t=0$. For $0<d_0<1$ we set the angular coefficient $|p_P(g)|^{d_0-1}$ equal to zero on the null hyperplane $p_P(g)=0$. We interpret both integrals as distributions by pairing with a test function and antisymmetrizing in the two endpoints. Equivalently, we integrate over the inversion-symmetric annuli $\varepsilon<\rho(g)<R$ and take the distributional limit as $\varepsilon\downarrow0$ and $R\to\infty$. The subtraction in the first line of \eqref{operators} ensures absolute
convergence at infinity. The subtracted affine term alone cancels on
each concentric annulus but is not absolutely integrable at infinity.

We take $L^2$ norms and inner products on $\HH$ unless otherwise
specified. At a fixed central Fourier frequency, they are taken
on $\R^{2n}$ with respect to $\mathrm dz$.
We collect the estimates used in Section~\ref{sec:critical}.

\begin{theorem}[Linearization and constant drift]\label{tools}
Let $sm=m-1$, $\mu=\min(1,m-1)$ and fix $0<P_{\min}\le P_{\max}<\infty$ and
$B_*,M_0<\infty$ with $B_*,M_0\ge0$. Suppose that
$P_{\min}\le|P|\le P_{\max}$ and $b\in\R^{2n}$ is constant with $|b|\le B_*$.
There exist $\delta_0>0$ and $C>0$ such that, for every compactly
supported $W$ with $\Lip W\le M_0$ and every $0<\delta\le\delta_0$,
\begin{align}
 \|\B_{\delta,P}W-\A_PW\|_2&\le C\delta^\mu\|\D W\|_2,\label{mainlin}\\
 \|\D W\|_2&\le C\|(\A_P-b\cdot\D)W\|_2 .\label{maindrift}
\end{align}
The second estimate also holds with $\B_{\delta,P}$ in place of $\A_P$,
after decreasing $\delta_0$ if necessary. The constants depend only on
$n,m,\kappa,P_{\min},P_{\max},B_*$ and $M_0$.

For fixed $K\Subset U'$ with $U'$ bounded and open, let $W_j,P_j,b_j$
satisfy the same bounds and $\delta_j\downarrow0$. If
\[
 \|W_j\|_\infty+\delta_j^\mu\|\D W_j\|_2+
 \|\B_{\delta_j,P_j}W_j-b_j\cdot\D W_j\|_{L^1(U')}\longrightarrow0,
\]
then $\D W_j\to0$ in $L^2(K)$. The supports may vary with $j$.
\end{theorem}

The kernel $k_P$ has degree $-Q-1$. Its angular factor is singular
for $1<m<2$ and vanishes in some directions for $m>2$. Proposition~\ref{lin}
handles both cases. Proposition~\ref{coerc} treats a drift of the same
order as the integral operator, without requiring $B_*$ to be small.
Proposition~\ref{local4} gives the quantitative local estimate.

\subsection{The linearization estimate}
\begin{proposition}\label{lin}
For each $M_0\ge0$ there exists $\delta_0>0$ such that, for every compactly supported $W$ with $\Lip W\le M_0$ and every $0<\delta\le\delta_0$,
\begin{equation}\label{linest}
 \|\A_P W\|_2\le C\|\D W\|_2,\qquad
 \|\B_{\delta,P}W-\A_PW\|_2\le C\delta^\mu\|\D W\|_2 .
\end{equation}
The constants are independent of the support of $W$ and uniform for $P_{\min}\le|P|\le P_{\max}$. They depend only on $n,m,\kappa,P_{\min},P_{\max}$ and, for the remainder estimate, on $M_0$. For each operator in \eqref{operators}, the integrals truncated to
$\rho(g)>\varepsilon$ converge strongly in $L^2(\HH)$ as $\varepsilon\downarrow0$.
The limit agrees almost everywhere with the concentric principal value
on the set where that value exists.
\end{proposition}

\subsection{An integrable weight at each endpoint}
On an annulus $t/2<\rho(g)<2t$, write $y=xg$. Fix $M_1>0$. For $|z|,|z'|\le M_1$ we use the notation
\[
 l=p_P(g)/t,\quad z=\diff_gW(x)/t,\qquad
 R(l,z)=\frac{J_m(l+\delta z)-J_m(l)}{\delta}-d_0|l|^{d_0-1}z .
\]
For $0<d_0<1$ we set the linear term in $R$ to zero at $l=0$. The bounds for the secant and for $\partial_zR$ are understood almost everywhere, excluding $l=0$ and $l+\delta z=0$. When $d_0=1$, the remainder vanishes. In this case we take $H\equiv0$ for the remainder and $H\equiv1$ for the linear part. For $d_0\ne1$ we claim that
\begin{equation}\label{secant}
 |R(l,z)-R(l,z')|\le C|z-z'|H(l,z),
\end{equation}
where
\[
 H(l,z)=
 \begin{cases}
 |l|^{d_0-1}+|l+\delta z|^{d_0-1},
    &|l|\le 2M_1\delta,\ d_0<1,\\
 \delta^{d_0-1},&|l|\le 2M_1\delta,\ d_0>1,\\
 \delta |l|^{d_0-2},&|l|>2M_1\delta .
 \end{cases}
\]
Indeed, for $0<d_0<1$,
$|J_m(A+B)-J_m(A)|\le C|B||A|^{d_0-1}$ for $A\ne0$ by \eqref{scalar}. Taking $A=l+\delta z$ and $B=\delta(z'-z)$ gives the first case. In the second case $J_m'$ is bounded by $C\delta^{d_0-1}$ throughout the relevant segment. In the last case the segment stays at distance at least $|l|/2$ from zero, so comparison with $J_m'(l)$ gives the factor $\delta |l|^{d_0-2}$. We may allow $H$ to be infinite on null sets.

Let $L$ bound the Lipschitz constants of $W$ and of the smooth approximations used below, and take $M_1\ge2L+1$. With $l,z$ as above, put
\[
 H_t(x,y)=t^{-Q}\mathbf1_{\{t/2<d(x,y)<2t\}}H(l,z).
\]
If $0<\delta\le1/2$ and $\delta L<P_{\min}/2$, then
\begin{equation}\label{twosides}
 \sup_x\int H_t(x,y)\dd y+\sup_y\int H_t(x,y)\dd x\le C\delta^\mu .
\end{equation}
For the first supremum we fix $x$ and integrate in $y$. For the second
we fix $y$ and integrate in $x$. Put $e=P/|P|$ and write
$A(\upsilon)=(w_\perp,v)(\upsilon e,0)$ with $w_\perp\perp e$.
The corresponding parametrizations are
\[
 \begin{array}{lll}
  x\text{ fixed}, & y=x\delta_t A(\upsilon),& l=-|P|\upsilon,\\
  y\text{ fixed}, & x=y\delta_t A(\upsilon),& l=\phantom{-}|P|\upsilon .
 \end{array}
\]
In each case the Jacobian is $t^Q$ and the annulus restricts the parameters to a bounded box. Varying $\upsilon$ moves one endpoint along a horizontal line, so $z$ is $L$-Lipschitz in $\upsilon$. In either parametrization,
\[
 |(l+\delta z)(\upsilon)-(l+\delta z)(\upsilon')|
 \ge (P_{\min}-\delta L)|\upsilon-\upsilon'| .
\]
Thus $\upsilon\mapsto l+\delta z$ is strictly monotone on the whole line
and its inverse has Lipschitz constant at most $2/P_{\min}$. In particular, each of $l$ and $l+\delta z$ vanishes at most once on each line. Fubini's theorem gives the asserted null sets for either fixed endpoint. The change of variables is valid even on disconnected slices of the annulus.

On $|l|\le2M_1\delta$ both $l$ and $l+\delta z$ are $O(\delta)$. For $d_0<1$ we integrate the two powers separately, using $\int_0^{C\delta}s^{d_0-1}\dd s=O(\delta^{d_0})$. For $d_0>1$ the same bound follows from the length of the interval. The remaining integral is at most $C\delta\int_{c\delta}^{C}r^{d_0-2}\dd r\le C_{d_0}\delta^\mu$ for $d_0\ne1$. This proves \eqref{twosides}. Only $z$ enters the weight. Thus $z'$ may come from an affine approximation that varies with the base point. For the linear part use $H=d_0|l|^{d_0-1}$, with $C$ in place of $C\delta^\mu$ in \eqref{twosides}.

\subsection{Three estimates on a single annulus}
Choose a smooth nonincreasing function $\varphi$ on $[0,\infty)$ equal
to one on $[0,1]$ and zero on $[2,\infty)$. Set $\chi(o)=0$ and
\[
 \chi(g)=\kappa\,\frac{\varphi(\rho(g))-\varphi(2\rho(g))}
                         {\rho(g)^{Q+d_0}}\quad(g\ne o),\qquad
 k_t(g)=t^{-Q}\chi(\delta_{1/t}g),\quad t\in2^{\mathbb Z}.
\]
The cutoff differences telescope over dyadic scales. By homogeneity,
the piece of the remainder at scale $t$ is
\[
 T_tW(x)=\int k_t(g)R(l,z)\dd g,\qquad
 l=p_P(g)/t,\quad z=\diff_g W(x)/t .
\]
For the linear pieces we use the same notation with
$R(l,z)=d_0|l|^{d_0-1}z$. Let $\omega=\delta^\mu$ for the remainder and
$\omega=1$ for the linear part. Let $V$ be smooth and assume
$\Lip W,\Lip V\le L$. Then the following estimates hold whenever
their respective right-hand sides are finite.
\begin{equation}\label{three}
\begin{aligned}
 \|T_tW-T_tV\|_2&\le C\omega t^{-1}\|W-V\|_2,\\
 \|T_tV\|_2&\le C\omega t\|\D^2V\|_2,\qquad
 \|\D T_tV\|_2\le C\omega\|\D^2V\|_2 .
\end{aligned}
\end{equation}
For the first estimate, apply \eqref{secant} to the normalized increments of $W$ and $V$. The term involving $|W-V|(x)$ is controlled by the first bound in \eqref{twosides}. For the term involving $|W-V|(y)$ use both bounds and Schur's test.

Let $\mathcal M$ denote the ball maximal operator, and $G=\mathcal M(|\D^2 V|)$. For $d(x,y)\le 2t$ we use
\begin{equation}\label{ptTaylor}
\begin{aligned}
 |\D V(x)-\D V(y)|&\le Ct(G(x)+G(y)),\\
 |V(y)-V(x)-\D V(x)\cdot\pi(x^{-1}y)|
   &\le Ct^2(G(x)+G(y)).
\end{aligned}
\end{equation}
On a ball $B=B_r(x_0)$, let $L_B$ be the horizontal affine function with slope $(\D V)_B$ and mean $V_B$. Two applications of \eqref{poincare} give
\[
 \av{|V-L_B|}{B}\le Cr^2\av{|\D^2V|}{49B}.
\]
Indeed, when estimating the gradient on $7B$, one may first subtract $(\D V)_{7B}$ and then change the mean using $|7B|/|B|=7^Q$. For nested balls of comparable radii, the sum of the two mean errors controls the difference of the affine functions at the smaller center and $r$ times the difference of their slopes. This follows by rescaling to a unit ball and using equivalence of norms on affine functions. Compare $B_{8t}(x)$ first with $B_{4t}(x)$ and $B_{4t}(y)$, bounding the average on $49B_{8t}(x)$ by both $CG(x)$ and $CG(y)$. Then sum over concentric dyadic balls about each point. The values and slopes converge at the respective centers, which proves \eqref{ptTaylor}. The first-order argument gives
$|f(x)-f(y)|\le Ct(\mathcal M|\D f|(x)+\mathcal M|\D f|(y))$
at Lebesgue points.

Set $z'=-\D V(x)\cdot\pi g/t$. The integral of $k_t(g)R(l,z')$ vanishes by inversion. Subtract this term and apply \eqref{secant} with $z=\diff_gV(x)/t$. Now \eqref{ptTaylor} gives $|z-z'|\le Ct(G(x)+G(y))$. The two bounds in \eqref{twosides} and the $L^2$ maximal inequality yield the second estimate in \eqref{three}.

For the derivative estimate, fix a unit vector $e$ and write $e_\upsilon=(\upsilon e,0)$. In the integral at $xe_\upsilon$ replace the jump by $e_\upsilon^{-1}ge_\upsilon$. The two endpoints become $xe_\upsilon$ and $ye_\upsilon$. The horizontal part of the jump, and hence $l$, is unchanged, while its central coordinate increases by $4\upsilon\langle\mathcal J\pi g,e\rangle$. Write $X_e=e\cdot\D$ and $\dot k_t(g)=\left.\frac{\mathrm d}{\mathrm d\upsilon} k_t(e_\upsilon^{-1}ge_\upsilon)\right|_{\upsilon=0}$. Differentiation gives
\[
 X_eT_tV=\int\left[
 k_t(g)\partial_zR(l,z)\frac{X_eV(x)-X_eV(y)}t
 +\dot k_t(g)\{R(l,z)-R(l,z')\}\right]\dd g .
\]
For fixed $\pi g$, $\dot k_t$ integrates to zero in the central variable. This allows us to subtract $R(l,z')$ in the second term. Since $|\dot k_t|\le Ct^{-Q-1}$ on the annulus, \eqref{ptTaylor} compensates for the extra factor $t^{-1}$. In the first term use the almost everywhere bound $|\partial_z R(l,z)|\le C H(l,z)$ and the first inequality in \eqref{ptTaylor}. Applying \eqref{twosides} to both terms proves the last bound in \eqref{three}.

For $d_0<1$ we justify the differentiation by mollifying both occurrences of $J_m$ in the difference quotient with a standard even mollifier of radius $\eta\le\delta^2$, keeping the linear term fixed. The derivative of the mollified function is bounded by $C(|s|+\eta)^{d_0-1}$, as is seen by considering $|s|\le2\eta$ and its complement. Convolving the one-sided bound \eqref{scalar} in its base point gives the same majorant as in \eqref{secant} for $|l|\le2M_1\delta$. In the outer region the mollified derivative along the segment differs from $J_m'(l)$ by at most $C(\delta+\eta)|l|^{d_0-2}$. All estimates are thus uniform in $\eta$. For fixed $\delta$ and $t$ we pass to the distributional limit as $\eta\downarrow0$ and use lower semicontinuity in $L^2$. The singular angular factor is never differentiated.

\subsection{Heat smoothing and summation over output frequencies}
Let $S=-2\Delta_b$ be the nonnegative self-adjoint operator associated with $\|\D f\|_2^2$, and $V_D=e^{-D^2 S}W$. We use
\begin{equation}\label{smooth}
 \Lip V_D\le C\Lip W,\qquad
 \sum_{D\in2^{\mathbb Z/2}}a_D^2\le C\|\D W\|_2^2,\qquad
 a_D=D^{-1}\|W-V_D\|_2+D\|\D^2 V_D\|_2 .
\end{equation}
The uniform Lipschitz bound is essential for the two changes of variables in \eqref{twosides}. For pointwise gradient bounds for the heat semigroup, see \cite{BBBC} on the Heisenberg group and \cite{Eld} on groups of H-type. We derive \eqref{smooth} directly, using the heat kernel of Beals, Gaveau and Greiner \cite{BGG} in our normalization. Under the central Fourier transform with phase $e^{-i\xi t}$, the heat kernel at time $a$ is
\[
 \left(\frac{|\xi|}{\pi\sinh(4a|\xi|)}\right)^n
       \exp\{-|\xi|\coth(4a|\xi|)|z|^2\}.
\]
The angular derivative in the transformed heat equation annihilates a radial Gaussian. Substituting $A e^{-b|z|^2}$ into the equation gives $b'=4(\xi^2-b^2)$ and $A'/A=-4nb$. For fixed $\xi$, the displayed coefficients satisfy $b\sim1/(4a)$ and $A\sim(4\pi a)^{-n}$ as $a\downarrow0$. At time one, both coefficients extend smoothly through $\xi=0$. The exponent coefficient is bounded below by $1/4$ and grows at most linearly, while the prefactor and its derivatives decay exponentially at infinity. It follows that the inverse transform is a Schwartz function. Its mass is one by the formula at $\xi=0$.

The kernel $p_a$ at time $a$ is the mass-preserving dilation of $p_1$ by $\sqrt a$. Hence convolution tends to the initial function in $L^2$, and the heat equation and the energy identity identify this convolution with $e^{-aS}$. Differentiating the kernel and subtracting a constant, we obtain
\[
 \D V_D(x)=\int_{\HH}(W(y)-W(x))(\D p_{D^2})(y^{-1}x)\dd y .
\]
Since $\int\rho(h)|\D p_{D^2}(h)|\dd h=\int\rho(h)|\D p_1(h)|\dd h<\infty$, integration along horizontal paths gives the first assertion of \eqref{smooth}.

With $C_{ij}=[\mathsf X_i,\mathsf X_j]$, we have $[S,\mathsf X_j]=-2\sum_i C_{ij}\mathsf X_i$. Integration by parts and antisymmetry in $i,j$ give
\[
 \sum_{i,j}\|\mathsf X_i\mathsf X_jV\|_2^2-\|SV\|_2^2
 =\left\langle-\sum_{i,j}C_{ij}^2 V,V\right\rangle=32n\|\partial_tV\|_2^2.
\]
With the phase $e^{-i\xi t}$ the horizontal fields on the Fourier fiber at $\xi$ are
\[
 X_j^\xi=\partial_{x'_j}+2i\xi y'_j,\qquad
 Y_j^\xi=\partial_{y'_j}-2i\xi x'_j .
\]
Expanding $\|(X_j^\xi\pm iY_j^\xi)g\|_2^2$ shows that each conjugate pair contributes at least $4|\xi|\|g\|_2^2$ to the quadratic form. Thus $\|SV\|_2^2\ge16n^2\|\partial_t V\|_2^2$ and \mbox{$\|\D^2V\|_2^2\le(1+2/n)\|SV\|_2^2$}. The decay of the smoothings justifies the integrations by~parts. For each spectral value $\lambda>0$, the sum of
$D^{-2}(1-e^{-D^2\lambda})^2+D^2\lambda^2e^{-2D^2\lambda}$
over $D\in2^{\mathbb Z/2}$ is bounded by $C\lambda$. Indeed, after division by $\lambda$ the summand is bounded by $C\min(D^2\lambda,(D^2\lambda)^{-1})$. The spectral theorem now gives \eqref{smooth}.

\begin{proof}[Proof of Proposition~\ref{lin}]
\emph{Projection of the output.} For $r\in2^{\mathbb Z}$ let $E_r$ be the spectral projection of $\sqrt S$
onto $[1/r,2/r)$. We apply $E_r$ to the output $T_tW$ throughout.
This uses orthogonality only after applying the nonlinear operator. Since $\|E_rF\|_2\le r\|\D F\|_2$, the last two bounds in \eqref{three} give
$\|E_rT_tV\|_2\le C\omega\min(t,r)\|\D^2 V\|_2$.
To estimate the error from smoothing the input, take $f=E_rf$. We claim that
\[
 |\langle T_tW-T_tV,f\rangle|
 \le C\omega\|W-V\|_2\|\D f\|_2
 \le C\omega r^{-1}\|W-V\|_2\|f\|_2 .
\]
Indeed, interchange the endpoints before taking absolute values. Since $R(-l,-z)=-R(l,z)$ for each input, we may replace $\overline{f(x)}$ by $(\overline{f(x)}-\overline{f(y)})/2$. The first-order estimate following \eqref{ptTaylor} then cancels the factor $t^{-1}$ in the normalized difference of $W-V$. Applying \eqref{twosides} and the maximal inequality proves the claim.

\emph{Smoothing the input.} Use \eqref{smooth} to fix a Lipschitz bound $L$ for $W$ and all $V_D$, depending only on $n$ and $M_0$. Then set $M_1=2L+1$ and $\delta_0=\min\{1/2,P_{\min}/(4(1+L))\}$. This ensures $\delta L<P_{\min}/2$ in \eqref{twosides} for all $0<\delta\le\delta_0$. Combining the dual bound with the first inequality in \eqref{three} gives the factor $\min(t^{-1},r^{-1})$ for the input error. With $D=\sqrt{rt}$, the identities
$D\min(t^{-1},r^{-1})=\min(t,r)/D=2^{-|\log_2(t/r)|/2}$
give
\[
 \|E_rT_tW\|_2\le C\omega\,2^{-|\log_2(t/r)|/2}a_{\sqrt{rt}} .
\]
The null space of $S$ in $L^2$ is trivial by \eqref{poincare}. For a finite set $I$ of dyadic scales, we use orthogonality in $r$, group the terms by $t=2^jr$ and apply the triangle inequality in $\ell^2$ to obtain
\[
 \left\|\sum_{t\in I}T_tW\right\|_2
 \le C\omega\sum_{j\in\mathbb Z}2^{-|j|/2}
       \left(\sum_{r:\ 2^jr\in I}a_{2^{j/2}r}^2\right)^{1/2}.
\]
For fixed $j$ the map $r\mapsto2^{j/2}r$ is injective. As $I$ leaves every finite interval of dyadic scales, so does $\{2^{-j/2}t:t\in I\}$ for each fixed $j$. Thus the inner sum tends to zero. By \eqref{smooth}, the outer sum has a summable majorant independent of $I$. The Cauchy criterion gives unconditional convergence in $L^2$ and proves \eqref{linest}.

To identify the limits, pair with a smooth compactly supported test function.
For $t<1$ antisymmetry supplies a test difference of order $t$.
For $t>1$ boundedness of $W$ and \eqref{secant} with $z'=0$ give a bound
of order $t^{-1}$ after integration against the weight. Thus the sums
represent the distributions in \eqref{operators}.

\emph{Sharp truncations.} For either the linear part or the
remainder, the first two bounds in \eqref{three} hold if $k_t$ is replaced
by any inversion-symmetric kernel supported on $t/2\le\rho\le2t$ and bounded
in absolute value by $Ct^{-Q}$. Indeed, the proofs use only this bound,
\eqref{twosides} and cancellation of the affine term.
For $t\le\varepsilon<2t$, $t$ dyadic,
the difference between the multipliers $\mathbf1_{\{\rho>\varepsilon\}}$
and $1-\varphi(\rho/t)$ is supported on $t\le\rho\le2t$.
The corresponding difference $U_{t,\varepsilon}$ therefore satisfies
\[
 \|U_{t,\varepsilon}W\|_2
 \le C\omega\big(t^{-1}\|W-V_t\|_2+t\|\D^2 V_t\|_2\big)
 = C\omega a_t .
\]
As $\varepsilon\downarrow0$, we have $t\to0$ and hence $a_t\to0$ by
\eqref{smooth}. By the first bound in \eqref{three} with $V=0$ and dyadic
summation, the outer tail beyond $R$ has norm at most
$C\omega R^{-1}\|W\|_2$, which tends to zero as $R\to\infty$.
Consecutive partial sums telescope to differences
of smooth cutoffs, so the sharp truncations have the same $L^2$ limit.
Adding the two parts gives the assertion for $\B_{\delta,P}$.
A subsequence converges almost everywhere to the $L^2$ limit, which
therefore agrees with the principal value almost everywhere on the set
where that value exists.
\end{proof}

The $L^2$ limit alone does not give a principal value at a given
point. Lemma~\ref{realpv} establishes its existence at every contact
used in Section~\ref{sec:critical}.

\subsection{Coercivity in the presence of a constant drift}\label{sec:coerc}
For $P$ and $b$ as in Theorem~\ref{tools}, write $\LL=\A_P-b\cdot\D$. Our estimates are uniform in $P$ and $b$, with constants allowed to depend on $B_*$.

\begin{proposition}\label{coerc}
Every compactly supported Lipschitz function $v$ satisfies
\begin{equation}\label{inverse}
             \|\D v\|_2\le C\|\LL v\|_2 .
\end{equation}
\end{proposition}
\begin{proof}
We need two properties of $k=k_P$. Slicing gives a uniform mass bound on the unit annulus. Homogeneity of degree $-Q-1$ then gives
\[
 \int_{\rho<r}\rho^2 k\dd h\le Cr,\qquad \int_{\rho>r} k\dd h\le C/r.
\]
Moreover, $k\ge c\rho^{-Q-1}$ on an open dilation cone where $|P\cdot\pi h|/\rho(h)$ is bounded away from zero. Compactness of the allowed set of slopes gives a finite family of such cones, at least one of which works for each $P$.

\emph{Reduction to two frequencies.} We first consider smooth compactly supported functions. The Fourier transform in the central variable turns right translations into twisted translations, as in \cite{Th}. With our choice of phase we obtain, for $h=(w,v')$,
\[
 D_\xi=\nabla_z+2i\xi\mathcal Jz,\quad
 U_h^\xi g(z)=e^{i\xi(v'+2\langle\mathcal J z,w\rangle)}g(z+w),\quad
 \LL^\xi=\pv\!\int(I-U_h^\xi)k(h)\dd h-b\cdot D_\xi .
\]
First restrict the jumps to $\varepsilon<\rho(h)<R$. Pairing $h$ with
$h^{-1}$ gives a symmetric second difference of $L^2$ norm $O(\rho(h)^2)$
for small jumps. For large jumps we use unitarity. These bounds give
$L^2$ convergence on the group and on each fixed fiber as
$\varepsilon\downarrow0$ and $R\to\infty$. Plancherel's theorem and
passage to a subsequence identify the limit on almost every fiber.

At $\xi=0$ the real part of the Fourier multiplier of $\LL^0$ is
$\int(1-\cos(\eta\cdot w))k(h)\dd h\ge c|\eta|$.
This real part is homogeneous of degree one. For $|\eta|=1$ its integral over a bounded open piece of the cone is continuous and strictly positive. Taking the minimum over the unit sphere and the finite family of cones gives a uniform lower bound. Hence $\|\nabla g\|_2\le C\|\LL^0g\|_2$. For $\xi\ne0$, put $a=|\xi|^{1/2}$ and define the unitary dilation $\mathcal U_ag(z)=a^ng(az)$. Then
\[
 U_h^\xi \mathcal U_a=\mathcal U_a U_{\delta_a h}^{\operatorname{sgn}\xi},\qquad
 D_\xi \mathcal U_a=a\mathcal U_aD_{\operatorname{sgn}\xi},\qquad
 \LL^\xi \mathcal U_a=a\mathcal U_a\LL^{\operatorname{sgn}\xi}.
\]
It suffices to prove the estimate for $|\xi|=1$.

\emph{Spectral gap.} For $\xi=\pm1$ we claim that
\begin{equation}\label{gap}
 \|g\|_2\le C\|\LL^\xi g\|_2 .
\end{equation}
For $g\in C_c^\infty(\R^{2n})$ the real part of
$\langle b\cdot D_\xi g,g\rangle$ vanishes since $b$ is real and constant.
Applying unitarity on $\varepsilon<\rho(h)<R$ and then letting
$\varepsilon\downarrow0$ and $R\to\infty$, we obtain
\[
 2\operatorname{Re}\langle\LL^\xi g,g\rangle
   =\int\|(I-U_h^\xi)g\|_2^2 k(h)\dd h .
\]
Let $e=P/|P|$ and $E=\{(w,v'):|w-e|<1/4,\ 0<v'<1\}$. On the disjoint sets
$E$ and $E+(0,\pi)$, the kernel has a common lower bound $k_0>0$,
uniform in $P$. Indeed, $3P_{\min}/4\le |P\cdot w|\le5P_{\max}/4$ and $\rho(h)$
is bounded above there. For $\xi=\pm1$ we have $U_{(w,v'+\pi)}^\xi=-U_{(w,v')}^\xi$.
Restricting the nonnegative integral to these two sets and using the
parallelogram identity, we obtain
\[
 2\operatorname{Re}\langle\LL^\xi g,g\rangle
 \ge k_0\int_E\big(\|g-U_h^\xi g\|_2^2+\|g+U_h^\xi g\|_2^2\big)\dd h
 =4k_0|E|\|g\|_2^2 .
\]
Since $|E|$ is independent of $P$, Cauchy--Schwarz gives \eqref{gap}.

\emph{A local gradient bound.} Suppose that $g$ is supported in a Euclidean ball of fixed radius about the origin. To compare the jump terms at $\xi$ and at zero, put $\phi=\xi(v'+2\langle\mathcal J z,w\rangle)$. On $\rho(h)<r<1$ their difference has integrand
\[
 (1-e^{i\phi})(g(z+w)-g(z))+(1-e^{i\phi}+i\phi)g(z)-i\phi g(z).
\]
The last term integrates to zero on every inversion-symmetric truncation. The first two terms together have $L^2$ norm at most $C\rho(h)^2(\|\nabla g\|_2+\|g\|_2)$, since $z$ stays bounded wherever they contribute. The large jumps contribute at most $Cr^{-1}\|g\|_2$. The drift difference is a bounded multiplier on the support of $g$. We apply the zero-frequency estimate and fix $r$ small enough to absorb $Cr\|\nabla g\|_2$. On this ball $D_\xi-\nabla$ is bounded, so
\[
 \|D_\xi g\|_2\le C_0(\|\LL^\xi g\|_2+\|g\|_2).
\]
For a ball centered at $z_0$, apply the estimate to the magnetic translate
\[
                 e^{2i\xi\langle\mathcal J z_0,z\rangle}g(z_0+z).
\]
Differentiating the phase adds $2i\xi\mathcal J z_0$ to the coefficient of $D_\xi$, and translating the phase by $w$ adds $2\xi\langle\mathcal J z_0,w\rangle$ to its argument. Thus this unitary transformation commutes with both $D_\xi$ and $U_h^\xi$, and the constant $C_0$ is independent of $z_0$.

\emph{Localization.} Take a smooth real lattice partition $\sum_j\chi_j^2=1$ with fixed support radii, bounded overlap and uniformly bounded first and second derivatives. Set $a(z,w)=(\chi_j(z)-\chi_j(z+w))_j$. Its $\ell^2$ norm is at most $C\min(1,|w|)$, and the Taylor remainder after the linear term has norm $O(|w|^2)$ for $|w|\le1$. The vector of jump commutators is $\int a(z,w)U_h^\xi g(z)k(h)\dd h$. On $\rho(h)<r'$ split $U_h^\xi g=g+(U_h^\xi g-g)$. In the first term the part linear in $w$ cancels by inversion. For the second we use
\[
 \|U_h^\xi g-g\|_2\le |w|\|D_\xi g\|_2+|v'|\|g\|_2 ,
\]
which follows by integration along the segment in direction $w$ since $\langle\mathcal J w,w\rangle=0$. The drift commutator is multiplication by $-b\cdot\nabla\chi_j$. The two kernel bounds at the start of the proof now give
\[
 \|([\LL^\xi,\chi_j]g)_j\|_{L^2(\ell^2)}
       \le Cr'\|D_\xi g\|_2+C_{r',B_*}\|g\|_2 .
\]
Since $\sum_j\chi_j^2=1$ and $\sum_j\chi_j\nabla\chi_j=0$, the cross
terms in the product rule cancel and
\[
 \sum_j\|D_\xi(\chi_jg)\|_2^2
 =\|D_\xi g\|_2^2+\int_{\R^{2n}}\sum_j|\nabla\chi_j|^2|g|^2\dd z
 \ge\|D_\xi g\|_2^2 .
\]
Applying the local estimate to each $\chi_jg$ and taking the $\ell^2$
norm yields
\[
 \|D_\xi g\|_2\le C_0\|\LL^\xi g\|_2+C_0Cr'\|D_\xi g\|_2
                   +C_{0,r',B_*}\|g\|_2 .
\]
With $C_0$ already fixed, choose $r'$ so that $C_0Cr'<1/2$ and absorb the middle term. The spectral gap \eqref{gap} then controls the last term. Scaling back and integrating over the fibers proves \eqref{inverse} for smooth compactly supported functions. Approximation by left convolution and \eqref{linest} give the result for compactly supported Lipschitz functions.
\end{proof}

\subsection{Mean oscillation and an interpolation inequality}
All averages in this subsection are taken over Kor\'anyi balls.

\begin{lemma}\label{local2}
For $\rho(g)\le R/4$ one has
\begin{equation}
 \int_{R<\rho(h)<2R}|k_P(g^{-1}h)-k_P(h)|\dd h
 \le C R^{-1}\big(\rho(g)/R\big)^\mu .
 \label{shift}
\end{equation}
If $v$ is compactly supported and Lipschitz, $L=\Lip v$ and $F=\LL v$, then
\begin{equation}
 \sup_B\av{|F-F_B|^2}{B}^{1/2}\le C L,\qquad F_B=\av{F}{B}.
 \label{bmo}
\end{equation}

\end{lemma}
\begin{proof}
By homogeneity we may take $R=1$ in \eqref{shift}. Write $\Phi(s)=|s|^{d_0-1}$, $s=P\cdot\pi h$ and $\ell_g=P\cdot\pi g$, with $\Phi\equiv1$ when $d_0=1$. On the unit annulus, $3/4\le\rho(g^{-1}h)\le9/4$. Separating the radial and angular factors bounds the integrand by
\[
 C\rho(g)\Phi(s-\ell_g)+C|\Phi(s-\ell_g)-\Phi(s)|.
\]
Slices perpendicular to $P$ have uniformly bounded measure, and $|P|^{-1}\le P_{\min}^{-1}$. The integral of the first term is $O(\rho(g))$ by local integrability of the translated power. The second term vanishes if $\ell_g=0$ or $d_0=1$. Fix $C_*>\max(2,2P_{\max})$. For $0<|\ell_g|\le1$, the region $|s|\le2|\ell_g|$ contributes at most $C|\ell_g|^{d_0}$. On the complement the mean value theorem bounds the integral by
\[
 C|d_0-1|\,|\ell_g|\int_{2|\ell_g|}^{C_*}t^{d_0-2}\dd t .
\]
For $d_0\ne1$ this is at most $C|\ell_g|^\mu$. If $|\ell_g|>1$, then $\rho(g)\ge1/P_{\max}$ and uniform integrability on bounded intervals suffices. This proves \eqref{shift}.

Fix $B=B_r(x_0)$ and choose $0\le\chi\le1$ equal to one on $4B$, supported in $8B$, with $\Lip\chi\le C/r$. Set
\[
 v_0=(v-v(x_0))\chi,\qquad v_1=v-v(x_0)-v_0 .
\]
By \eqref{linest}, $\|\LL v_0\|_2\le CL|B|^{1/2}$. Although $v_1$ need not be in $L^2$, it is bounded and vanishes on $4B$. Pairing with tests supported on $B$ shows that the remaining term is the absolutely convergent integral $H(x)=-\int_{(4B)^c}v_1(y)k_P(x^{-1}y)\dd y$.

For $x=x_0g\in B$ write $y=x_0h$, so $x^{-1}y=g^{-1}h$. On $2^jr<\rho(h)<2^{j+1}r$ we have $|v_1(y)|\le 2^{j+1}Lr$. Applying \eqref{shift} on each annulus gives
\[
 |H(x)-H(x_0)|\le CL\sum_{j\ge2}2^{-j\mu}\le C' L .
\]
On $B$ we have $F=\LL v_0+H$ almost everywhere. Using $H(x_0)$ as a comparison constant in the mean square oscillation proves \eqref{bmo}.
\end{proof}

\begin{lemma}\label{local3}
For $v$ as in Lemma~\ref{local2},
\begin{equation}
 \|\D v\|_2^2\le C\|\LL v\|_2^2\le C' \Lip v\,\|\LL v\|_1 .
 \label{interp}
\end{equation}
\end{lemma}
\begin{proof}
Set $F=\LL v$ and $L=\Lip v$. The function $F$ lies locally in $L^2$. For $\supp v\subset B_D$, Tonelli's theorem and the vanishing of the drift outside the support give
\[
 \int_{B_{2D}^c}|F|\le \|v\|_1\int_{\rho(g)\ge D}k_P(g)\dd g\le C D^{-1}\|v\|_1 .
\]
This proves $F\in L^1$ without introducing any dependence on $D$ in the estimate to follow. Suppose $L>0$. At each Lebesgue point of $|F|$ where $|F|>L$, choose the largest dyadic radius for which the average of $|F|$ exceeds $L$. Differentiation and integrability ensure that such a radius exists and that all these radii are uniformly bounded. Select disjoint balls $B_j$ whose fivefold dilates cover the chosen points. By maximality the average of $|F|$ on $8B_j$ is at most $L$. Applying \eqref{bmo} on $8B_j$ gives
\[
 \int_{\{|F|>L\}}|F|^2
 \le\sum_j\int_{8B_j}|F|^2
 \le CL^2\sum_j|B_j|\le CL\|F\|_1 .
\]
Only the disjoint balls $B_j$ enter the volume sum. On the complement of the level set, $|F|^2\le L|F|$. This proves the second inequality in \eqref{interp}. The first follows from Proposition~\ref{coerc}. If $L=0$, then $v=0$ by compact support.
\end{proof}

\subsection{A quantitative local estimate}
\begin{proposition}\label{local4}
Fix a compact set $K\Subset U'$ with $U'$ bounded and open. Let $W$ be compactly supported with $\Lip W\le M_0$ and $h=\|W\|_\infty\le1$. Set $R=\B_{\delta,P}W-b\cdot\D W$. Then
\begin{equation}
 \|\D W\|_{L^2(K)}^2
 \le C\big(\|R\|_{L^1(U')}+\delta^\mu\|\D W\|_2+h(1+|\log h|)\big)
 \label{quant}
\end{equation}
for all sufficiently small $\delta>0$, with the last term interpreted as zero at $h=0$. Besides the fixed structural bounds, $C$ depends only on $M_0,K,U^\prime$.
\end{proposition}
\begin{proof}
Choose $\zeta\in C_c^\infty(U')$ equal to one near $K$. Expanding the product gives
\[
 [\LL,\zeta]W=W\LL\zeta-
     \int_{\HH}\diff_g\zeta\,\diff_gW\,k_P(g)\dd g .
\]
The first term has $L^1$ norm at most $C_\zeta h$ by the local $L^2$ and tail bounds for $\LL\zeta$. For the second, we use $\|\diff_g\zeta\|_1\le C_\zeta\min(\rho(g),1)$ and $|\diff_gW|\le\min(M_0\rho(g),2h)$. Since the radial measure of $k_P$ is $c_P t^{-2}\dd t$ with $c_P$ uniformly bounded, the $L^1$ norm of the integral is at most
\[
 C\int_0^\infty \min(t,1)\min(M_0t,2h)\frac{\dd t}{t^2}
       \le C' h(1+|\log h|).
\]
For $h>0$ split at $h$ and $1$. The case $h=0$ is immediate. These estimates justify passing from the product formula on symmetric annuli to the displayed commutator identity. By Cauchy--Schwarz and \eqref{linest},
\[
 \|\zeta(\LL W-R)\|_1
 \le\|\zeta\|_2\|\A_P W-\B_{\delta,P}W\|_2
 \le C\|\zeta\|_2\delta^\mu\|\D W\|_2 .
\]
Since $\Lip(\zeta W)\le C(\zeta,M_0)$, Lemma~\ref{local3} applied to $\zeta W$ gives \eqref{quant} independently of the support of $W$.
\end{proof}

\begin{proof}[Proof of Theorem~\ref{tools}]
Propositions~\ref{lin} and \ref{coerc} give \eqref{mainlin} and
\eqref{maindrift}. The triangle inequality now yields
\[
 \|\D W\|_2\le C\|\B_{\delta,P}W-b\cdot\D W\|_2+
                 C'\delta^\mu\|\D W\|_2 .
\]
Choose $\delta_0$ so that $C'\delta_0^\mu\le1/2$ and absorb the last
term. For the local assertion apply Proposition~\ref{local4} to the
sequence and use $h(1+|\log h|)\to0$ as $h\downarrow0$.
\end{proof}

\section{Contact inequalities at the critical order}\label{sec:critical}

We prove Theorem~\ref{weak}\textup{(i)} when $\sigma=d_0$. We use the locally Lipschitz representative of $u$, which is positive by Lemma~\ref{low}. For $\varsigma\in\{1,-1\}$ set
\[
 v=\varsigma u,\qquad f(x,G)=\varsigma(\tau+u(x))^p|G|^q.
\]
By oddness it suffices to verify the upper test for $\PP v=f(x,\D v)$ at every contact with nonzero horizontal slope. On compact subsets of the domain, $f$ is continuous in $(x,G)$ and $f(x,\D v)$ is essentially bounded. The drift below comes from the penalty, so we never differentiate $f$.

Suppose a test fails. At a nearly maximizing contact pair for a
penalized principal value we take an envelope of the error in the
affine approximation. We estimate the same residual on two sets.
On the coincidence set, weak comparison retains the strict gap from
the failed test. Elsewhere, a reflection of jumps gives a strict
decrease wherever the normalized gradient is small. Together these estimates force the set of small gradients to have vanishing measure. By Proposition~\ref{local4} it must fill almost all of the unit ball.

\subsection{Principal values at points with an upper support}
We call $(x,P)$ a contact pair if $v$ admits a local $C^2$ upper support $\phi$ at $x$ with $\D\phi(x)=P\ne0$. The radius of the supporting ball may depend on the pair. Write $T(x)$ for the concentric principal value of $\PP v$ at $x$ whenever it exists.

\begin{lemma}\label{realpv}
For every contact pair $(x,P)$ the principal value $T(x)$ exists. It dominates the patched values of every such upper support on sufficiently small balls and is bounded above by any local essential upper bound for $f(\cdot,\D v)$ near $x$. Moreover,
\begin{equation}\label{tangent}
 \lim_{r\downarrow0}\ \sup_{g\in B_A}
 \left|\frac{v(x\delta_r g)-v(x)}r-P\cdot\pi g\right|=0
 \qquad (A<\infty).
\end{equation}
\end{lemma}
\begin{proof}
Fix a small supporting ball on which the source has the stated essential upper bound. By Lemma~\ref{weakcomp} the same bound holds for the patched values. Put $a_y=\phi(x)-\phi(y)$ and $d_y=\phi(y)-v(y)\ge0$. As the ball shrinks, the patched value increases by the integral of
\[
 \kappa[J_m(a_y+d_y)-J_m(a_y)]\,d(x,y)^{-Q-d_0}
\]
over the intervening annulus. The integrand is nonnegative and the total increase is bounded. Hence the difference is integrable down to radius zero. By Lemma~\ref{pvlemma} the contribution of $\phi$ inside the shrinking ball tends to zero. The limit of the patched values is therefore $T(x)$, proving the first assertions.

Suppose that $d_{y_j}\ge c r_j$ along a sequence with $r_j=d(x,y_j)\downarrow0$. By local Lipschitz continuity, $d_y\ge cr_j/2$ on $B_{\varepsilon r_j}(y_j)$ for some fixed $\varepsilon\in(0,1/2)$. Since $|a_y|\le Cr_j$ there, homogeneity and strict monotonicity give a lower bound $c' r_j^{d_0}$ for the numerator. Each such ball thus contributes at least a fixed positive amount, contrary to absolute continuity of the integral. We conclude that $d_y=o(d(x,y))$ uniformly as $y\to x$. The horizontal Taylor expansion of $\phi$ now gives \eqref{tangent}.
\end{proof}

The rescaled source also has a distributional limit. For every contact pair $(x,P)$ and every $\psi\in C_c^\infty(\HH)$,
\begin{equation}\label{meanf}
 \int \psi(g)f(x\delta_r g,\D v(x\delta_r g))\dd g
    \xrightarrow{\,r\downarrow0\,} T(x)\int\psi .
\end{equation}
The essential point in the proof of \eqref{meanf} is that the tail converges uniformly as the center moves over a bounded set in the rescaled coordinates.

\begin{lemma}\label{movetail}
Fix a contact pair $(x_*,P)$ and write $U_r(x)=(v(x_*\delta_r x)-v(x_*))/r$. For each fixed $A$,
\[
 \lim_{r\downarrow0}\sup_{x\in B_A}
 \left|\kappa\int_{\rho(h)>1}J_m(\diff_h U_r(x))
                \frac{\dd h}{\rho(h)^{Q+d_0}}-T(x_*)\right|=0 .
\]
\end{lemma}
\begin{proof}
Fix $R>4(A+1)$. On $1<\rho(h)<R$, the increments converge uniformly for $x\in B_A$ to $-P\cdot\pi h$ by \eqref{tangent}. The limiting integral vanishes by oddness. On $\rho(h)>R$ we return to the original coordinates. Write $X=x_*\delta_r x$, $t=d(x_*,y)$ and $t_X=d(X,y)$. The powers of $r$ cancel because $\sigma=d_0$. We compare the integral centered at $X$ over $t_X>Rr$ with the integral centered at $x_*$ over $t>Rr$.

Choose $r_*>0$ within the Lipschitz neighborhood of $x_*$. Since $|t_X-t|\le Ar$, the symmetric difference of the two domains lies in $(R-A)r\le t\le(R+A)r$ and contributes $O_A(R^{-1})$ for small $r$. In the common region with $t<r_*$ the relative error in the kernel is $O_A(r/t)$, and the numerator changes by at most $C_A r^\mu t^{d_0-\mu}$. This part of the error is bounded by
\[
 C_A\int_{(R-A)r}^{r_*}\left(\frac rt+\left(\frac rt\right)^\mu\right)
                 \frac{\dd t}{t}\le C_A(R^{-1}+R^{-\mu}).
\]
For $t\ge r_*$ the error tends uniformly to zero after integration, by dominated convergence with the majorant from \eqref{tail}. The integral centered at $x_*$ tends to $T(x_*)$. We first take the upper limit as $r\downarrow0$ with $R$ fixed and then let $R\to\infty$.
\end{proof}

To obtain \eqref{meanf}, test the rescaled equation against $\psi$. For $\rho(h)<1$ the test difference supplies one extra power of $\rho(h)$. Local Lipschitz continuity then gives an integrable majorant, and the limiting weak pairing with the affine tangent vanishes by symmetry. Lemma~\ref{movetail} handles the remaining jumps. For a fixed nonnegative $\psi$ of integral one, consider the laws of $\D v(x\delta_r g)$ under $\psi(g)\dd g$. They have common compact support. By \eqref{tangent} and integration by parts, any weak limit has mean $P$. By \eqref{meanf} its $q$-th absolute moment is $T(x)/(\varsigma(\tau+u(x))^p)$. These two moments alone do not give the upper test for all $q>0$.

\subsection{Selection of contact pairs and choice of scales}
Suppose an upper test fails. The failure persists as the supporting ball shrinks, so Lemma~\ref{realpv} gives a contact pair $(x_0,P_0)$ and a constant $c>0$ such that
\[
 T(x_0)>f_0+8c,\qquad f_0=f(x_0,P_0).
\]
Choose a compact product neighborhood of $(x_0,P_0)$ in $\Omega\times(\R^{2n}\setminus\{0\})$ on which $|f-f_0|<c$. Choose its slope component and a nonempty open set $D\Subset\{\zeta\in\R^{2n}:1<|\zeta|<2\}$ so that
\[
                  |P\cdot\zeta|\ge c_1>0
\]
for every slope in that component and every $\zeta\in D$. For example, take $D$ to be a small ball about $3P_0/(2|P_0|)$ and the slopes sufficiently close to $P_0$. We fix both sets now and use the same $D$ in the reflection argument below.

Lemma~\ref{realpv} gives a common upper bound for $T$ at all contact pairs in this neighborhood. Over these pairs consider the supremum of
\[
 T(x)-L\big(|x-x_0|_{\rm E}^2+|P-P_0|^2\big),
\]
where $|\cdot|_{\rm E}$ denotes the Euclidean norm in coordinates. By comparison with $(x_0,P_0)$ and the common upper bound for $T$, we can fix $L$ so large that all pairs within $c$ of the supremum stay a fixed positive distance from the boundary of the neighborhood. We do not need the set of contact pairs to be closed.

For $0<\epsilon_i<c$ choose an $\epsilon_i$-maximizer $(x_i,P_i)$ and set $b_i=2L(P_i-P_0)$ and $T_i=T(x_i)$. Then $|b_i|\le B_*$ for a fixed $B_*$. Expanding the penalty, we find that every contact pair $(y,S)$ in the original neighborhood satisfies
\begin{equation}\label{choose}
\begin{aligned}
 T_i&\ge f_0+7c,\\
 T(y)&\le T_i+b_i\cdot(S-P_i)+L|S-P_i|^2+C|y-x_i|_{\rm E}+\epsilon_i .
\end{aligned}
\end{equation}

We choose the scales in the following order. First fix
$\theta_i\downarrow0$ sufficiently small and set
\[
 \delta_i=\theta_i^{2/\mu},\qquad \epsilon_i=\delta_i\theta_i^2 .
\]
We choose $r_i$ only after fixing $(x_i,P_i)$ to this accuracy. Suppress indices on $\theta,\delta,\epsilon,r$ and set $P=P_i$, $b=b_i$,
\[
 X=x_i\delta_r x,\qquad U(x)=\frac{v(X)-v(x_i)}r,\quad
 \ell_P(x)=P\cdot\pi x,\qquad w=U-\ell_P .
\]
Since $\sigma=d_0$, we have $\PP U=f(X,\D U)$ weakly in the rescaled domain. Write $\dd\lambda(h)=\kappa\rho(h)^{-Q-d_0}\dd h$, and let $(\PP)_{<1}$ denote the part of $\PP$ with $\rho(h)<1$. For each fixed $i$, Lemmas~\ref{realpv} and \ref{movetail} allow us to take $r_i$ so small that the physical image of $\overline B_{10}$ stays in a common compact subset of $\Omega$ and
\begin{equation}\label{smallchoice}
\begin{gathered}
 r\le\delta\theta^4,\qquad \|w\|_{L^\infty(B_{10})}\le\delta\theta^4,\\
 \sup_{x\in B_5}\left|\int_{\rho(h)>1}J_m(\diff_hU(x))\dd\lambda(h)-T_i\right|
                 \le \delta\theta^3 .
\end{gathered}
\end{equation}
Neither the supporting radii nor the rates of convergence need be uniform in the contacts. All subsequent constants are independent of $i$ unless stated otherwise.

\subsection{An envelope and its coincidence set}
For a displacement $a'=(Z,T)$, with central coordinate $T$, set
\[
 N_\theta(a')=(|Z|^4+\theta^4T^2)^{1/4},\qquad
 V(x)=\max_{y\in\overline B_9}\{w(y)-\delta N_\theta(x^{-1}y)\},\qquad x\in B_6 .
\]
Since $y=x$ is admissible, $V\ge w$ and $|V|\le\delta\theta^4$. At every maximizing $y$ we have
\begin{equation}\label{nearxy}
 N=N_\theta(x^{-1}y)\le2\theta^4,\qquad d(x,y)\le N/\theta\le2\theta^3 .
\end{equation}
The left and right horizontal derivatives of $N_\theta$ are
$(|Z|^2 Z\pm\theta^4 T\mathcal J Z)/N^3$ away from the identity. Their norms are at most $1+\theta^2$ since $|Z|\le N$ and $\theta^2|T|\le N^2$. Integration along horizontal paths and continuity at the identity give a common Lipschitz bound $C\delta$ for the functions of $x$ in the maximum, hence also for $V$. Take a smooth cutoff $0\le\chi\le1$ supported in $B_6$ and equal to one on $B_4$. Extend $W=\chi V/\delta$ by zero. We have
\begin{equation}\label{Wbounds}
 \|W\|_\infty\le\theta^4,\qquad \Lip W+\|\D W\|_2\le C .
\end{equation}
Write
\[
 E=\{x\in B_2:V(x)=w(x)\},\qquad
 R_i=\B_{\delta,P}W-b\cdot\D W .
\]
The slopes and drifts stay in fixed bounded sets and the slopes stay
away from zero. Thus \eqref{Wbounds} allows us to use Section~\ref{sec:lin}
uniformly for all large $i$. To estimate $R_i$ we first isolate the
small jumps. If $x\in B_2$ and $\rho(h)<1$, then $x,xh\in B_4$,
where $\ell_P+\delta W=\ell_P+V$. We claim that on $B_2$, in
distributions and with the error bounded in $L^\infty$,
\begin{equation}\label{trunceq}
 \delta\B_{\delta,P}W=(\PP)_{<1}(\ell_P+V)+O(\delta\theta^4).
\end{equation}
Indeed, the affine term integrates to zero on each concentric annulus. On $t\le\rho(h)<2t$ with $t\ge1$, the perturbation of the affine increment has absolute value at most $2\delta\theta^4$. For $d_0<1$, apply \eqref{scalar} at $p_P(h)$ and use
$\int_{\rho(h)\sim t}|p_P(h)|^{d_0-1}\dd h\le Ct^{Q+d_0-1}$.
For $d_0\ge1$, apply the mean value theorem. In either case the cost is at most $C\delta\theta^4/t$. Summing over dyadic $t\ge1$ proves \eqref{trunceq}. By Proposition~\ref{lin} the local term has an $L^2$ representative on $B_2$. At infinity we have integrated only the difference from the affine increment, so no tail condition on $\ell_P$ is needed.

\begin{lemma}\label{coinc}
For all sufficiently large $i$, $R_i\le -c/\delta$ almost everywhere on $E$.
\end{lemma}
\begin{proof}
Set $\mathfrak h=\chi(V-w)$, extended by zero, and $\widetilde U=U+\mathfrak h$. Then $\mathfrak h\ge0$ and $\widetilde U=\ell_P+V$ on $B_4$. By \eqref{trunceq} and separation of the tail, $\PP\widetilde U$ has a locally integrable representative on $B_2$. For this step we fix $i$, so a local bound on the tail depending on $i$ suffices. Test the difference of the two weak operators against
$\xi q_\upsilon(\mathfrak h)$, where $0\le\xi\in C_c^\infty(B_2)$ and $q_\upsilon(s)=(1-s/\upsilon)_+$ for $s\ge0$. For fixed $\upsilon$ these compactly supported Lipschitz tests are admissible by approximation.

Use $\diff$ for the endpoint difference and a bar for the endpoint average. With $G=J_m(\diff\widetilde U)-J_m(\diff U)$ we have
\[
 G\diff(\xi q_\upsilon)=G\bar\xi\,\diff q_\upsilon+G\bar q_\upsilon\,\diff\xi
       \le |G|\,|\diff\xi| .
\]
The first term is nonpositive because $G$ has the sign of $\diff \mathfrak h$ and $q_\upsilon$ is nonincreasing. The upper bound is integrable against the kernel, uniformly in $\upsilon$. Indeed, near the diagonal the numerator is $O(\rho^{d_0+1})$, and away from it we use the tail condition.

Apply the reverse Fatou lemma to the full product as $\upsilon\downarrow0$. Its pointwise limit $G\diff(\xi\mathbf1_{\{\mathfrak h=0\}})$ is nonpositive. If $\mathfrak h$ vanishes at both endpoints, then $G=0$. If it vanishes at neither, the test difference is zero. If it vanishes at just one, the sign follows from monotonicity. For the locally integrable representatives, dominated convergence applies. Since $\{\mathfrak h=0\}\cap B_2=E$, it follows that
\[
             \int_E\xi(\PP\widetilde U-\PP U)\dd x\le0 .
\]
Thus $\PP\widetilde U\le\PP U$ almost everywhere on $E$. We have not used $\mathbf1_E$ as an energy test.

At $x\in E$ the two functions agree. The change in the exterior integral is supported on $1\le\rho(h)\le8$, and at each affected endpoint both functions differ from $\ell_P$ by at most $C\delta\theta^4$. Comparing each increment separately with the affine increment as in \eqref{trunceq} bounds this change by $C\delta\theta^4$. By differentiation on level sets along horizontal lines, we have $\D U=P+\delta\D W$ almost everywhere on $E$. In particular $(X,\D U)$ lies in the chosen product neighborhood there for all large $i$. Using \eqref{choose}, \eqref{smallchoice} and the bound on $b$, we obtain almost everywhere on $E$
\[
 \delta R_i\le f_0+c-T_i+C(\delta+\delta\theta^3+\delta\theta^4)\le-c .
\]
\end{proof}

\subsection{Moving the support off the coincidence set}
Fix $i$. We need convergence almost everywhere at the base point $x$
and a principal value at every contact selected by a maximizer $y$.
A null set in the $y$ variable would not suffice.

By Proposition~\ref{lin} choose $\varepsilon_j\downarrow0$ so that
the sharp truncations of $\B_{\delta,P}W$ converge almost everywhere
to its $L^2$ representative. The affine term cancels on each annulus
and the outer integral in \eqref{trunceq} is independent of
$\varepsilon_j<1$. Thus the local integral converges along the same
sequence almost everywhere in $B_2$. Fix $x\in B_2\setminus E$
where this convergence holds and all horizontal coordinate derivatives
of $W$ exist. This excludes only a null set.

Choose any maximizer $y$ for $V(x)$. Write $a'=x^{-1}y=(Z,T)$ and $N=N_\theta(a')>0$. By \eqref{nearxy}, $y$ is interior to $B_9$. Fixing $y$ gives a lower support for $\ell_P+V$ at $x$, while fixing $x$ gives the upper support
$\ell_P(\cdot)+V(x)+\delta N_\theta(x^{-1}\cdot)$
for $U$ at $y$. Their respective horizontal slopes are
\begin{equation}\label{twoslopes}
 P_x=P+\delta\frac{|Z|^2Z-\theta^4 T\mathcal J Z}{N^3},
 \qquad
 P_y=P+\delta\frac{|Z|^2Z+\theta^4 T\mathcal J Z}{N^3}.
\end{equation}
Indeed changing $x$ to $xe_\upsilon$ changes $a'$ to $e_\upsilon^{-1}a'$, while changing $y$ to $ye_\upsilon$ changes it to $a'e_\upsilon$. Hence
\[
 P_x=P+\delta\D W(x),\qquad |P_x-P_y|\le2\delta\theta^2,
 \qquad |\D W(x)|\ge |Z|^3/N^3 .
\]
Both slopes remain uniformly bounded away from zero. At the physical point $Y=x_i\delta_r y$, the rescaled support yields a contact pair $(Y,P_y)$ for $v$. Since $x_i$ stays in a compact set and $y\in B_3$, we have $|Y-x_i|_{\rm E}=O(r)$. Thus $(Y,P_y)$ lies in the neighborhood used in \eqref{choose} for all large $i$. Lemma~\ref{realpv} gives the principal value at \emph{every} such $Y$. Applying \eqref{choose} at this pair and subtracting the tail in \eqref{smallchoice}, we obtain
\begin{equation}\label{moving}
 (\PP)_{<1}U(y)\le\delta b\cdot\D W(x)
       +C(\delta^2+\delta\theta^2+r+\epsilon+\delta\theta^3).
\end{equation}
In particular, the exceptional set in the truncation argument depends
only on $x$, irrespective of which maximizer we choose.

In fact the local principal value exists almost everywhere on
$B_2\setminus E$. Strict separation and compactness keep the maximizers
locally away from the diagonal, giving the defining functions a common
local lower Hessian bound. Thus $V$ is locally semiconvex. Apply
Alexandrov's theorem \cite[Theorem~A.2]{CIL} and Lemma~\ref{pvlemma}.
Only the chosen sequence is needed below.

To compare the two local integrals, write $D_x(h)=\diff_h(\ell_P+V)(x)$ and $D_y(k)=\diff_k U(y)$. If $\rho(h),\rho(k)<1$ and $\pi h=\pi k$, using $yk$ as a competitor at $xh$ gives
\begin{equation}\label{jump}
 D_x(h)\le D_y(k)+\delta[N_\theta(h^{-1}a'k)-N].
\end{equation}
Here $xh\in B_3$ and $yk\in B_4$. The affine increments cancel exactly.

\smallskip
\noindent\emph{Innermost jumps.}
For $\rho(h)<\theta^2N$ use the two supports separately. They give
\[
 D_x(h)\le-P_x\cdot\pi h+C\delta\rho(h)^2/N,\qquad
 D_y(h)\ge-P_y\cdot\pi h-C\delta\rho(h)^2/N .
\]
For uniformity in $N$ and $\theta$, normalize the penalty at $(Z/N,\theta^2 T/N^2)$, which lies on the unit gauge sphere. The first-order changes in the normalized variables are $O(\rho(h)/N)$, and the purely central remainder is $O(\rho(h)^2/N^2)$. The gauge has uniformly bounded second derivatives in a fixed neighborhood of this sphere. Rescaling gives the two bounds above.

On each concentric annulus of radius $t$, cancel the odd term at each endpoint separately. The remaining upper bound for the difference of the two integrals is $C\delta t/N$. Indeed, for $d_0<1$ the contribution at the first endpoint is bounded by
\[
 C\delta\frac{t^2}{N}t^{-Q-d_0}
       \int_{\rho(h)\sim t}|P_x\cdot\pi h|^{d_0-1}\dd h
 \le C\delta t/N ,
\]
and the estimate at the second endpoint uses $P_y$. For $d_0\ge1$ the derivative is bounded by $Ct^{d_0-1}$. For the fixed pair $x,y$ we have $\varepsilon_j<\theta^2N$ for all
large $j$. Summing down to $\varepsilon_j$ and then letting $j\to\infty$
gives a total upper error of $C\delta\theta^2$, uniformly as $N\downarrow0$.

\smallskip
\noindent\emph{Synchronous jumps.}
Let $I=\{\theta^2N<\rho(h)<1\}$. For $h=(z,t)$ and $k=(z,t')$ the group law gives
\[
 h^{-1}a' k=(Z,T+t'-t+4\langle\mathcal J Z,z\rangle).
\]
For $Z\ne0$ we have $|\partial_TN_\theta|\le C\theta^2/|Z|$, and a central change $v'$ always changes the penalty by at most $\theta\sqrt{|v'|}$. Thus for $k=h$ the absolute change is bounded by
$C\min(\theta^2\rho(h),\theta\sqrt{N\rho(h)})$, including $Z=0$ when the change vanishes.

On every annulus of radius $t$ in $I$ we have $\int_{\rho(h)\sim t}|D_x(h)|^{d_0-1}\dd h\le Ct^{Q+d_0-1}$. If $d_0<1$, use $D_x(h)=-P\cdot\pi h+\delta\diff_h W(x)$ and the monotone change of variables in the proof of \eqref{twosides}. For $d_0\ge1$ the Lipschitz bound suffices. Wherever $D_x(h)>D_y(h)$, inequality \eqref{jump} bounds their difference from above. When $d_0<1$, we apply \eqref{scalar} at $D_x(h)$ because the angular bound is available for this increment. When $d_0\ge1$, we use $|D_x(h)|+|D_y(h)|\le Ct$. Summing the annular estimates gives
\begin{equation}\label{synchronous}
\begin{aligned}
 \int_I[J_m(D_x(h))-J_m(D_y(h))]_+\,\dd\lambda(h)
 &\le C\delta\int_{\theta^2N}^\infty
       \min(\theta^2,\theta\sqrt{N/t})\frac{\dd t}{t}\\
 &\le C\delta\theta^2(1+|\log\theta|).
\end{aligned}
\end{equation}
The two bounds agree at $t=N/\theta^2$. The ratio of this scale to the
lower limit is $\theta^{-4}$, so the logarithm is independent of $N$.
The positive part in \eqref{synchronous} bounds the contribution of any
subset of the synchronous jumps.

\subsection{Reflection of the central coordinate}
Guillen, Mou and \'Swi\k{e}ch \cite{GMS} used couplings of L\'evy measures
in comparison arguments for viscosity solutions. Here the jump measures
coincide, and their common density is even in the central coordinate.
We use this symmetry to obtain a strict decrease when $|Z|\le c_0N$,
where $c_0=1/4$.

Set $R=\sqrt{|T|}$. Since $N>0$ and $|Z|\le N/4$, we have $R>0$,
$N\asymp\theta R$ and $R\le N/\theta\le2\theta^3$. Recall the fixed
set $D$ on which $|P\cdot\zeta|\ge c_1$ for every selected slope.
For $\zeta\in D$ and $1/8<\upsilon<3/16$ put
\[
 h_\pm=(R\zeta,\pm R^2\upsilon).
\]
Both boxes lie in $I$ since $\theta^2N<R<\rho(h_\pm)<3R<1$.
Let $\mathcal S$ interchange $h_+$ and $h_-$ and fix the rest of $I$.
The two parametrizations have absolute Jacobian $R^Q$ and pull back
$\lambda$ to the same density
$\kappa R^{-d_0}(|\zeta|^4+\upsilon^2)^{-(Q+d_0)/4}$.
Consequently,
\begin{equation}\label{coupling}
 \mathcal S_\#(\lambda|_I)=\lambda|_I,\qquad
 \Pi=(\mathrm{id},\mathcal S)_\#(\lambda|_I).
\end{equation}
Both marginals of $\Pi$ are $\lambda|_I$, so pairing $h$ with $\mathcal S h$
leaves the difference of the two integrals unchanged. Outside the boxes
we use \eqref{synchronous}.

Set $a_0=|Z|/(\theta R)$, $s_0=\sgn T$, $e=4\langle\mathcal J Z,\zeta\rangle/R$
and $F(t)=(a_0^4+t^2)^{1/4}$. We have $a_0^4\le1/255$ and $|e|\le3\theta$.
For the pair $(h_\mp,h_\pm)$, the change in the penalty in \eqref{jump} is
\[
 d_\pm=\theta R[F(s_0+e\pm2\upsilon)-F(s_0)] .
\]
For either sign of $T$, the interval of radius $2\upsilon$ about $s_0+e$
lies in $1/2\le |t|\le3/2$ for small $\theta$. There $|F'|\le1$ and
\[
 F''(t)=\frac{2a_0^4-t^2}{4(a_0^4+t^2)^{7/4}}\le-c_3<0 .
\]
Taking the centered second difference at $s_0+e$ and using $2\upsilon\ge1/4$,
we obtain
\[
 d_++d_-\le\theta R[-c_3(2\upsilon)^2+2|e|]\le-c_4\theta R,\qquad
 |d_\pm|\le C\theta R .
\]
Write $A_\pm=D_x(h_\mp)$. By \eqref{jump},
$D_y(h_\pm)\ge A_\pm-\delta d_\pm$. Both segments with endpoints
$A_\pm/R$ and $(A_\pm-\delta d_\pm)/R$ lie within $C\delta$ of
$-P\cdot\zeta$, by \eqref{Wbounds}. They stay uniformly away from zero.
Thus on both segments $J_m'=d_0|P\cdot\zeta|^{d_0-1}+O(\delta)$,
even for $1<m<2$. Using this common leading term and monotonicity gives
\[
 \begin{aligned}
 \sum_\pm[J_m(A_\pm)-J_m(D_y(h_\pm))]
 &\le\sum_\pm[J_m(A_\pm)-J_m(A_\pm-\delta d_\pm)]\\
 &=\delta R^{d_0-1}
   \big[d_0|P\cdot\zeta|^{d_0-1}(d_++d_-)+O(\delta\theta R)\big]\\
 &\le -c_5\delta\theta R^{d_0} .
 \end{aligned}
\]
Integration over $D\times(1/8,3/16)$ against the common density cancels
$R^{d_0}$ and gives a contribution at most $-c_6\delta\theta$,
uniformly as $R\downarrow0$. The estimate holds for every maximizer
satisfying the geometric condition, so no measurable selection is needed.

\subsection{Completion of the proof}
Restoring the indices, set
\[
 H_i=\theta_i^2(1+|\log\theta_i|),\qquad
 Z_i^0=\{x\in B_2\setminus E_i:|\D W_i(x)|<c_0^3\}.
\]
On $Z_i^0$ the bound following \eqref{twoslopes} gives $|Z|<c_0N$ for every maximizer. We reflect the jumps there and pair them synchronously elsewhere in $B_2\setminus E_i$. Combining the comparison on $E_i$ from Lemma~\ref{coinc} with \eqref{trunceq}, \eqref{moving}, the innermost estimate, \eqref{synchronous} and the strict decrease established at the end of Section~5.5 for the coupling in \eqref{coupling}, we obtain
\begin{equation}\label{deficit}
 R_i\le C H_i-c\delta_i^{-1}\mathbf1_{E_i}-c'\theta_i\mathbf1_{Z_i^0}
        \quad\text{almost everywhere on }B_2 .
\end{equation}
Indeed, after division by $\delta_i$, the positive errors are at most
\[
 C\big(\delta_i+H_i+\theta_i^3+\theta_i^4+(r_i+\epsilon_i)/\delta_i\big)
 \le C'H_i=o(\theta_i),
\]
since $\delta_i\le\theta_i^2$, $r_i/\delta_i\le\theta_i^4$ and $\epsilon_i/\delta_i=\theta_i^2$.

\emph{Measure estimates.} Take $0\le\psi\le1$ smooth, supported in $B_2$ and equal to one on $B_{3/2}$. By \eqref{linest}, symmetry and \eqref{Wbounds},
\[
 \int\psi R_i=\int W_i(\A_{P_i}\psi+b_i\cdot\D\psi)
                   +O(\delta_i^\mu\|\D W_i\|_2)=O(\theta_i^2).
\]
Here $\|\A_{P_i}\psi+b_i\cdot\D\psi\|_1$ is uniformly bounded by the local $L^2$ estimate and the separated tail bound. Also, $\|\D W_i\|_2$ is uniformly bounded by \eqref{Wbounds}, with $\delta_i^\mu=\theta_i^2$. Integrating \eqref{deficit} now gives
\[
 |E_i\cap B_{3/2}|\le C\delta_i H_i,\qquad
 |Z_i^0\cap B_{3/2}|\le C H_i/\theta_i .
\]
To apply the local estimate, we also need control of the absolute integral. The upper bound on $R_i^+$ in \eqref{deficit} yields
\[
 \int_{B_{3/2}}|R_i|\le\int\psi |R_i|
        =2\int\psi R_i^+-\int\psi R_i\le C H_i .
\]
\emph{The contradiction.} Outside $E_i\cup Z_i^0$ we have $|\D W_i|\ge c_0^3$ almost everywhere in $B_1$. On the other hand, Proposition~\ref{local4} applies with $K=\overline B_1$ and $U'=B_{3/2}$. Using $\|W_i\|_\infty\le\theta_i^4$ in \eqref{quant}, we conclude that
\[
 c_0^6\big(|B_1|-C H_i/\theta_i\big)
       \le\int_{B_1}|\D W_i|^2\dd x\le C H_i .
\]
Since $H_i/\theta_i\to0$, the left-hand side tends to $c_0^6|B_1|>0$ and the right-hand side to zero. This contradiction proves the upper test for both signs of $\varsigma$. The identity on balls of constancy was proved in Section~\ref{sec:tests}. This completes the proof under hypothesis \textup{(i)} of Theorem~\ref{weak}.\qed

\section{Harnack estimates, rigidity and sharpness}\label{sec:examples}
We combine the contact inequalities with the full tail estimate to prove
Corollary~\ref{har}. We then use horizontal projections to construct
examples that clarify the roles of the order and the regularity assumptions.

\subsection{Harnack estimates and the Liouville theorem}\label{sec:har}
\begin{proof}[Proof of Corollary~\ref{har}]
Under either hypothesis of Theorem~\ref{weak} we have a positive
continuous representative satisfying both noncharacteristic tests.
We can therefore apply \cite[Theorem~1.1, (1.4)--(1.5)]{Comp}
with shift $\tau$ and the normalized coefficient one. The upper estimate gives
\[
 \sup_{B_T(z)}u
 \le C\av{u^{d_0}}{B_{3T/2}(z)}^{1/d_0}
 \le C(4/3)^{Q/d_0}\av{u^{d_0}}{B_{2T}(z)}^{1/d_0}.
\]
For the other inequality apply Lemma~\ref{low} with $R=T$. On $B_{2T}(z)$
the weight in \eqref{fulltail}, including $T^\sigma$, is bounded below by
$2^{-Q-\sigma}T^{-Q}$. Continuity identifies the essential infimum
on $B_T(z)$ with the infimum, so that
\[
 \av{u^{d_0}}{B_{2T}(z)}\le C\big(\inf_{B_T(z)}u\big)^{d_0} .
\]
The two constants have the stated uniformity.

For the entire assertion take the continuous representative, put $c=\inf_{\HH}u$ and set $v=u-c$.
All increments and horizontal derivatives are preserved. Thus $v$ is a
nonnegative weak solution with shift $\tau+c$, belongs to the same regularity
class and satisfies \eqref{tail}. If $v$ has a zero, Lemma~\ref{low}
and continuity give $v\equiv0$. Otherwise the local estimate just proved gives
\[
           \sup_{B_T}v\le C^2\inf_{B_T}v
\]
for every $T>0$. As $T\to\infty$ the right side tends to zero. This proves
constancy. The same proof applies to nonnegative solutions when the source
extends to zero.
\end{proof}

\subsection{Horizontal projections}
Let $\pi_D$ project onto the first $D$ horizontal coordinates,
$1\le D\le2n$. Write $x=(t,w,\upsilon)\in\R^D\times\R^{2n-D}\times\R$,
so that $t=\pi_D x$ and $\upsilon$ is the central coordinate.
Set $u(x)=U(t)$. For $\xi\in C_c^\infty(\HH)$ define
\[
 \Xi(t)=\int_{\R^{2n-D}\times\R}\xi(t,w,\upsilon)\dd w\dd\upsilon .
\]
Right multiplication by $h=(z,v,b)$ sends $t$ to $t+z$ and acts on the remaining variables by translation and a central shear with Jacobian one. Scaling $v$ by $|z|$ and $b$ by $|z|^2$ gives
\begin{equation}\label{fiber}
 \begin{aligned}
 \int_{\R^{2n-D}\times\R}\rho(z,v,b)^{-Q-\sigma}\dd v\dd b
 &=c_{n,D,\sigma}|z|^{-D-\sigma},\qquad z\ne0,\\
 c_{n,D,\sigma}&=\int_{\R^{2n-D}\times\R}
 \frac{\dd v\dd b}{((1+|v|^2)^2+b^2)^{(Q+\sigma)/4}} .
 \end{aligned}
\end{equation}
The constant is finite and positive. More explicitly, for $\mu_0=(Q+\sigma)/4$, successive integration in $b$ and $v$ gives
\[
 c_{n,D,\sigma}
 =\frac{\sqrt\pi\,\Gamma(\mu_0-1/2)}{\Gamma(\mu_0)}
   \frac{\pi^{(2n-D)/2}\Gamma((D+\sigma)/2)}{\Gamma(2\mu_0-1)} .
\]
Suppose $O\subset\R^D$ is open, $U\in W^{s,m}_{\loc}(O)\cap W^{1,1}_{\loc}(O)$ and
$\int_{\R^D}|U(t)|^{d_0}/(1+|t|^{D+\sigma})\dd t<\infty$. To estimate the energy on a compact subset of $\pi_D^{-1}(O)$, keep the first endpoint in that subset and integrate the second over each full fiber above its projection. By \eqref{fiber} the result is bounded by the projected energy times a finite fiber volume. The fiber integral of $(1+\rho^{Q+\sigma})^{-1}$ is bounded for $|t|\le1$ and is at most $C|t|^{-D-\sigma}$ elsewhere. Thus \eqref{tail} holds, and the weak pairing is absolutely convergent for $\xi$ supported in $\pi_D^{-1}(O)$. Integrating the test difference first in the fiber of the base point gives $\Xi(t)-\Xi(t+z)$. Another application of \eqref{fiber} yields
\begin{equation}\label{reduction}
 \E(u,\xi)=\frac{\kappa c_{n,D,\sigma}}2
 \iint_{\R^D\times\R^D}
 \frac{J_m(U(t)-U(y))(\Xi(t)-\Xi(y))}{|t-y|^{D+\sigma}}\dd t\dd y .
\end{equation}
Moreover, $|\D u(x)|=|\nabla U(\pi_Dx)|$ almost everywhere. This establishes the lifting formula even when the integral before symmetrization fails to converge absolutely.

\subsection{A Lipschitz cusp below the critical order}
\begin{proof}[Proof of the last assertion of Theorem~\ref{weak}]
Suppose $\sigma<d_0$. For a bounded Lipschitz function $U$ on the line, define
\[
 \mathcal A U(t)=\kappa c_{n,1,\sigma}
 \int_{\R}J_m(U(t)-U(t+h))|h|^{-1-\sigma}\dd h .
\]
The integral converges absolutely. Suppose $U$ and $V$ have common bounds on their sup norms and Lipschitz constants. Let $\lambda=\min(1,d_0)$ and $e=\|U-V\|_\infty\le1$. If $e=0$, then $\mathcal A U=\mathcal A V$. For $0<e\le1$, set $\eta=e^{\lambda/d_0}$ and split the integral at $|h|=\eta$. This gives
\[
 \|\mathcal A U-\mathcal A V\|_\infty
 \le C(\eta^{d_0-\sigma}+\eta^{-\sigma}e^\lambda)
 \le C'e^{\lambda(d_0-\sigma)/d_0}.
\]
On the inner interval we estimate the two integrals separately. On its complement we use the $\lambda$-H\"older continuity of $J_m$ on bounded intervals. Taking $V$ to be a translate of $U$ gives a common modulus of continuity for the images.

Choose a smooth even function $1\le B\le2$ equal to $2$ on $[-1,1]$ and to $1$ off $[-2,2]$. Set $F_0=\mathcal A B(0)>0$, $\ell_0=(F_0/(\tau+2)^p)^{1/q}$, and
\[
 \mathcal K_r=\{g\in C[0,r]: \ell_0/2\le g\le2\ell_0\},\qquad
 U_g(t)=B(t)-\int_0^{\min(|t|,r)}g(\upsilon)\dd\upsilon .
\]
We have $\|U_g-B\|_\infty\le2\ell_0r$, and the Lipschitz constants of $U_g$ are bounded independently of $g$ and $r$. Thus $\mathcal A U_g(t)\to F_0$ uniformly for $g\in\mathcal K_r$, $0\le t\le r$, as $r\downarrow0$. For small $r$ we have $U_g\ge1/2$, and the map
\[
             g\longmapsto
     \left.\left(\frac{\mathcal A U_g}{(\tau+U_g)^p}\right)^{1/q}\right|_{[0,r]}
\]
takes the closed convex set $\mathcal K_r$ into itself. Indeed, the images converge uniformly to $\ell_0$ as $r\downarrow0$. For fixed small $r$, the powers are evaluated on compact subintervals of $(0,\infty)$. The preceding estimate gives continuity of the map and equicontinuity of its bounded image. The image is relatively compact, so Schauder's theorem gives a fixed point.

Let $U=U_g$ for this fixed point. By evenness, $|U'(t)|=g(|t|)$ for $0<|t|<r$. Local absolute continuity excludes a singular part in the first derivative. Since $\int_0^1 h^{d_0-\sigma-1}\dd h<\infty$, we can integrate and symmetrize the pointwise identity across the origin. By \eqref{reduction}, $u=U\circ\pi_1$ is a weak solution of \eqref{eq:weakM} in $B_r$. It is bounded, strictly positive and globally Lipschitz.

For $0<L<\ell_0/2$, the function $\phi(x)=2+L\pi_1 x$ supports $u$ from above at $o$. The local integral of $\phi$ vanishes by oddness. As $b\downarrow0$, absolute convergence, \eqref{fiber} and the fixed point identity at zero give
\[
 \I_b[\phi,u](o)\longrightarrow\mathcal A U(0)
           =(\tau+2)^p g(0)^q>(\tau+2)^p L^q .
\]
Thus the upper test fails with all the prescribed parameters fixed.
\end{proof}

\subsection{A continuous critical cusp}
\begin{proposition}\label{cusp}
Let $m=2$, $s=1/2$, $p=0$, $q=1$ and $M=1$. For each $\kappa>0$ there is a
bounded, strictly positive, continuous weak solution $u_\kappa$ in $B_1$
that fails an upper test with nonzero horizontal gradient at $o$.
With $c=c_{n,1,1}$ and $\beta=(2/\pi)\arctan(1/(\kappa\pi c))$,
the family can be chosen so that
\[
 \frac{\sup_{B_{1/2}}u_\kappa}{\inf_{B_{1/2}}u_\kappa}
 =\frac{1+\beta}{1+\beta-\cos(\pi\beta/2)(2+\sqrt3)^{-\beta}}
 \sim \frac{\pi^2 c}{2(1+\log(2+\sqrt3))}\,\kappa
 \quad(\kappa\to\infty).
\]
\end{proposition}
\begin{proof}
We have $0<\beta<1$ and
\begin{equation}\label{kappa}
               \theta=\pi\beta/2,\qquad \kappa\pi c\tan\theta=1 .
\end{equation}
We use the harmonic extension characterization of the half-Laplacian, as in \cite{CS}, and compute the normalization below. For $\operatorname{Im}\zeta>0$ define
\[
 D(\zeta)=\sqrt{1-\zeta^2},\quad W(\zeta)=\frac{\zeta}{1+D(\zeta)},\quad
 F(\zeta)=1+\beta-e^{-i\theta}W(\zeta)^\beta .
\]
Since $1-\zeta^2$ avoids the nonpositive real axis, we may choose the branch with $\operatorname{Re}D>0$. We have
\[
 |W|^2=\frac{|1-D|}{|1+D|}<1,\qquad
 \zeta=\frac{2W}{1+W^2},\qquad
 \operatorname{Im}\zeta=\frac{2(1-|W|^2)\operatorname{Im}W}{|1+W^2|^2}.
\]
Hence $0<\arg W<\pi$, which fixes the branch of $W^\beta$. The boundary values $U(t)=\operatorname{Re}F(t+i0)$ define a continuous function on the entire line, including the exterior of $(-1,1)$, with $\beta\le U\le2+\beta$. For $|t|<1$ they give
\[
 U(t)=1+\beta-\cos\theta\,w(|t|)^\beta,\qquad
 w(r)=r/(1+\sqrt{1-r^2}).
\]
The phase of $e^{-i\theta}W^\beta$ is $\theta$ for $-1<t<0$ and $-\theta$ for $0<t<1$. The derivative of $w(|t|)$ also changes sign at zero. Thus for $H(t,y)=\operatorname{Re}F(t+iy)$ the Cauchy--Riemann equations give the same sign on both sides,
\begin{equation}\label{normal}
 -H_y(t,0)=\operatorname{Im}F'(t+i0)=\tan\theta\,|U'(t)|,\qquad 0<|t|<1 .
\end{equation}

On every $[-r,r]\Subset(-1,1)$ the function $U$ is absolutely continuous and $|U'(t)|\le C_r|t|^{\beta-1}$. To check the half-order energy, write $w(t)^\beta=t^\beta(w(t)/t)^\beta$ on $[0,r]$. The second factor extends smoothly and stays positive. The contribution of the power on the positive half-interval reduces to
\[
 \int_0^r\int_0^t\frac{|t^\beta-z^\beta|^2}{(t-z)^2}\dd z\dd t
 =\int_0^r t^{2\beta-1}\dd t
        \int_0^1\frac{(1-v^\beta)^2}{(1-v)^2}\dd v<\infty .
\]
The same estimate holds on the negative half-interval. For opposite signs the denominator is larger, and multiplication by the smooth factor adds only a finite contribution.

We verify the weak identity across the cusp. The bounded harmonic function $H$ is the Poisson extension of $U$. Indeed, map the upper half-plane to the disk and use bounded convergence in the Poisson formula, disregarding the single boundary point corresponding to infinity. For $\Xi\in C_c^\infty(-1,1)$, symmetrization gives
\[
 \int_\R\frac{U(t)-H(t,y)}{y}\Xi(t)\dd t
   =\frac1{2\pi}\iint_{\R^2}
   \frac{(U(t)-U(z))(\Xi(t)-\Xi(z))}{(t-z)^2+y^2}\dd t\dd z .
\]
As $y\downarrow0$, the right-hand side tends to the same integral with
$y=0$ by the local energy bound, the Cauchy--Schwarz inequality and
boundedness at infinity. For the left-hand side we use
\[
 W'(\zeta)=\frac{1}{D(\zeta)(1+D(\zeta))},\qquad
 F'(\zeta)=-\frac{\beta e^{-i\theta}W(\zeta)^\beta}{\zeta D(\zeta)} .
\]
For $t\in\supp\Xi$ and small $y>0$, $|D|$ is bounded away from zero
on the segment from $t$ to $t+iy$ and $|W(\zeta)|\le|\zeta|$.
Since $\beta-1<0$, for $t\ne0$ this gives
\[
 \left|\frac{U(t)-H(t,y)}y\right|
 \le \frac C y\int_0^y|t+i\upsilon|^{\beta-1}\dd\upsilon
 \le C |t|^{\beta-1}.
\]
By \eqref{normal} and dominated convergence, the quotient converges to
$\tan\theta\,|U'|$ in $L^1(\supp\Xi)$ as $y\downarrow0$. Thus the
distributional flux has no atom at zero. Multiplying the limiting
identity by $\kappa\pi c$ and using \eqref{kappa} and \eqref{reduction}
gives $\E(u,\xi)=\int|\D u|\xi$ in $B_1$ for $u=u_\kappa=U\circ\pi_1$.

For any $L>0$ the function $1+\beta+L\pi_1 x$ supports $u$ from above at $o$ on a small ball since $U(0)-U(t)\ge 2^{-\beta}\cos\theta\,|t|^\beta$. The local odd part vanishes. On the dilation by $b$ of $\{1<\rho(h)<2,\ |\pi_1 h|>1/2\}$ the true increment is at least $c_\beta b^\beta$. The remaining nearby increments are nonnegative, and the far negative part is bounded. For each fixed $\kappa>0$, the patched value is bounded below by $c_\beta'\kappa b^{\beta-1}-C\to+\infty$ as $b\downarrow0$. Hence the upper test fails.

To compute the ratio, note that $\pi_1(B_{1/2})=(-1/2,1/2)$ and
$U$ is even and strictly decreasing on $[0,1/2]$. Its infimum on the
open interval is the boundary value $U(1/2)$. Substituting
$w(1/2)=(2+\sqrt3)^{-1}$ gives the exact formula in the statement.
As $\kappa\to\infty$, we have $\beta\sim 2/(\kappa\pi^2 c)$ and
\[
 U(1/2)=\beta[1+\log(2+\sqrt3)]+O(\beta^2).
\]
Since $U(0)=1+\beta$, the stated asymptotic follows.
Thus no Harnack constant independent of $\kappa$ is possible for this
class of continuous weak solutions.
\end{proof}

For each finite $j\ge1$, the family above satisfies
$\D u_\kappa\in L^j_{\loc}(B_1)$ precisely when $j(1-\beta)<1$,
since $|U'(t)|\asymp |t|^{\beta-1}$ near zero. The examples can also attain any prescribed local H\"older exponent below one. They fail to be locally Lipschitz at the cusp. By symmetry the horizontal gradient has mean zero on balls centered at
$o$, whereas the average of its norm on $B_r$ is of order $r^{\beta-1}$
as $r\downarrow0$. Thus the gradient fails to have vanishing mean oscillation.

\subsection{Singular entire weak solutions}
\begin{proposition}\label{power}
Assume $M=1$ and $d_0\le\sigma<D=2n$. For
\[
 0<b<\min\{(D-\sigma)/m,D-1\},\qquad
 \tau=p=0,\qquad q=(bd_0+\sigma)/(1+b),
\]
the function $u(x)=A|\pi_D x|^{-b}$ is a positive entire weak solution for suitable $A,\kappa>0$. If $\sigma>d_0$ one can prescribe any $\kappa>0$. The values on the central axis may be assigned arbitrarily in $(0,\infty)$. These solutions are essentially unbounded near that axis.
\end{proposition}
\begin{proof}
For related computations on radial powers, see Brasco, Mosconi and
Squassina \cite[Appendix~A]{BMS} and Del Pezzo and Quaas
\cite{DQ}.
Here we work in the finite-energy range $bm+\sigma<D$ and keep track of
the truncation to verify the weak equation across the singular axis.
Set $V(t)=|t|^{-b}$ for $t\in\R^D\setminus\{0\}$ and assign any
positive value to $V(0)$. For $t\ne0$ and $\eta>0$ define
\[
 L_\eta V(t)=\int_{|t-y|>\eta}\frac{J_m(V(t)-V(y))}{|t-y|^{D+\sigma}}\dd y,\qquad
 C^{\mathrm E}_{D,b}=\lim_{\eta\downarrow0}L_\eta V(e)
\]
for a unit vector $e$. This Euclidean constant does not include
$\kappa$ or the fiber factor $c_{n,D,\sigma}$. The singularity at $y=0$ is integrable because $bd_0<D$, and the integral converges at infinity. At $e$ we apply the Euclidean version of the nonzero-slope estimate in Lemma~\ref{pvlemma}. In the region $|y|>1$ use the inversion $y=z/|z|^2$. Since $|e-y|=|e-z|/|z|$ and the absolute Jacobian is $|z|^{-2D}$, we obtain
\begin{equation}\label{inversion}
 C^{\mathrm E}_{D,b}=\int_{|z|<1}
   \frac{(1-|z|^b)^{d_0}(|z|^{\sigma-D}-|z|^{-bd_0})}
        {|e-z|^{D+\sigma}}\dd z>0 .
\end{equation}
To justify a common cutoff, note that inversion retains $|e-z|>\eta|z|$, whereas the interior integral retains $|e-z|>\eta$. The difference lies in the shell $\eta/(1+\eta)<|e-z|\le\eta$, whose volume is $O(\eta^{D+1})$. The unpaired numerator there is $O(\eta^{d_0})$, giving an error of order $\eta^{m-\sigma}$. The combined numerator in \eqref{inversion} is $O(|e-z|^m)$ near $e$ and strictly positive in the punctured unit ball because $bd_0<D-\sigma$.

For $t\ne0$, scaling and rotation give
\[
 L_\eta V(t)=|t|^{-bd_0-\sigma}L_{\eta/|t|}V(e),\qquad
 \sup_{\lambda>0}|L_\lambda V(e)|<\infty .
\]
Convergence of $L_\lambda V(e)$ as $\lambda\downarrow0$ and absolute integrability away from $e$ give the uniform bound. Thus $|L_\eta V(t)|\le C|t|^{-bd_0-\sigma}$, locally integrable since $bd_0+\sigma<D$.

For the local energy take $|t|\le |y|$ by symmetry. Use $|V(t)-V(y)|\le C|t|^{-b-1}|t-y|$ if $|t-y|\le |t|/2$ and otherwise $|V(t)-V(y)|\le |t|^{-b}$. The integral in $y$ is bounded by $C|t|^{-bm-\sigma}$, integrable since $bm+\sigma<D$. Also $b+1<D$, so the inner boundary term in first-order integration by parts is $O(r^{D-1-b})$ and tends to zero as $r\downarrow0$. This proves both Sobolev conditions. The tail bound is immediate. For $\Xi\in C_c^\infty(\R^D)$ let $\eta\downarrow0$ in
\[
 \int\Xi L_\eta V
 =\frac12\iint_{|t-y|>\eta}
       \frac{J_m(V(t)-V(y))(\Xi(t)-\Xi(y))}{|t-y|^{D+\sigma}}\dd t\dd y .
\]
For $t\ne0$, $L_\eta V(t)\to C^{\mathrm E}_{D,b}|t|^{-bd_0-\sigma}$
as $\eta\downarrow0$. The integrable majorant on the left and the
energy and tail bounds on the right justify the limit.
No atom occurs at zero.

Lift $AV$ by \eqref{reduction}. Values on the central axis do not affect
the identity. The two sides of \eqref{eq:weakM} are represented by
$\kappa c_{n,D,\sigma} C^{\mathrm E}_{D,b} A^{d_0}|\pi_D x|^{-bd_0-\sigma}$
and $(bA)^q|\pi_D x|^{-q(1+b)}$. The powers agree, so we need
\begin{equation}\label{match}
               \kappa c_{n,D,\sigma} C^{\mathrm E}_{D,b} A^{d_0}=b^q A^q .
\end{equation}
For $\sigma>d_0$ we have $q>d_0$, so \eqref{match} determines a unique positive $A$ for each $\kappa$. For $\sigma=d_0$, $q=d_0$ and one must choose $\kappa=b^{d_0}/(c_{n,D,\sigma}C^{\mathrm E}_{D,b})$, with arbitrary $A>0$.
\end{proof}

Examples with $p>0$ follow by taking $0<q<(bd_0+\sigma)/(1+b)$ and $p=(bd_0+\sigma-q(1+b))/b$, with $A=1$ and $\kappa=b^q/(c_{n,D,\sigma}C^{\mathrm E}_{D,b})$. For $p=0$ on $\mathbb H^1$ with $m=2$, two choices $(s,b,q)$ are $(1/2,1/4,1)$ and $(3/4,1/8,13/9)$. In both examples $u^{d_0}$ is locally integrable but $u$ is essentially unbounded on every ball meeting the axis. These examples violate the upper bound in \eqref{harnack} and the Liouville conclusion of Corollary~\ref{har}.

\section{Approximation and gradient loss at low orders}\label{sec:low-order}
For $\sigma<d_0$ we prove Theorem~\ref{th:closure} independently of
the classification. Lower tests give relative closedness. For the converse
we refine the mesh at each step. At fixed truncation height the gradients
of the iterates converge strongly in $L^2_{\loc}$. Removing the truncation gives
the defect in \eqref{eq:loss}.

\subsection{Horizontal curves and first-order expansion}\label{sec:paths}
Let $\dc$ be the Carnot--Carath\'eodory distance obtained by minimizing horizontal length. For an absolutely continuous horizontal curve $(z,t)$ we have $\dot t=2\langle\mathcal Jz,\dot z\rangle$ and the length is $\int|\dot z|$. In particular
\begin{equation}\label{eq:cc-low}
 |\pi(x^{-1}y)|\le d(x,y)\le\dc(x,y)\le3d(x,y).
\end{equation}
Approximating $\dot z$ in $L^1$ by step functions and applying the triangle inequality to the corresponding polygons gives $d\le\dc$. The polygon in Section~\ref{sec:tests} gives $\dc\le3d$. A minimizing sequence at constant speeds on $[0,1]$ has bounded controls. Up to a subsequence, $(z_j,t_j)\to(z,t)$ uniformly and $\dot z_j\rightharpoonup^*\dot z$ in $L^\infty$. Thus $\int_0^\upsilon\langle\mathcal J z_j,\dot z_j\rangle\to\int_0^\upsilon\langle\mathcal J z,\dot z\rangle$ for each $\upsilon$, so the limit is horizontal. Lower semicontinuity of $\int|\dot z|$ gives a minimizer. Replacing a subarc by a shorter curve would contradict minimality.

The expansion \eqref{eq:tangent-low} is the scalar case of Pansu's differentiability theorem \cite{Pan}. We give a direct proof since we also need the estimate along every horizontal curve.

\begin{lemma}\label{lem:path-low}
Suppose $w$ is locally $d$-Lipschitz on an open set and $|\D w|\le g$ almost everywhere there, with $g$ continuous. On every horizontal curve $\zeta:[0,l]\to\HH$ parametrized by arc length and contained in the open set,
\begin{equation}\label{eq:path-low}
 |w(\zeta(l))-w(\zeta(0))|\le\int_0^l g(\zeta(t))\dd t .
\end{equation}
At almost every $x$, writing $P=\D w(x)$, we have
\begin{equation}\label{eq:tangent-low}
 w_r(h):=\frac{w(x\delta_r h)-w(x)}{r}
              \ \longrightarrow\ P\cdot\pi h
       \quad\text{locally uniformly in }h\quad (r\downarrow0).
\end{equation}
\end{lemma}
\begin{proof}
On a neighborhood of the curve use a smooth nonnegative approximate identity $\eta_\epsilon$ of mass one and set
\[
 w_\epsilon(x)=\int\eta_\epsilon(y)w(y^{-1}x)\dd y .
\]
Left invariance gives $|\D w_\epsilon|\le\eta_\epsilon*g$. Integrate along $\zeta$ and use uniform convergence of both convolutions on its image. This gives \eqref{eq:path-low} for every such curve.

At a Lebesgue point $x$ of $\D w$, $\D w_r=(\D w)(x\delta_r\cdot)\to P$ in $L^1$ on fixed balls. As $w_r(o)=0$ and the local Lipschitz bounds are uniform, the family is locally precompact. Each limit $W$ is locally Lipschitz and satisfies $\D(W-P\cdot\pi)=0$ in distributions. Applying \eqref{eq:path-low} with $g=0$ and using $W(o)=0$ gives $W=P\cdot\pi$, proving \eqref{eq:tangent-low}.
\end{proof}

\subsection{The absolutely convergent integral}
We now restore $M$ in \eqref{eq:weakM} and write $c=\inf u$, $a=\tau+c$.
\begin{lemma}\label{lem:continuous-low}
For $u\in X$, the integral defining $\PP u$ converges absolutely at every point and defines a continuous function. If $0<u_j\le V\in X$, $u_j\to u\in X$ locally uniformly and the $u_j$ have common local Lipschitz bounds, then $\PP u_j\to\PP u$ locally uniformly.
Moreover, $u$ is a weak solution of \eqref{eq:weakM} if and only if the equality holds almost everywhere. It is a weak supersolution if and only if $\PP u\ge M(\tau+u)^p|\D u|^q$ almost everywhere.
\end{lemma}
\begin{proof}
For $x$ in a compact set, $r<1$ and a Lipschitz bound $L$ on its closed unit neighborhood, the integral of the absolute value over $B_r(x)$ is at most
\begin{equation}\label{eq:small-low}
 C L^{d_0}\int_0^r t^{d_0-\sigma-1}\dd t
 =\frac{C L^{d_0}}{d_0-\sigma}r^{d_0-\sigma}.
\end{equation}
For $\rho(y)>R$ with $R$ large, $d(x,y)\ge\rho(y)/2$. Thus the outer
integral is bounded uniformly in $x$ by a constant times the tail of
$(1+|u(y)|^{d_0})/(1+\rho(y)^{Q+\sigma})$. For fixed $r,R$, the integral
between the cutoffs is continuous in $x$ by dominated convergence,
since spheres have measure zero. Letting $r\downarrow0$ and $R\to\infty$
gives continuity of $\PP u$. For the sequence, the same bounds hold
uniformly in $j$ with $V$ in the tail estimate. Between the cutoffs
the integrands converge uniformly as $j\to\infty$ by uniform continuity
of $J_m$ on bounded intervals. Letting $r\downarrow0$ and $R\to\infty$
again gives the claimed locally uniform convergence.

Local Lipschitz continuity gives local horizontal Sobolev regularity and finite local $W^{s,m}$ energy since $m>\sigma$. Estimate \eqref{eq:small-low} and the tail bound justify Fubini's theorem for each term after expanding the test difference in \eqref{weakform}. Oddness gives
\[
 \E(u,\xi)=\int_{\HH} \xi(x)\PP u(x)\dd x .
\]
The right-hand side of \eqref{eq:weakM} is locally bounded almost everywhere, so testing yields the asserted equivalences.
\end{proof}

In particular, $\PP u\ge0$ everywhere for a weak supersolution. At an attained minimum the integrand is nonpositive and, unless $u$ is constant, strictly negative on an open set. Thus $v=u-c>0$ for a nonconstant weak supersolution. These observations hold with any positive continuous coefficient in place of $M(\tau+u)^p$.

\subsection{All lower contacts and relative closedness}

\begin{proposition}\label{pr:lower-low}
For $u\in X$, membership in $\SupSol$ is equivalent to
\begin{equation}\label{eq:all-lower}
 \I_r[\phi,u](x)\ge M(\tau+u(x))^p|\D\phi(x)|^q
\end{equation}
at every smooth lower contact as in Section~\ref{sec:tests}, now including $\D\phi(x)=0$. The set $\SupSol$ is relatively closed in $X$ under locally uniform convergence.
\end{proposition}
\begin{proof}
For a weak supersolution the function
\begin{equation}\label{eq:speed-low}
 g_u=\left(\frac{\PP u}{M(\tau+u)^p}\right)^{1/q}
\end{equation}
is nonnegative and continuous, and $|\D u|\le g_u$ almost everywhere. Apply \eqref{eq:path-low} along the two orientations of a horizontal line at a contact. Every smooth lower or upper support satisfies $|\D\phi(x)|\le g_u(x)$. At a lower support monotonicity gives $\I_r[\phi,u](x)\ge\PP u(x)$, proving \eqref{eq:all-lower}.

Conversely, at any lower support let the patch radius decrease to zero. Estimate \eqref{eq:small-low} applies to both functions, so
\begin{equation}\label{eq:point-lower}
 \PP u(x)\ge M(\tau+u(x))^p|\D\phi(x)|^q .
\end{equation}
At a point where Lemma~\ref{lem:path-low} gives \eqref{eq:tangent-low} for $u$, minimize
\[
 u_r(h)-P\cdot\pi h+\rho(h)^4
 \qquad(h\in\overline B_1).
\]
Every minimizer $h_r$ tends to $o$, the unique minimizer of the uniform limit, and hence is interior for small $r$. The affine horizontal function minus $\rho^4$, plus the minimum value, gives a smooth lower support for $u_r$. In the original coordinates the corresponding support at $x\delta_r h_r$ has horizontal gradient $P-\D(\rho^4)(h_r)$. Apply \eqref{eq:point-lower} there and use continuity of $\PP u$ to pass to the limit. This gives $\PP u\ge M(\tau+u)^p|\D u|^q$ almost everywhere, including points with $P=0$. Lemma~\ref{lem:continuous-low} now gives $u\in\SupSol$.

Finally suppose $u_j\in\SupSol$ and $u_j\to u\in X$ locally uniformly. At a lower contact $x$, put $\phi_\epsilon(y)=\phi(y)-\epsilon d(x,y)^4$. On the closed contact ball, minimizers $x_j$ of $u_j-\phi_\epsilon$ tend to $x$ and the minima tend to zero. Add the minima to $\phi_\epsilon$ and test at $x_j$ with any fixed smaller patch radius $b$. In the variables $y=x_j h$, the local integrands have a common integrable bound $C\rho(h)^{d_0-Q-\sigma}$ on $B_b$. On its complement the positive parts are bounded by $C\rho(h)^{-Q-\sigma}$ since $u_j\ge0$ and $u_j(x_j)$ stays bounded. Subtracting the exterior integrands from this common integrable
upper bound, we may apply Fatou's lemma. Together with dominated
convergence on the inner ball, this gives
\[
 \limsup_{j\to\infty}\I_b[\phi_\epsilon+\min(u_j-\phi_\epsilon),u_j](x_j)
              \le \I_b[\phi_\epsilon,u](x).
\]
The right-hand sides of the test inequalities converge to $M(\tau+u(x))^p|\D\phi(x)|^q$ as $j\to\infty$. Let $\epsilon\downarrow0$ and then $b$ increase to the original radius. This proves \eqref{eq:all-lower}. In this direction neither a common tail majorant nor common local gradient bounds have been imposed.
\end{proof}

\subsection{Creating a strict inequality at a fixed height}
Following the first-order construction in \cite[Section~4]{DM}, we
prescribe the gradient magnitude cell by cell. To accommodate its
dependence on the current iterate we first make the inequality strict.

Fix a nonconstant weak supersolution $u\in\SupSol\cap X_c$. Then $v=u-c\in X_0$. We work with $w$ in the shifted variable, so $a+w=\tau+(c+w)$. For $w\in X$ set
\begin{equation}\label{eq:G-low}
 G_w=\left(\frac{(\PP w)_+}{M(a+w)^p}\right)^{2/q}.
\end{equation}
For the iteration, we require $w$ to satisfy the following condition.
For each compact set $K$, there exists $\delta_K>0$ such that
\begin{equation}\label{eq:margin-low}
 |\D w|^2\le G_w-\delta_K\qquad\text{almost everywhere on }K .
\end{equation}
Applied on compact neighborhoods this implies $G_w>0$ and hence $\PP w>0$ everywhere by continuity. Thus $c+w$ is a weak supersolution of \eqref{eq:weakM}, with strict inequality almost everywhere by \eqref{eq:margin-low}.

\begin{lemma}\label{lem:cap-low}
For $0<L<\sup v$, the function $w_0=\min(v,L)$ is in $X_0$ and satisfies \eqref{eq:margin-low}.
\end{lemma}
\begin{proof}
Choose $\theta>0$ and a closed ball $B$ of positive measure on which $v\ge L+\theta$. At $x\in K$ with $v(x)\le L$, monotonicity and the cap give
\[
 \PP w_0(x)-\PP v(x)\ge
 \kappa\int_B\frac{J_m(v(x)-L)-J_m(v(x)-v(y))}
                       {d(x,y)^{Q+\sigma}}\dd y\ge a_K>0 .
\]
Indeed $s\mapsto J_m(s-L)-J_m(s-L-\theta)$ has a positive minimum on $[0,L]$, and the denominator is bounded above on $K\times B$. On $\{v<L\}$ the two source coefficients coincide. On $K$ they are bounded above and away from zero, and $\PP v$ is bounded and nonnegative. In fact, with $\nu=2/q$, we have on $K\cap\{v<L\}$
\[
 G_{w_0}-G_v\ge
 \frac{\min_{0\le t\le\max_K\PP v}((t+a_K)^\nu-t^\nu)}
      {(\max_K M(a+v)^p)^\nu}>0 .
\]
This bound is for fixed $K$ and $L$. Use $|\D w_0|^2=|\D v|^2\le G_v$ almost everywhere there.

On $\{v\ge L\}$ we have $w_0=L$. Since $\inf v=0$, there is a ball on which $v<L/2$. Integration on this ball alone gives $\PP w_0\ge b_K>0$ on $K\cap\{v\ge L\}$. At every point of the plateau where \eqref{eq:tangent-low} holds the linear term is zero, since $w_0$ has a maximum there. This covers the level set $\{v=L\}$ even if it has positive measure. Together these bounds prove \eqref{eq:margin-low}.
\end{proof}

\subsection{Partitions and symmetry}

Exhaust $\HH$ by $K_j\subset K_{j+1}^\circ$, partitioned into finitely many closed cells with disjoint interiors and null boundaries. Without symmetry take $K_j=[-j,j]^{2n+1}$, a cubical grid of mesh $\delta$, and $\cG=\{\mathrm{id}\}$. For $u=U(|z|,|t|)$ let $\cG$ be generated by unitary rotations and $(z,t)\mapsto(\bar z,-t)$. These automorphisms preserve horizontal lengths, the Kor\'anyi distance and measure, and their orbits are the fibers of $(|z|,|t|)$. Take
\[
 K_j=\{(z,t): |z|\le j,\ |t|\le j\},\qquad
 D=\{(z,t): (|z|,|t|)\in I\times J\}
\]
for a square grid $I\times J$ on $[0,j]^2$. The boundaries are contained in finitely many level sets of $|z|$ or $t$. For unitary invariance alone one may instead use $(|z|,t)$ and the rectangle $[0,j]\times[-j,j]$.

For fixed $j$ the quantity
\begin{equation}\label{eq:diam-low}
 l_\delta=\max_D\ \sup_{x,y\in D}\ \min_{g\in\cG}\dc(x,gy)
\end{equation}
tends to zero with the mesh size. This follows from uniform continuity on compact sets in the cubical case. In the symmetric case match the signs of the central coordinates and align the two horizontal vectors. Their skew product is then zero, and \eqref{eq:cc-low} gives $l_\delta\le3(\delta^4+\delta^2)^{1/4}$. The orbits themselves may have large diameter.

\subsection{Replacing the function inside a cell}\label{sec:cell-low}

We use $\dc$ in \eqref{eq:cone-low} for its eikonal property \cite[Section~3]{MSC}. See also \cite{EGV} for Hamilton--Jacobi equations on Carnot groups. We verify the slope identity directly.

Let $w=w_{j-1}\in X_0$ be bounded and invariant under the chosen group, and suppose \eqref{eq:margin-low} holds. Then $G_w$ is invariant as well. Choose $0<\upsilon_j\le4^{-j}$ with
\[
 |\D w|^2\le G_w-4\upsilon_j\quad\text{almost everywhere on }K_{j+1}.
\]
Write $\upsilon=\upsilon_j$. For each cell of $K_j$ let $N_D=\{x:\dc(x,D)<2l_\delta\}$. For sufficiently small $\delta$, all these neighborhoods lie in $K_{j+1}$ and
\begin{equation}\label{eq:osc-low}
 \osc_{N_D}G_w\le\upsilon/4,\qquad
 \lambda_D=(\min_D G_w-2\upsilon)^{1/2}>0.
\end{equation}
In fact any two points of $N_D$ can be brought within $5l_\delta$ of one another by a group element. Use invariance, \eqref{eq:diam-low} and uniform continuity on $K_{j+1}$. The positivity follows by continuity from the almost everywhere bound on a neighborhood of $K_j$.

For $x,y\in D$ choose a minimizing $g$ in \eqref{eq:diam-low} for this pair. The shortest curve from $x$ to $gy$ stays in $N_D$, where $|\D w|^2\le G_w-4\upsilon\le\lambda_D^2$ almost everywhere by \eqref{eq:osc-low}. By \eqref{eq:path-low},
\begin{equation}\label{eq:bound-cell}
 |w(x)-w(y)|\le\lambda_D\dc(x,gy)\le\lambda_D\dc(x,y).
\end{equation}
Define
\begin{equation}\label{eq:cone-low}
 w'(x)=\max_{y\in\partial D}\{w(y)-\lambda_D\dc(x,y)\}
       \quad (x\in D),\qquad
 w'=w\quad\text{off }K_j .
\end{equation}
By \eqref{eq:bound-cell}, $w'\le w$ with equality on the cell boundaries. The definition is consistent on overlaps and preserves the symmetry. For each $x\in D$ a boundary point can be moved within $l_\delta$ of $x$ while staying on $\partial D$. Using this point in \eqref{eq:cone-low} gives
\begin{equation}\label{eq:size-cell}
 0\le w(x)-w'(x)\le2\lambda_D l_\delta .
\end{equation}

On each cell $w'$ is $\lambda_D$-Lipschitz for $\dc$ as a maximum of functions with that bound. The local Lipschitz bounds across cells are uniform as $\delta\downarrow0$ with $j,w$ fixed. For points in different cell interiors, follow a shortest curve. Use the cell bounds up to its first exit from the initial cell and after its last entry into the final cell. At the two intervening boundary points $w'=w$, so the middle difference is controlled directly by the original Lipschitz bound for $w$. If either endpoint lies outside the interiors, the corresponding end piece has length zero. All these curves for endpoints in a given compact set stay in a common larger compact set. The bounds $\lambda_D\le(\max_{K_j}G_w)^{1/2}$ and \eqref{eq:cc-low} complete the estimate, regardless of the number of cells crossed.
These bounds may still depend on $w_{j-1}$. Summing the second bound
in \eqref{eq:choose-low} will give uniformity in $j$ on compact sets.

At almost every interior point of $D$ we have
\begin{equation}\label{eq:eik-low}
 |\D w'|=\lambda_D .
\end{equation}
Indeed fix such a point $x$ where \eqref{eq:tangent-low} holds and choose an optimizing $y\in\partial D$. Along a shortest unit speed curve $\zeta$ from $x$ to $y$, the same boundary point gives $w'(\zeta(t))\ge w'(x)+\lambda_D t$ for small $t>0$. The opposite bound follows from the cell Lipschitz estimate. The elements $h_t=\delta_{1/t}(x^{-1}\zeta(t))$ have $\rho(h_t)\le1$. Hence
\[
 \lambda_D=\D w'(x)\cdot\pi h_t+o(1)\le|\D w'(x)|+o(1)\qquad(t\downarrow0).
\]
Horizontal lines give the reverse inequality. This argument does not require a derivative of the minimizing curve at its initial point.

\subsection{Strong convergence for a fixed cap}

\begin{proposition}\label{pr:inner-low}
Fix a nonconstant $u\in\SupSol\cap X_c$, set $v=u-c$ and $a=\tau+c$,
and let $w_0=\min\{v,L\}$ with $0<L<\sup v$. Given $0<\eta<1$ and
an integer $i\ge1$, there exists $w_\infty\in X_0$ with the chosen
symmetry such that $c+w_\infty$ is a weak solution of \eqref{eq:weakM}
in $X_c$ and
\begin{equation}\label{eq:inner-low}
 (1-\eta)w_0\le w_\infty\le w_0,\qquad
 \|G_{w_\infty}-G_{w_0}\|_{L^\infty(K_i)}\le\eta .
\end{equation}
Moreover, $G_{w_\infty}\ge\tfrac78G_{w_0}>0$ and hence $\PP w_\infty>0$ throughout $\HH$.
\end{proposition}
\begin{proof}
\emph{Choice of the mesh.} Keep $L$, $i$ and $\eta$ fixed. At step $j$,
hold $w=w_{j-1}$ fixed and let the mesh size $\delta\downarrow0$.
By \eqref{eq:size-cell}, $w'\to w$ uniformly. For a sufficiently fine mesh $w'>0$ since $w$ has a positive minimum on $K_j$. The local Lipschitz bounds just proved and distributional convergence imply $\D w'\rightharpoonup\D w$ locally in $L^2$. Since $w'\le w\le w_0$, Lemma~\ref{lem:continuous-low} yields locally uniform convergence of $\PP w'$ and of $G_{w'}$. Thus we can choose a single mesh and set $w_j=w'$ so that
\begin{equation}\label{eq:choose-low}
 \begin{aligned}
 0\le w-w_j&\le\eta\,2^{-j}w &&\text{on }\HH,\\
 \|G_{w_j}-G_w\|_{L^\infty(K_{\max(i,j)})}
       &\le\min\{\upsilon_j/4,\eta\,2^{-j}\},\\
 \left|\int_{K_k}\D w\cdot(\D w_j-\D w)\dd x\right|
       &\le4^{-j} &&(1\le k\le j).
 \end{aligned}
\end{equation}
Using $K_{\max(i,j)}$ controls the change in $G$ both on
the target set $K_i$ and on the current set $K_j$. The third condition involves only finitely
many fixed $L^2$ tests $\mathbf1_{K_k}\D w$. In each cell interior, \eqref{eq:osc-low} and \eqref{eq:eik-low} now give almost everywhere
\begin{equation}\label{eq:next-gap}
 \tfrac74\upsilon_j\le
 G_{w_j}-|\D w_j|^2
 =(G_{w_j}-G_w)+(G_w-\min_D G_w)+2\upsilon_j
 \le3\upsilon_j .
\end{equation}
For $x\notin K_j$, $w_j(x)=w(x)$ and $w_j\le w$ globally, so $\PP w_j(x)\ge\PP w(x)$ with unchanged source coefficient. Thus \eqref{eq:margin-low} persists outside $K_j$ and follows inside from \eqref{eq:next-gap}, since the cell boundaries are null.

\emph{Positivity of the limiting speed.} Set $S_j=|\D w_j|^2$ and $G_j=G_{w_j}$. By \eqref{eq:osc-low},
\eqref{eq:eik-low} and the choice of $\upsilon_j$ in Section~\ref{sec:cell-low},
we have almost everywhere in each cell $D$ of $K_j$
\[
 S_j-S_{j-1}=\min_D G_{j-1}-2\upsilon_j-S_{j-1}
 \ge (4-2-\tfrac14)\upsilon_j=\tfrac74\upsilon_j .
\]
Off $K_j$, $S_j=S_{j-1}$ almost everywhere and $G_j\ge G_{j-1}$.
On $K_j$, \eqref{eq:choose-low} gives $G_j-G_{j-1}\ge-\upsilon_j/4$.
Thus $S_j+7G_j$ is nondecreasing almost everywhere, and
$8G_j\ge S_j+7G_j\ge S_0+7G_0$ almost everywhere.

By \eqref{eq:choose-low}, $\sum_{j\ge1}\|w_j-w_{j-1}\|_\infty\le L\eta$.
Thus the iterates converge uniformly on $\HH$, with
\[
 w_\infty:=\lim_{j\to\infty}w_j,\qquad
 \|w_j-w_\infty\|_\infty\le L\eta\sum_{k>j}2^{-k}=L\eta\,2^{-j}.
\]
Moreover, $w_\infty\ge w_0\prod_{j\ge1}(1-\eta2^{-j})\ge(1-\eta)w_0$.
Given a compact set, choose $K_k$ containing all minimizing horizontal
curves between its points. By \eqref{eq:choose-low}, the changes of
$G_{w_j}$ on $K_k$ are summable from step $k$ onwards. The earlier terms
are finite in number. Applying \eqref{eq:path-low} with
$g=\sqrt{G_{w_j}}$ and using \eqref{eq:cc-low} now gives local Lipschitz
bounds uniform in $j$. Thus $w_\infty\in X_0$ and, since $w_j\le w_0$, Lemma~\ref{lem:continuous-low} gives
\[
 \PP w_j\longrightarrow\PP w_\infty\ge0,\qquad
 G_{w_j}\longrightarrow G_{w_\infty}
 \quad\text{locally uniformly as }j\to\infty.
\]
Summing the second bound from $j=1$ on $K_i$ proves the second assertion of \eqref{eq:inner-low}.
Passing to the limit in $8G_j\ge7G_0$ and using continuity, we obtain
$G_{w_\infty}\ge\tfrac78G_0>0$ everywhere by Lemma~\ref{lem:cap-low}
and \eqref{eq:G-low}--\eqref{eq:margin-low}.

\emph{Strong convergence of the gradients.} For $j>k$, $K_k\subseteq K_{j-1}$, so \eqref{eq:next-gap} gives $S_{j-1}\ge G_{j-1}-3\upsilon_{j-1}$ there, while $S_j\le G_j$. The polarization identity and the last bound in \eqref{eq:choose-low} give
\begin{align*}
 \|\D w_j-\D w_{j-1}\|_{L^2(K_k)}^2
 &\le\int_{K_k}(G_{w_j}-G_{w_{j-1}}+3\upsilon_{j-1})\dd x+2\cdot4^{-j}\\
 &\le |K_k|(4^{-j}+3\cdot4^{1-j})+2\cdot4^{-j}.
\end{align*}
Taking square roots and summing from step $j+1$ onwards shows that the
horizontal gradients are Cauchy in $L^2(K_k)$. Uniform convergence of the
functions identifies the distributional limit of their gradients as
$\D w_\infty$. In particular,
\[
 \|\D w_j-\D w_\infty\|_{L^2(K_k)}
 \le(13|K_k|+2)^{1/2}2^{-j}\qquad(j\ge k).
\]
For a fixed exhaustion this bound is independent of $i,L,\eta$. Thus $|\D w_j|^2\to|\D w_\infty|^2$ in $L^1(K_k)$, and \eqref{eq:next-gap} gives $|\D w_\infty|^2=G_{w_\infty}$ almost everywhere. Since $\PP w_\infty\ge0$ independently, \eqref{eq:G-low} gives $\PP w_\infty=M(a+w_\infty)^p|\D w_\infty|^q$. Lemma~\ref{lem:continuous-low} yields $c+w_\infty\in\Sol\cap X_c$.
\end{proof}

\subsection{Removal of the truncation and the gradient defect}

\begin{proof}[Proof of Theorem~\ref{th:closure}]
Proposition~\ref{pr:lower-low} and $\Sol\subset\SupSol$ give the forward inclusions in \eqref{eq:closure} for both relative closures.

\emph{Approximation from below.} Let $u\in\SupSol$. If $u$ is constant, take $u_i=u$ for all $i$. Both sides of \eqref{eq:weakM} vanish and all the assertions follow. Otherwise take $c=\inf u$, $v=u-c$, $a=\tau+c$ as above and choose
\[
 0<L_i<\sup v,\qquad L_i\uparrow\sup v,\qquad
 0<\eta_i<1,\qquad \eta_i\downarrow0 .
\]
Allow $L_i\to\infty$ if $v$ is unbounded. Apply Proposition~\ref{pr:inner-low} for each $i$ to $v_{i,0}=\min(v,L_i)$, with parameters $\eta_i,K_i$. Denote the resulting function by $v_i$. Thus $u_i=c+v_i\in\Sol\cap X_c$ and
\begin{equation}\label{eq:outer-low}
 (1-\eta_i)v_{i,0}\le v_i\le v_{i,0}\le v,\qquad
 \|G_{v_i}-G_{v_{i,0}}\|_{L^\infty(K_i)}\le\eta_i .
\end{equation}
For each fixed $i$, Proposition~\ref{pr:inner-low} has already given
strong convergence of the gradients in $L^2_{\loc}$ at height $L_i$.
We now let $i\to\infty$.
For every compact set $K$,
\[
 0\le u-u_i\le(\sup_K v-L_i)_++\eta_i\sup_K v\qquad\text{on }K.
\]
Thus $u_i\le u$ and $u_i\to u$ locally uniformly, with the asserted
symmetry. No monotonicity in $i$ is required. For bounded $v$ the uniform error on the group is at most $\sup v-L_i+\eta_i L_i$. These are the reverse inclusions in \eqref{eq:closure}.

\emph{The defect.} The caps $v_{i,0}$ inherit the local Lipschitz bounds of $v$ and are
dominated by $v$, even if $v$ is unbounded. Lemma~\ref{lem:continuous-low}
applied to the caps gives $G_{v_{i,0}}\to G_v$ locally uniformly.
For each compact $K$ and all sufficiently large $i$, we have $K\subset K_i$.
Thus \eqref{eq:outer-low} gives locally uniform convergence of the
prescribed squared speeds, since
\[
 \sup_K |G_{v_i}-G_v|\le\eta_i+\sup_K |G_{v_{i,0}}-G_v|\longrightarrow0 .
\]
Since $|\D u_i|^2=G_{v_i}$ almost everywhere, local boundedness of the gradients and distributional convergence give $\D u_i\rightharpoonup\D u$ in $L^2_{\loc}$. The same identity gives $|\D u_i|^2\to G_v$ in $L^\infty_{\loc}$.
For $0\le\zeta\in C_c^\infty(\HH)$,
\[
 \begin{aligned}
 \int\zeta|\D u_i-\D u|^2
  &=\int\zeta G_{v_i}-2\int\D u_i\cdot(\zeta\D u)+\int\zeta|\D u|^2\\
  &\longrightarrow\int\zeta\big(G_v-|\D u|^2\big).
 \end{aligned}
\]
The test field $\zeta\D u$ is fixed in $L^2$. Since $\PP v=\PP u\ge0$,
this proves \eqref{eq:loss}. The defect is nonnegative and vanishes
almost everywhere exactly when $u\in\Sol$. Taking $\zeta$ equal to one
on any given compact set proves the stated characterization of strong
$L^2_{\loc}$ convergence for this sequence.
\end{proof}

\section{Existence with a prescribed infimum}\label{sec:weakexist}
\subsection{Necessity of the parameter conditions}
Two independent arguments give the constancy assertion in
Theorem~\ref{th:weakexist}. If $\sigma\ge d_0$, Corollary~\ref{har}
applies to entire weak solutions in $X$. If $\sigma\ge Q$,
Proposition~\ref{cap} applies even to weak supersolutions in $Y$
because the source is nonnegative. We can therefore assume
$\sigma<\min\{d_0,Q\}$ for the rest of the proof.

The pairing in \eqref{weakform} has the same normalization $\kappa/2$ as
the one used in \cite[(1.12)]{Comp}. If $u$ is a nonconstant weak supersolution
in $X_c$, Proposition~\ref{pr:lower-low} gives all lower tests for
every $q>0$. For a nonconstant weak supersolution in $Y_c$ with
$q\ge1$, apply \cite[Theorem~1.5(i)]{Comp} to $\tau+u$. In either
case $\tau+u$ has infimum $a=\tau+c$ and satisfies the
noncharacteristic lower tests for
\[
 \PP(\tau+u)\ge M(\tau+u)^p|\D(\tau+u)|^q .
\]
Indeed the shift preserves both increments and horizontal derivatives.

For $0<q<\sigma$, the conditions in \cite[Theorem~1.3]{Comp}
are expressed in terms of $S_Q$ introduced in Section~\ref{sec:intro}.
When $a=0$ one needs $S_Q(p,q)>Qd_0$, which is equivalent to
$p>p_*(q)$ because
\[
 S_Q(p,q)-Qd_0=(Q-\sigma)(p-p_*(q)).
\]
For $a>0$ one would need $S_Q(0,q)>Qd_0$, whereas
\[
 Qd_0-S_Q(0,q)
 =(Q-\sigma)(d_0-\sigma)+(Q-\sigma+d_0)(\sigma-q)>0 .
\]
For $q=\sigma<d_0$ the same theorem requires $a=0$ and either
$p>d_0-\sigma$ or $p=d_0-\sigma$ and $M\le M_H$. There is no
restriction on $p,M,a$ when $q>\sigma$. This proves necessity.

\subsection{A starting supersolution at the given coefficient}\label{sec:bounded-start}
\emph{The case $a=0$.} Here $\tau=c=0$. By the constructive assertions of
\cite[Theorems~1.3 and~1.5(ii)]{Comp}, each admissible
entry gives a bounded weak supersolution $w\in X_0$, invariant under
$\cG$ and tending to zero at infinity. Here and below $\cG$ is the
group generated by unitary rotations and conjugation with central
reflection used in Section~\ref{sec:low-order}.
At the power endpoint the angular maximum
\[
 M_H=\max_{0<b<\gamma} b^{d_0-\sigma}\mathfrak c(b)
\]
uses the angular quotient of \cite[(1.8) and (1.10)]{Comp}. At $p=d_0-\sigma$, $q=\sigma$, we may therefore start with
\[
 \E(w,\xi)\ge M_H\int_{\HH} w^{d_0-\sigma}|\D w|^\sigma\xi\dd x
 \quad(0\le\xi\in C_c^\infty(\HH)).
\]
At this endpoint the rescaling $w(x)\mapsto \ell w(\delta_R x)$,
$\ell,R>0$, multiplies the coefficient by $\ell^{d_0-p-q}R^{\sigma-q}=1$.
Take $w$ to be the regularized profile of \cite[Lemma~4.11, (4.10)]{Comp}
for a maximizing $b$. The paired increment estimate in
\cite[Section~5.2, (5.5)]{Comp} has exponent $\min\{m,2d_0\}>\sigma$.
It gives a uniform lower bound for the truncated operators on compact
sets. Together with the almost everywhere lower limit proved there,
this verifies both hypotheses in \cite[Lemma~5.3, (5.4)]{Comp}.
Thus the endpoint weak inequality is available even for $q=\sigma<1$.
The restriction $q\ge1$ in the companion result is needed only for
the implication from continuous weak supersolutions to lower tests.

\emph{The case $a>0$.} Necessarily $q>\sigma$. In this case take
\begin{equation}\label{eq:cap-power-low}
 w(x)=\max\{1,\rho(x)/R\}^{-b}.
\end{equation}
Choose $0<b<\gamma$ so small that $b(q-d_0)+q-\sigma>0$.
By \cite[Lemma~3.4, (3.7), and Lemma~4.1]{Comp}, the minimum of
$\PP(\rho^{-b})$ on $\Sigma=\{\rho=1\}$ is
\[
 C_{\min}(b)=\kappa\min_{\omega\in\Sigma}
 \int_{\rho(y)>1}
 \frac{(1-\rho(y)^{-b})^{d_0}(1-\rho(y)^{bd_0+\sigma-Q})}
      {d(\omega,y)^{Q+\sigma}}\dd y>0 .
\]
For $\rho>R$, comparison with the untruncated power gives
\[
 \PP w\ge C_{\min}(b)w^{d_0}\rho^{-\sigma},\qquad
 |\D w|\le bw/\rho .
\]
Consequently
\[
 M\max_{[a,a+1]}t^p\le C_{\min}(b)b^{-q}R^{q-\sigma}
\]
suffices, since the ratio of the two radial bounds gains the factor
$(\rho/R)^{b(q-d_0)+q-\sigma}$ outside the ball. We can enforce
this by enlarging $R$. On the plateau the gradient vanishes almost
everywhere and every increment is nonnegative. The sphere is null,
and $w$ is globally $d$-Lipschitz by the triangle inequality.
Lemma~\ref{lem:continuous-low} now gives $c+w\in\SupSol\cap X_c$.
The same construction works at $p=0$ for any $0<b<\gamma$ satisfying
the displayed strict inequality on the exponent.

\subsection{Passage to equality and a global Lipschitz bound}\label{sec:passage-low}
\begin{proof}[Completion of the proof of Theorem~\ref{th:weakexist}]
For $0<L<\sup w$ put $w_0=\min\{w,L\}$. By Lemma~\ref{lem:cap-low}, $c+w_0$ is a strict weak supersolution in the sense of \eqref{eq:margin-low} at the prescribed $M$, even when $M=M_H$. Apply Proposition~\ref{pr:inner-low} to $u=c+w$ with $i=1$ and $0<\eta<1$. A single cap suffices and gives
\[
 c+w_\infty\in\Sol\cap X_c,\qquad 0<(1-\eta)w_0\le w_\infty\le w_0\le w .
\]
Thus $c+w_\infty$ is bounded, exceeds $c$ everywhere and tends to $c$ at infinity. It is therefore nonconstant and inherits $\cG$-invariance.

For $a>0$ start with the globally Lipschitz power in Section~\ref{sec:bounded-start}. Each finite iterate $w_j$ coincides with $w_0$ outside $K_j$, so $L_j=\|\D w_j\|_\infty<\infty$. By \eqref{eq:path-low} and \eqref{eq:cc-low}, $|w_j(x)-w_j(y)|\le\min\{1,3L_jd(x,y)\}$. For $L_j>0$,
\[
 \begin{aligned}
 M\min_{[a,a+1]}t^p\,L_j^q
 &\le \|\PP w_j\|_\infty
 \le C\int_0^\infty \min\{1,3L_jr\}^{d_0} r^{-1-\sigma}\dd r\\
 &=C(3L_j)^\sigma\left(\frac{1}{d_0-\sigma}+\frac{1}{\sigma}\right).
 \end{aligned}
\]
Since $q>\sigma$ and the minimum is positive, $\sup_j L_j<\infty$. The distance bound passes to $w_\infty$.
Finally, take $u\in X_c$. On a bounded ball $B$ where
$u$ has Lipschitz constant $L_B$, the local energy
over pairs with $d(x,y)<1$ is bounded by
$Q|B_1||B|L_B^m/(m-\sigma)$. The remaining pairs are controlled by
boundedness on $B$. Also $\min_{\overline B}(\tau+u)>0$ and the horizontal
gradient is locally essentially bounded. This proves $X_c\subset Y_c$
and completes the sufficiency assertion for continuous solutions.
\end{proof}

\begin{remark}
The second closure in \eqref{eq:closure} must be taken in $X_c$. For $\sigma<\min\{Q,d_0\}$, $\tau=c=0$, $q=\sigma$, $p=d_0-\sigma$ and $M=M_H$, take the weak solution $w_\infty\in X_0$ constructed above. Each function $x\mapsto w_\infty(\delta_{1/j}x)$ is again a weak solution of \eqref{eq:weakM} with infimum zero. These functions converge locally uniformly to the positive constant $w_\infty(o)$. The infimum can therefore change if the closure is taken in the larger space $X$.
\end{remark}

\begin{proof}[Proof of Corollary~\ref{cor:positive}]
Set $\tau=0$, so $a=c>0$. The constancy assertion and the last
column of Theorem~\ref{th:weakexist} give precisely \eqref{eq:allorders},
with the stated bounds and symmetry.
\end{proof}

\subsection{Attainment of the optimal coefficient}
At $p=d_0-\sigma$ and $q=\sigma$ the same variational problem has
two types of minimizers. For a truncated supersolution the optimal
essential supremum is approached outside every compact set. For
the solution produced by the iteration the quotient is constant
almost everywhere.

\begin{corollary}\label{cor:norm-low}
Let $\sigma<\min\{Q,d_0\}$ and $\mathcal C=\{w\in X_0:\ w\text{ is bounded},\ \PP w>0\text{ everywhere}\}$. Write $M_H(\kappa)$ to display the kernel normalization. Then
\begin{equation}\label{eq:var-low}
 \min_{w\in\mathcal C}\ \esssup_{\HH}
 \frac{w^{d_0-\sigma}|\D w|^\sigma}{\PP w/\kappa}
     =\frac{\kappa}{M_H(\kappa)}=\frac{1}{M_H(1)} .
\end{equation}
The minimum is attained by a weak solution $w_\infty\in\mathcal C$ of
\eqref{eq:weakM} with $\tau=0$, $p=d_0-\sigma$, $q=\sigma$ and $M=M_H(\kappa)$.
For this solution the quotient in \eqref{eq:var-low} equals $\kappa/M_H(\kappa)$
almost everywhere.
\end{corollary}
\begin{proof}
If the essential supremum for $w$ is finite and equals $k$, then $w$ is a weak supersolution for $M=\kappa/(k+\epsilon)$ for each $\epsilon>0$ at $\tau=0$, $q=\sigma$, $p=d_0-\sigma$. Necessity in Theorem~\ref{th:weakexist} gives $k+\epsilon\ge\kappa/M_H(\kappa)$. Conversely apply Lemma~\ref{lem:cap-low} to the weak supersolution in $X_0$ constructed at $M=M_H(\kappa)$ in Section~\ref{sec:bounded-start}. The capped function $w_0$ belongs to $\mathcal C$ and minimizes~\eqref{eq:var-low} by the preceding lower bound, since its quotient is
$\frac{\kappa}{M_H(\kappa)}\bigl(|\D w_0|^2/G_{w_0}\bigr)^{\sigma/2}\le\frac{\kappa}{M_H(\kappa)}$
almost everywhere.
By~\eqref{eq:margin-low} and the local boundedness of $G_{w_0}$, the essential supremum of this quotient on each ball is strictly less than $\kappa/M_H(\kappa)$.
Its essential supremum outside any compact set therefore equals $\kappa/M_H(\kappa)$.

The bounded endpoint solution $w_\infty\in X_0$ constructed in
Section~\ref{sec:passage-low} satisfies $\PP w_\infty>0$ everywhere by
Proposition~\ref{pr:inner-low}. Thus $w_\infty\in\mathcal C$.
Lemma~\ref{lem:continuous-low} and the weak equation now give
the value $\kappa/M_H(\kappa)$ for the quotient in \eqref{eq:var-low}
almost everywhere.
Linearity in $\kappa$ gives $M_H(\kappa)=\kappa M_H(1)$.
\end{proof}

\begin{remark}
For $0<\sigma<\min\{d_0,Q\}$ and $q\ge1$, fix $\tau,c,p,M,\kappa$.
The existence of a nonconstant weak supersolution in $Y_c$, of a
nonconstant weak solution in $Y_c$, and of a bounded nonconstant
weak solution in $X_c$ with cylindrical symmetry are equivalent.
The implication from the first to the last uses the parameter
classification and a new construction. The approximation theorem
itself concerns $X_c$.
\end{remark}

\section{Radial rigidity and failure of upper tests}\label{sec:rigidity}
Every Kor\'anyi sphere of radius $r>0$ about $o$ meets the central
axis at $(0,\pm r^2)$, where the horizontal gradient of the gauge
vanishes. We exploit this fact to prove rigidity. We then compare
the slopes of upper supports of general nonconstant solutions with
the gradient magnitude prescribed by the equation.

\subsection{The equation on the central axis}

\begin{proof}[Proof of Theorem~\ref{th:radweak}]
\emph{The operator on the axis.} By left invariance we may take $x_0=o$ and write $u=V(\rho)$. Restriction to a horizontal ray makes $V$ locally Lipschitz on $[0,\infty)$. Radial integration pulls the exceptional radii of $V$ back to a null set.
Away from $o$, the vector fields in Section~\ref{sec:tests} give
\[
 \D\rho=\rho^{-3}(|z|^2z+t\mathcal Jz),\qquad
 |\D u|=|V'(\rho)|\,|z|/\rho\quad\text{almost everywhere}.
\]

Fix $t_0\ne0$. Take $x_j=(z_j,t_j)\to(0,t_0)$ in the full-measure set where the derivative formula and the equation hold. Near this point $f(u)$ and $|V'|$ are bounded on that set and $\rho$ stays away from zero. By continuity in Lemma~\ref{lem:continuous-low},
\[
 0\le\PP u(0,t_0)=\lim_{j\to\infty}\left[f(u(x_j))|V'(\rho(x_j))|^q
                      \frac{|z_j|^q}{\rho(x_j)^q}\right]
                 \le C\lim_{j\to\infty}|z_j|^q=0.
\]
Letting $t_0\to0$ gives
\begin{equation}\label{eq:axis-low}
                 \PP u(0,t)=0\qquad(t\in\R).
\end{equation}

\emph{A weighted maximum.} Suppose $u$ is nonconstant. Then $v=u-\inf u$ is positive with infimum zero and $\PP v=\PP u\ge0$ everywhere. Since $\E(v,\xi)=\E(u,\xi)\ge0$ for every nonnegative test, Lemma~\ref{low} applies at
every center and radius. Splitting \eqref{fulltail} at radius $r$
and using continuity yields
\begin{equation}\label{combined}
 \av{v^{d_0}}{B_r(y)}
 +r^\sigma\int_{B_r(y)^c}\frac{v(g)^{d_0}}{d(y,g)^{Q+\sigma}}\dd g
 \le C v(y)^{d_0} .
\end{equation}
The volume factor $|B_1|$ in the first term has been absorbed in $C$.
This includes balls on which $v$ is constant. Fix $R>0$, $N=Q/d_0$ and maximize
\[
 v(y)(R-\rho(y))^N\qquad (y\in\overline B_R).
\]
The maximum is positive and attained in the interior. By radiality
we may take a maximizing point $x$ on the central axis, possibly at $o$. Let $A=v(x)$ and $h=R-\rho(x)$. We have $Ah^N\ge v(o)R^N$ and $\PP v(x)=0$. For $d(x,y)<h/2$, maximality gives
\[
 (v(y)-A)_+\le A\big[(1-d(x,y)/h)^{-N}-1\big]
 \le C A\,d(x,y)/h .
\]
The contribution of $(v-A)_+^{d_0}$ from $B_{h/2}(x)$ is bounded by $C(A/h)^{d_0}\int_0^{h/2}r^{d_0-\sigma-1}\dd r\le C'A^{d_0} h^{-\sigma}$. On the exterior use \eqref{combined} with center $x$ and radius $h/2$. Balancing the two signs by \eqref{eq:axis-low} gives
\begin{equation}\label{eq:axis-balance}
 \int_{\HH}\frac{(A-v(y))_+^{d_0}}{d(x,y)^{Q+\sigma}}\dd y
 =\int_{\HH}\frac{(v(y)-A)_+^{d_0}}{d(x,y)^{Q+\sigma}}\dd y
 \le C A^{d_0} h^{-\sigma}.
\end{equation}
\emph{A uniform lower bound.} For $0<\eta<1/2$, restricting the first integral in \eqref{eq:axis-balance} to $\{v\le A/2\}\cap B_{\eta h}(x)$ gives
\[
 \frac{|\{v\le A/2\}\cap B_{\eta h}(x)|}{|B_{\eta h}|}
 \le \frac{C A^{d_0} h^{-\sigma}(\eta h)^{Q+\sigma}}{(A/2)^{d_0} |B_{\eta h}|}
 \le C'\eta^\sigma.
\]
Fix $\eta$ independently of $R$ so that $C'\eta^\sigma<1/2$. For $y\in B_R$, $B_{\eta h}(x)\subset B_{3R}(y)$. By \eqref{combined} at $y$ with radius $3R$ and $Nd_0=Q$,
\[
 v(y)^{d_0}\ge C^{-1}\av{v^{d_0}}{B_{3R}(y)}
       \ge C_1 A^{d_0}(h/R)^Q\ge C_1 v(o)^{d_0} .
\]
The constant is independent of $R$ and $y$. Exhausting the group contradicts $\inf v=0$.

For $\sigma\ge d_0$, Corollary~\ref{har} gives constancy for every
weak solution of \eqref{eq:weakM} in $X$, regardless of symmetry.
\end{proof}

\subsection{A quantitative failure of the upper tests}

\begin{proposition}\label{pr:slope}
Let $u\in\Sol$ be nonconstant and $\sigma<d_0$. Let $\mathcal U(u)$ consist of the pairs $(x,\phi)$ for which a $C^2$ function $\phi$ touches $u$ locally from above at $x$ and $\D\phi(x)\ne0$. Then $\mathcal U(u)$ is nonempty and, with $g_u$ as in \eqref{eq:speed-low},
\begin{equation}\label{eq:slope-low}
 0<|\D\phi(x)|\le g_u(x)\quad ((x,\phi)\in\mathcal U(u)),\qquad
 \inf_{(x,\phi)\in\mathcal U(u)}\frac{|\D\phi(x)|}{g_u(x)}=0 .
\end{equation}
In particular $u$ fails an upper test at nonzero horizontal slope.
\end{proposition}
\begin{proof}
The slope bound follows from \eqref{eq:path-low} as in Proposition~\ref{pr:lower-low}. If $\mathcal U(u)$ is empty or the infimum is positive, there is an $\epsilon\in(0,1]$ such that $|\D\phi(x)|\ge\epsilon g_u(x)$ for all $(x,\phi)\in\mathcal U(u)$. At any such support monotonicity gives
\[
 \I_r[\phi,u](x)\le\PP u(x)
       \le M\epsilon^{-q}(\tau+u(x))^p|\D\phi(x)|^q .
\]
For lower contacts use \eqref{eq:all-lower}. Subtracting $c=\inf u$,
we find that $v=u-c>0$ satisfies the lower tests for
$M_-(a+v)^p|\D v|^q$ and the upper tests for $M_+(a+v)^p|\D v|^q$,
where $a=\tau+c$, $M_-=M$ and $M_+=M\epsilon^{-q}$. With this $\epsilon$
fixed, apply the two-coefficient form of \cite[Theorem~1.1]{Comp}
on $B_{2R}$ for each $R>0$. Its factor
$(M_+/M_-)^{Q/(qd_0)}$ equals $\epsilon^{-Q/d_0}$, so
\[
 0<v(o)\le C'\epsilon^{-Q/d_0}\inf_{B_R}v .
\]
Since $C'$ is independent of $R$ and $\inf v=0$, letting $R\to\infty$
gives a contradiction. This proves \eqref{eq:slope-low}. Take a pair with slope ratio less than one. Then $\PP u(x)>M(\tau+u(x))^p|\D\phi(x)|^q$, and \eqref{eq:small-low} gives the same strict inequality for $\I_r[\phi,u](x)$ for all sufficiently small $r$.
\end{proof}

\begin{remark}
Return to the example in Section~\ref{sec:intro}. Take $m=2$, $0<s<1/2$, $p=0$, $q=1$, $c>0$ and $0<b<Q-2s$. For $R$ sufficiently large, \eqref{eq:cap-power-low} gives a radial weak supersolution $u=c+w$. In $B_R$ it satisfies $\D u=0$ and $\PP u>0$. For each nonzero $0\le\zeta\in C_c^\infty(B_R)$, the right-hand side of
\eqref{eq:loss} is $\int_{B_R}\zeta(\PP u/M)^2\dd x>0$.
The weak solutions constructed in the proof of Theorem~\ref{th:closure}
retain the cylindrical symmetry and have infimum $c$ while exceeding
$c$ everywhere. By Theorem~\ref{th:radweak}, none is Kor\'anyi radial
about any point. Their local gradient energy has a strictly positive
limit even on the plateau of $u$.
\end{remark}

\appendix
\section{A capacity argument at high orders}\label{app}
At sufficiently high orders, a capacity argument gives rigidity for energy supersolutions without any assumption on their horizontal derivatives.
For the Euclidean critical cutoff construction see \cite[Lemma~5.1]{BGCV}.

\begin{proposition}\label{cap}
Suppose $\sigma=sm\ge Q$, $u\ge0$ almost everywhere on $\HH$, $u\in W^{s,m}_{\loc}(\HH)$, and \eqref{tail} holds. If $\E(u,\xi)\ge0$ for every nonnegative $\xi\in C_c^\infty(\HH)$, then $u$ is constant almost everywhere.
\end{proposition}
\begin{proof}
Fix $\varepsilon>0$, set $v=u+\varepsilon$ and take a compactly supported Lipschitz cutoff $0\le\eta\le1$. Since $t\mapsto(t+\varepsilon)^{-d_0}$ is bounded and Lipschitz on $[0,\infty)$, the function $\xi=\eta^m v^{-d_0}$ is a bounded nonnegative energy test. It is admissible by the approximation argument in Section~\ref{sec:tests}. We use the discrete Picone inequality \cite[Proposition~4.2]{BF} and give the scalar argument to identify the nonnegative remainder. If $v(x)\ge v(y)$, put $t=v(y)/v(x)$, $A=\eta(x)$ and $B=\eta(y)$. Then
\[
 J_m(\diff u)\diff\xi=(1-t)^{d_0}(A^m-t^{-d_0} B^m)\le |A-B|^m.
\]
For $A\le B$ the left-hand side is nonpositive. For $A>B$ differentiation gives a maximum at $t=B/A$, interpreted as a limiting value when $B=0$. The maximum equals $(A-B)^m$. Thus the difference between the right- and left-hand sides is nonnegative. By the supersolution inequality its integral against $K$ is at most $[\eta]^m_{W^{s,m}(\HH)}$.

If $\sigma>Q$, dilating a fixed cutoff equal to one near $o$ by $R\to\infty$ multiplies its energy by $R^{Q-\sigma}$. For $\sigma=Q$ one has $m>Q$. Take
\[
 \eta_N(x)=\left(1-\frac{\log_2\max(1,\rho(x))}{N}\right)_+ .
\]
Partition the group into $B_1$ and the annuli $2^i\le\rho<2^{i+1}$, $i\ge0$. For points in the same or adjacent annuli, with smaller index $i$, we have $|\diff\eta_N|\le C d(x,y)/(N2^i)$. Each such pair of annuli contributes at most $CN^{-m}$, since the radial integral is bounded by $C\int_0^{C2^i} t^{m-Q-1}\dd t\le C'2^{i(m-Q)}$. For annuli whose indices differ by $k\ge2$, the distance is comparable to the larger radius, and their contribution is at most $C(k/N)^m2^{-kQ}$. The same bounds hold for the inner ball, counted as index $-1$, by the $C/N$ Lipschitz bound near that ball. Only pairs with smaller index less than $N$ contribute. Summing gives
$[\eta_N]^m_{W^{s,m}(\HH)}\le C N^{1-m}$.

In both cases the cutoffs converge pointwise to one and their energies tend to zero. Fatou's lemma applied to the nonnegative difference above gives $-J_m(\diff u)\diff(v^{-d_0})=0$ for almost every pair $(x,y)$. Since $t\mapsto(t+\varepsilon)^{-d_0}$ is strictly decreasing and $J_m$ vanishes only at zero, this implies $u(x)=u(y)$ for almost every pair, as claimed.
\end{proof}

Propositions~\ref{power} and~\ref{cap} do not settle the classification of energy solutions for $2n\le sm<Q$.

\begingroup
\linespread{1.05}\fontsize{10.3pt}{12pt}\selectfont
\hyphenpenalty=10000
\section*{Acknowledgements}
This work was supported by the Natural Science Foundation of Heilongjiang Province (Grant
No.~PL2025A006) and the Program for Young Talents of Basic Research in University of
Heilongjiang~Province (Grant No.~YQJH2025116). AI tools assisted with mathematical exploration
and manuscript preparation. The authors carefully revised and verified all AI-assisted content and
take~responsibility for the entire manuscript, including all mathematical statements and proofs.
\par
\endgroup

\begingroup
\linespread{1.00}\selectfont

\endgroup
\end{document}